\documentclass[11pt]{article}

\usepackage[utf8]{inputenc}
\usepackage[T1]{fontenc}
\usepackage{lmodern}
\usepackage[margin=2.7cm]{geometry}
\usepackage{amsmath,amssymb,amsthm,mathtools}
\usepackage{mathrsfs}
\usepackage{enumitem}
\usepackage{booktabs}
\usepackage{array}
\usepackage{longtable}
\usepackage{graphicx}
\usepackage{xcolor}
\usepackage[colorlinks=true,linkcolor=blue,citecolor=blue,urlcolor=blue]{hyperref}

\theoremstyle{plain}
\newtheorem{theorem}{Theorem}[section]
\newtheorem{lemma}[theorem]{Lemma}
\newtheorem{proposition}[theorem]{Proposition}
\newtheorem{corollary}[theorem]{Corollary}
\theoremstyle{definition}
\newtheorem{assumption}{Assumption}

\newtheorem{definition}[theorem]{Definition}
\theoremstyle{remark}
\newtheorem{remark}[theorem]{Remark}

\newcommand{\R}{\mathbb{R}}
\newcommand{\E}{\mathbb{E}}
\renewcommand{\P}{\mathbb{P}}
\renewcommand{\L}{\mathbb{L}}% Lebesgue spaces and L^p norms
\newcommand{\ind}{\mathbf{1}}
\newcommand{\norm}[1]{\left\|#1\right\|}
\newcommand{\CV}{\mathcal C_V(E)}
\newcommand{\BV}{\mathcal B_V(E)}
\newcommand{\PV}{\mathscr P_V(E)}
\newcommand{\QQ}{\mathbb{Q}}
\newcommand{\JJ}{\mathbb{J}}
\newcommand{\Qa}{\mathcal{Q}}
\newcommand{\Pa}{\mathcal{P}}
\newcommand{\Ga}{\mathcal{G}}
\newcommand{\Da}{\mathcal{D}}
\newcommand{\Ha}{\mathcal{H}}
\newcommand{\Sa}{\mathcal{S}}
\newcommand{\Ka}{\mathcal{K}}
\newcommand{\Ja}{\mathcal{J}}% centring operators on path space
\newcommand{\Xa}{\mathcal{X}}
\newcommand{\bfx}{\mathbf{x}}
\newcommand{\Ta}{\mathcal{T}}% filtration of the particles
\newcommand{\La}{\mathcal{L}}% filtration of the ancestral lines (genealogical tree)

\renewcommand{\implies}{\quad\Longrightarrow\quad}
\newcommand{\andd}{\quad\textup{and}\quad}

\title{A Lyapunov approach to uniform-in-time estimates for Feynman--Kac particle models}
\author{Pierre Del Moral\thanks{INRIA Bordeaux Sud-Ouest, France.
  E-mail: \texttt{pierre.del-moral@inria.fr}}
  \and Mathieu Gerber\thanks{School of Mathematics, University of Bristol, United Kingdom.
  E-mail: \texttt{mathieu.gerber@bristol.ac.uk}}
  \and Ajay Jasra\thanks{Mohamed bin Zayed University of Artificial Intelligence (MBZUAI),
  Abu Dhabi, United Arab Emirates. E-mail: \texttt{ajay.jasra@mbzuai.ac.ae}}
}
\date{}

\begin{document}
\maketitle

\begin{abstract}
Feynman--Kac particle models, such as genetic algorithms, sequential Monte
Carlo methods and Diffusion Monte Carlo (DMC), approximate a flow of
probability measures with a population of $N$ interacting particles. In DMC
and in the computation of quasi-stationary distributions, the quantities of
interest, such as ground state energies, are long time limits of the flow, so
that error bounds which are uniform with respect to the time horizon are
needed. On non-compact state spaces with unbounded potentials, such bounds
were previously only available at rates slower than $N^{-1/2}$. We prove that
the $\L_m$-errors of the particle estimates are of order $N^{-1/2}$, uniformly
in time, under Lyapunov conditions and a lower bound on the ground state in
terms of the Lyapunov function, which we check with simple drift criteria.
To our knowledge, this is the first time-uniform estimate at the rate
$N^{-1/2}$ for particle models on non-compact state spaces with unbounded
potentials. The bounds are non-asymptotic, apply to unbounded test functions
and to every McKean interpretation of the selection step, and depend
polynomially on a Lyapunov moment of the initial distribution. The particle
estimates of the quasi-invariant measure and of the leading eigenvalue
converge at the same rate, and we obtain estimates for the genealogical trees
of the particles which are uniform in time for a given depth. The proof
combines exact identities relating the normalised potentials to the ground
state with a localisation of a fixed fraction of the particles in a compact
set. The results apply to coupled harmonic oscillators, and to quartic and
double-well potentials with a guiding function, and are illustrated
numerically.
\end{abstract}

\noindent\textbf{Keywords:} Feynman--Kac particle models; interacting
particle systems; genetic algorithms; sequential Monte Carlo; Diffusion Monte
Carlo; Feynman--Kac semigroups; quasi-invariant measures; ground state;
uniform-in-time estimates; Lyapunov functions.

\noindent\textbf{MSC2020:} Primary 65C35, 47D08; Secondary 60J85, 60F25,
65C05, 81Q05.
\tableofcontents

% ==================================================================
\section{Introduction}\label{sec:intro}
% ==================================================================

\subsection{Some background}\label{sec:intro-context}

Feynman--Kac particle models approximate a flow of probability measures
$\eta_n$ on a state space $E$, indexed by a discrete time parameter $n$
and defined by a Markov kernel $P$ and a positive potential function $G$.
In most cases of practical interest,  the sequence $\eta_n$ must be approximated
by (sequential) sampling methods based on a population of $N$ particles which form a collection of approximation measures 
$\eta^N_n$.  Precise definitions of $\eta_n$ and $\eta_n^N$ are given in Section~\ref{sec:setting}.
The particles
alternate a mutation step, in which they explore the state space
independently according to the Markov kernel $P$,  and a selection step, in
which particles with a high potential value $G$ are duplicated at the expense
of particles with a low value. This mutation--selection mechanism appears,
under different names, in many fields: 
\begin{itemize}
\item{Genetic algorithms with
roulette-wheel selection in evolutionary computation \cite{Goldberg1989,Holland1975}}
\item{Particle and
bootstrap filters in signal processing \cite{DelMoral1996,GordonSalmondSmith1993,Kitagawa1996}}
\item{Sequential Monte
Carlo methods in Bayesian statistics \cite{DelMoralDoucetJasra2006,DoucetDeFreitasGordon2001}}
\item{Go-with-the-winners and multilevel splitting algorithms for rare event
simulation \cite{AldousVazirani1994,CerouGuyader2007}} 
\item{Pruned--enriched
Rosenbluth methods for polymer simulation
\cite{Grassberger1997,RosenbluthRosenbluth1955}}
\item{Diffusion Monte Carlo
(DMC) with walker reconfiguration in quantum physics
\cite{AssarafCaffarelKhelif2000,Hetherington1984,Sorella1998}; see
\cite{CaffarelDelMoralGerberReview} for a recent review.}
\end{itemize}
The early heuristic
schemes go back at least to \cite{HarrisKahn1951,RosenbluthRosenbluth1955}.
We refer to \cite{DelMoral1998,DelMoral2004,DelMoral2013,DelMoralMiclo2000}
for a unified mathematical presentation and we remark that in \cite{DelMoralMiclo2000}, these
schemes and their branching variants, with a random population size, are
called branching and interacting particle systems (BIPS). Since the number
of particles is fixed here, we call them simply \emph{particle models}.

In the time-homogeneous setting considered here, where $P$ and $G$ do not
depend on $n$, the quantities of interest are read off the long time
behaviour of $\eta_n$: the quasi-invariant measure
$\eta_\infty=\lim_{n\to\infty}\eta_n$ of the Feynman--Kac flow and the
leading eigenvalue $\lambda$ of the associated Feynman--Kac operator
$Q(x,dy):=G(x)P(x,dy)$, which satisfy $$\int_E \eta_\infty(dx)~Q(x,dy)  =\lambda\,\eta_\infty(dy).$$
The quantities $\eta_{\infty}$ and $\lambda$ have a wide variety of interpretations in different application fields:
\begin{itemize}
\item{Quasi-stationary distributions and Yaglom
limits of absorbed Markov processes, as in population biology
\cite{ChampagnatVillemonais2016,ChampagnatVillemonais2023,ColletMartinezSanMartin2013,MeleardVillemonais2012}}
\item{Lyapunov
exponents of Schrödinger operators \cite{DelMoralMiclo2003}, and ground
state energies and ground state wave functions of quantum systems
\cite{CDM2024,DelMoralHorton2023,FoulkesMitasNeedsRajagopal2001,ReynoldsCeperleyAlderLester1982}}
\item{Growth rates and asymptotic profiles of branching and structured
population models \cite{BansayeCloezGabrielMarguet2022}, and the criticality
of fissile media described by the neutron transport equation
\cite{HortonKyprianouVillemonais2020}.}
\end{itemize}
In the latter case, one uses DMC; see
\cite{ElMakriniJourdainLelievre2007,Rousset2006} for mathematical analyses
of the method.
Since these quantities are long time limits of the Feynman--Kac flow,
error bounds for the particle estimates must be \emph{uniform with respect
to the time horizon} $n$.

For a test function $f$ on $E$, in a sense made precise below, we have
\[
\eta^N_n(f):=\int_Ef(x)\,\eta^N_n(dx)\ \longrightarrow_{N\to\infty}\ \eta_n(f):=\int_Ef(x)\,\eta_n(dx).
\]
For $m\ge1$, the accuracy  is measured by the $\L_m$-errors
$\E\big(|\eta^N_n(f)-\eta_n(f)|^m\big)^{1/m}$, where $\E$ denotes the
expectation with respect to the law of the particle system.
Time-uniform estimates of
order $N^{-1/2}$ of these errors are classical under strong mixing
conditions, which are rarely satisfied on non-compact state spaces
\cite{DelMoral2004,DelMoral2013,DelMoralGuionnet2001,DelMoralMiclo2000,JournelRousset2024,Whiteley2012}. On
non-compact spaces, the first stability results for the particles were
obtained under multiplicative drift or local Doeblin conditions, for
quantities other than the time-uniform $\L_m$ error. For time-homogeneous
Feynman--Kac models, \cite{WhiteleyKantasJasra2012} shows that the
non-asymptotic variance of the particle estimates of the normalising
constants grows at most linearly in time. For particle filters,
\cite{Whiteley2013} proves that the asymptotic variance of the central
limit theorem is bounded uniformly in time, together with a linear-in-time
bound on the non-asymptotic relative variance of the normalising constants,
and \cite{DoucMoulinesOlsson2014} proves time-uniform bounds on the
asymptotic variance and on the asymptotic $\L_m$ error of the bootstrap
filter, under local Doeblin conditions that are easy to check. 
\cite{Jasra2015} considers the extension of the results of \cite{Whiteley2013}
for backward interpretations of Feynman-Kac formulae.
These
results concern the limit $N\to\infty$ at a fixed time, or the normalising
constants, and do not give non-asymptotic, time-uniform bounds on the
error $\eta^N_n(f)-\eta_n(f)$ for a fixed number of particles. 
On
non-compact spaces, \cite[Theorem~7.3]{DelMoralGerber2026} provides high-probability
bounds on the maximal error over a time horizon $n$, for bounded test
functions. These bounds yield $\L_m$ error bounds for test functions $|f|\leq 1$ which (i) increase with $m$ at rate $\sqrt{m}$, (ii) decrease with $N$ at rate $N^{-1/2}(\log N)^{3/2}$, but (iii) increase at rate $\sqrt{\log(n)}$ with the time horizon $n$. These results require neither a Lyapunov function nor any stability of the Markov kernel, the
confinement being provided by the potential functions, and they also apply
to time-inhomogeneous Feynman--Kac models.

For bounded potentials, time-uniform $\L_p$ estimates at the rate $N^{-1/2}$
are obtained in \cite[Theorem~3.1]{Rousset2006} for continuous time particle
models on possibly unbounded domains of $\R^d$, under the conditions that the
test functions are bounded, the free evolution is reversible and the ground
state is bounded above and below by positive constants. The conditions of
\cite{Rousset2006} exclude the coupled harmonic oscillators of
Section~\ref{sec:harmonic}, for which the potential $-\log G$ is unbounded
and the ground state is a Gaussian function, which is not bounded below. To our
knowledge, the first non-asymptotic time-uniform estimates for particle models
on non-compact state spaces with unbounded potentials were obtained in \cite{CDM2024},
in the context of DMC; it covers in particular linear diffusions in
quadratic absorbing wells (coupled harmonic oscillators
\cite{DelMoralHorton2023}). Its main result \cite[Theorem~1]{CDM2024}
states that, for every $m\ge1$,
there exist $c_m<\infty$ and $\beta_m\in(0,1]$ such that
\begin{equation}\label{eq:CDM-thm1}
  \sup_{n\ge0}\E\big(|\eta^N_n(f)-\eta_n(f)|^m\big)^{1/m}\le c_m\,N^{-\beta_m/2}
\end{equation}
for test functions $f$ dominated by a power of a Lyapunov function. As noted
in \cite{CDM2024}, the exponent $\beta_m$ arises for technical reasons, and
the question of whether rates slower than $N^{-1/2}$ actually occur is left
open there.
This question is central for DMC.
The stability of the limiting flow is well understood: under uniform
mixing conditions \cite{DelMoralGuionnet2001,DelMoralMiclo2002}, and on
non-compact state spaces under Lyapunov and local minorisation conditions
\cite{ArnaudonDelMoralOuhabaz2023,DelMoralHortonJasra2023,FerreRoussetStoltz2021,Whiteley2013};
see also the non-conservative Harris theorem of
\cite{BansayeCloezGabrielMarguet2022} and the criteria for
quasi-stationarity of \cite{ChampagnatVillemonais2016,ChampagnatVillemonais2023}.
This theory controls the limiting flow, but not the random normalising
constants of the particle model; this is precisely where the exponent
$\beta_m$ of \eqref{eq:CDM-thm1} arises.

\subsection{Main contributions}\label{sec:contrib}
In this article, for time-homogeneous models, we prove that
\[
\sup_{n\ge0}\E\big(|\eta^N_n(f)-\eta_n(f)|^m\big)^{1/m}\le c_m\,N^{-1/2}
\]
for unbounded test functions in a class that contains that of
\eqref{eq:CDM-thm1} (Theorem~\ref{thm:main} and
Corollary~\ref{cor:power}). To our knowledge, this is the first
time-uniform estimate at this rate for particle models on non-compact state
spaces with unbounded potentials. Our key assumption is a lower bound
$h\ge c\,V^{-\kappa}$ on the ground state $h$ of the Feynman--Kac operator,
in terms of the Lyapunov function $V$. The bounds are non-asymptotic and hold
for every McKean interpretation of the selection step, including the maximal
coupling selection of \cite[Section~5.1]{CaffarelDelMoralGerberExcited},
with constants that do not depend on it. Their dependence on the initial
distribution $\eta_0$ is explicit: they are polynomial in a moment
$\eta_0(\bar V)$ of a Lyapunov function $\bar V$, which is an exponential
moment $\int e^{\alpha|x|_S^2}\,\eta_0(dx)$ in the Gaussian examples of
Section~\ref{sec:examples}, so that they are uniform over initial
distributions with bounded Lyapunov moments.

As a consequence, the particle estimates of the quasi-invariant measure
$\eta_\infty$ and of the leading eigenvalue $\lambda$ of the Feynman--Kac
operator converge at rate $N^{-1/2}$, up to a bias that decays
exponentially fast with the number of time steps
(Corollary~\ref{cor:ground}). In DMC with time step $\delta$, the quantity
$-\delta^{-1}\log\lambda$ approximates the ground state energy, up to a
time-step error. The same localisation argument applies to the genealogical
tree of the particles, which is used for path estimates (Section~\ref{sec:genealogy}).
For bounded functionals 
we
obtain $\L_m$ estimates of order $\sqrt{(1+n-k)/N}$, uniformly in $n$ for a
given depth $n-k$ (Theorem~\ref{thm:genealogy}). Such estimates were
previously available under uniform mixing conditions only
\cite{DelMoral2013}.

\subsection{Organisation of the article}\label{sec:organisation}

The rest of the article is organised as follows:
Section~\ref{sec:notation} below collects the general notation.
Section~\ref{sec:setting} describes the Feynman--Kac flows, their particle
approximations and the genealogical tree model. Section~\ref{sec:results}
states the assumptions, together with simple criteria to check them, and the
main theorems. Section~\ref{sec:prelim} collects estimates on the
Feynman--Kac flow and on the moments of the particles: moment bounds, lower
bounds on the normalised potentials, exponential stability and inverse
moments. Theorem~\ref{thm:main} and its
corollaries are proved in Section~\ref{sec:proof}, and
Theorem~\ref{thm:genealogy} on genealogical trees in
Section~\ref{sec:proof-genealogy}.
Section~\ref{sec:examples} applies the results to Diffusion Monte Carlo,
for harmonic, quartic and double-well oscillators with Gaussian free
evolutions, and discusses the role of the assumptions. Section~\ref{sec:numerics} presents numerical experiments on
the convergence rate, the escape of the population when the assumptions
fail, and the estimation of the leading eigenvalue and eigenfunction, and
Section~\ref{sec:concluding} discusses open questions.
Appendices~\ref{app:proof-eigen}--\ref{app:MZ}
contain the proofs of the more routine auxiliary results, and
Appendix~\ref{app:notation} collects the main notation.

\subsection{Notation}\label{sec:notation}

In what follows   $E$ denotes  a locally compact Polish space
with its Borel $\sigma$-field. We let $\mathcal B_b(E)$ be the space of
bounded measurable functions $f$ on $E$, equipped with the uniform norm
$\norm{f}_\infty:=\sup_E|f|$, and $\mathcal C_b(E)\subset\mathcal B_b(E)$
the subspace of bounded continuous functions.

Next, we let $\mathcal C_\infty(E)$ be the set of continuous functions
$V:E\to[1,\infty)$ whose sub-level sets $\{V\le r\}$ are compact. For such
$V$, we let $\BV$ be the space of measurable functions $f$ with
$\norm{f}_V:=\norm{f/V}_\infty<\infty$, so that $\mathcal B_b(E)\subset\BV$ since
$V\ge1$, and $\CV\subset\BV$ its subspace of continuous functions. We denote
by $\PV$ the set of probability measures $\mu$ on $E$ with $\mu(V)<\infty$.
The unit ball of $\BV$ and the $V$-norm of a signed measure $\mu$ are
defined by
\[
\mathcal B_{V,1}(E):=\big\{f\in\BV:\norm{f}_V\le1\big\}
\andd
\norm{\mu}_V:=\sup\big\{|\mu(f)|:f\in\mathcal B_{V,1}(E)\big\}.
\]
More generally, for a measurable function $W:E\to(0,\infty)$ we set
$\norm{f}_W:=\norm{f/W}_\infty$, and we define %in the same way
\[
\mathcal B_{W,1}(E):=\big\{f\ \text{measurable}:\norm{f}_W\le1\big\}
\andd
\norm{\mu}_W:=\sup\big\{|\mu(f)|:f\in\mathcal B_{W,1}(E)\big\}.
\]

A function $g$ on $E$
\emph{vanishes at infinity} if for every $\varepsilon>0$ the set
$\{|g|\ge\varepsilon\}$ is contained in a compact subset of $E$.
Equivalently, for every $V\in\mathcal C_\infty(E)$,
$\sup_{\{V>r\}}|g|\to0$ as $r\to\infty$: indeed every compact set is
contained in some sub-level set $\{V\le r\}$, and these sets are compact. We
denote by $\mathcal C_0(E)$ the set of strictly positive functions in
$\mathcal C_b(E)$ that vanish at infinity. Throughout, a function $g$ is
called positive if $g\ge0$ and strictly positive if $g>0$; positive measures
and positive integral operators are understood in the same, non-negative,
sense.

 For a measure $\mu$ and a measurable
function $f$ on $E$, we write $\mu(f):=\int\mu(dx)\,f(x)$ whenever the
integral makes sense. A positive integral operator $R$ on $E$ is given by a
kernel $R(x,dy)$, that is, a family of positive measures indexed by $x\in E$
such that $x\mapsto R(x,A)$ is measurable for every measurable set $A$; it is
a Markov kernel when $R(x,E)=1$ for every $x$. It acts on functions on the
right and on measures on the left:
\[
  R(f)(x):=\int R(x,dy)\,f(y),\qquad
  (\mu R)(dy):=\int\mu(dx)\,R(x,dy),
\]
so that $(\mu R)(f)=\mu(R(f))$. The composition of two such operators $R_1$
and $R_2$ is the operator with kernel
\[
  (R_1R_2)(x,dz):=\int R_1(x,dy)\,R_2(y,dz),
\]
so that $(R_1R_2)(f)=R_1(R_2(f))$ and $\mu(R_1R_2)=(\mu R_1)R_2$. For a
function $g$, we also write $g\,R$ for the operator with kernel
$g(x)R(x,dy)$, so that $(gR)(f)=g\,R(f)$.

 All random variables are defined on a probability space
$(\Omega,\mathcal A,\P)$, with expectation $\E$. For $p\ge1$ and a real
random variable $X$ we write $\norm{X}_{\L_p}:=\E\big(|X|^p\big)^{1/p}$.
Unless otherwise stated, equalities and inequalities between random variables
hold pointwise on $\Omega$, that is for every $\omega\in\Omega$; those
involving conditional expectations hold $\P$-almost surely.

% ==================================================================
\section{Description of the models}\label{sec:setting}
% ==================================================================

\subsection{Feynman--Kac semigroups}\label{sec:fk}

Let $P$ be a Markov kernel on the state space $E$ of Section~\ref{sec:notation}, with
the Feller property $P(\mathcal C_b(E))\subset\mathcal C_b(E)$, and
$G\in\mathcal C_b(E)$ a strictly positive function. We consider the positive
integral operator $Q:=G\,P$, that is,
\[
  Q(x,dy):=G(x)\,P(x,dy),\qquad Q(f)=G\,P(f),
\]
and its iterates $Q^0:=\mathrm{Id}$ and $Q^{l+1}:=Q\,Q^l$, which are again
positive integral operators.
We write \[\psi_g(\mu)(dx):=g(x)\mu(dx)/\mu(g)\] for the Boltzmann--Gibbs
transformation associated with a positive function $g$. We define the
mapping $\phi$ from the set of probability measures on $E$ into itself, and
its iterates, by
\[
  \phi(\mu):=\psi_G(\mu)P=\frac{\mu Q}{\mu Q(1)},
  \qquad \phi^0:=\mathrm{Id},\qquad \phi^{l}:=\phi\circ\phi^{l-1}\quad(l\ge1).
\]
Since the normalising constants cancel, an induction on $l$ gives
\begin{equation}\label{eq:phil}
  \phi^l(\mu)=\frac{\mu Q^l}{\mu Q^l(1)}\qquad(l\ge0),
\end{equation}
where $\mu Q^l(1)>0$ because $G>0$. The Feynman--Kac flow is
$\eta_n:=\phi^n(\eta_0)$, that is, $\eta_{n+1}=\phi(\eta_n)$. We also
introduce the Markov operators
\[
  P_l(f)(x):=\frac{Q^l(f)(x)}{Q^l(1)(x)}=\phi^l(\delta_x)(f)\qquad(l\ge0).
\]
Since $Q(1)=G$, we have $P_1=P$, and $P_0$ is the identity. For $l\ge2$,
$P_l$ is not the $l$-th iterate $P^l$ of $P$, which is why we use a
subscript.

\subsection{Mean field particle models}\label{sec:particles}

The flow $\eta_{n+1}=\phi(\eta_n)$ can be written in the form
$\eta_{n+1}=\eta_nK_{\eta_n}$ with $K_\eta:=S_\eta P$, for every collection of
Markov transitions $S_\eta$, indexed by the probability measures $\eta$ on
$E$, such that
\begin{equation}\label{eq:McKean}
  \eta S_\eta=\psi_G(\eta)\implies \eta K_\eta=\phi(\eta) 
\end{equation}
 Such a collection is called a McKean
interpretation of the flow \cite[Section~2.5.3]{DelMoral2004},
\cite[Section~1.2.1]{DelMoral2013}. Two important examples are the
following.
\begin{itemize}[leftmargin=*]
  \item \emph{Acceptance--rejection selection} \cite[Section~2.4]{CDM2024}:
        for $\chi(\eta)\ge0$ such that $\chi(\eta)G\le1$,
        \[
          S_{\eta}(x,dy):=\chi(\eta)G(x)\,\delta_x(dy)
          +\big(1-\chi(\eta)G(x)\big)\,\psi_{G}(\eta)(dy).
        \]
        The case $\chi=0$ is the proportional (multinomial) selection of
        genetic algorithms, and the case $\chi>0$ is the selection with
        geometric killing used in DMC.
  \item \emph{Maximal coupling selection}
        \cite[Section~5.1]{CaffarelDelMoralGerberExcited}:
        \[
          S_\eta(x,dy):=\Big(1\wedge\frac{G(x)}{\eta(G)}\Big)\delta_x(dy)
          +\Big(1-\frac{G(x)}{\eta(G)}\Big)_+\,\psi_{(G-\eta(G))_+}(\eta)(dy),
        \]
        which is the maximal coupling of $\eta$ and $\psi_G(\eta)$; it moves
        the particles with the smallest possible probability. Here we use
        the convention $\psi_{(G-\eta(G))_+}(\eta):=\eta$ when
        $\eta\big((G-\eta(G))_+\big)=0$, that is when $G$ is
        $\eta$-almost surely constant.
\end{itemize}

The mean field particle model with $N$ particles associated with a McKean
interpretation is the Markov chain
$\xi^{(N)}_n=(\xi^{N,i}_n)_{1\le i\le N}\in E^N$ such that
$\xi^{N,1}_0,\dots,\xi^{N,N}_0$ are i.i.d.\ with law $\eta_0$ and, given
$\xi^{(N)}_n$, the $\xi^{N,i}_{n+1}$ are conditionally independent with
respective laws $\delta_{\xi^{N,i}_n}K_{\eta^N_n}$, where
\[
  \eta^N_n:=\frac1N\sum_{i=1}^N\delta_{\xi^{N,i}_n}
\]
is the occupation measure of the particles. Since $N$ is fixed throughout the
analysis, we simply write $\xi_n=(\xi^i_n)_{1\le i\le N}$ instead of
$\xi^{(N)}_n=(\xi^{N,i}_n)_{1\le i\le N}$; the dependence on $N$ remains
apparent in the notation $\eta^N_n$. The results of this article hold for
every McKean interpretation satisfying \eqref{eq:McKean}. The analysis only
uses two properties of the particles: given the past, they are conditionally
independent, and their conditional mean occupation measure is the image of the previous
one by the Feynman--Kac map $\phi$ (see \eqref{eq:defmu} below). The results therefore hold for every particle model
with these two properties with respect to a filtration containing the
natural filtration $\Ta_n$ of the particles, defined below; this is used for the genealogical trees of
Section~\ref{sec:genealogy}.

We let \[\Ta_n:=\sigma(\xi_0,\dots,\xi_n)\] with $\Ta_{-1}$ trivial, and we
use the convention $\phi(\eta^N_{-1}):=\eta_0$, and accordingly
$\phi^{l+1}(\eta^N_{-1}):=\phi^l(\eta_0)$ for $l\ge0$. 

For every $k\ge0$,
conditionally on $\Ta_{k-1}$, the $\xi_k^i$ are independent with respective
laws $\delta_{\xi^i_{k-1}}K_{\eta^N_{k-1}}$ (with law $\eta_0$ when $k=0$).
Since $\eta K_\eta=\phi(\eta)$, for every $k\ge1$ and every measurable
function $f\ge0$ we have
\begin{equation}\label{eq:defmu}
  \E\big[\eta^N_k(f)\,\big|\,\Ta_{k-1}\big]
  =\frac1N\sum_{i=1}^N\delta_{\xi^i_{k-1}}K_{\eta^N_{k-1}}(f)
  =\eta^N_{k-1}K_{\eta^N_{k-1}}(f)=\phi(\eta^N_{k-1})(f)\in[0,\infty],
\end{equation}
by monotone convergence when $f$ is unbounded, and
$\E[\eta^N_0(f)]=\eta_0(f)=\phi(\eta^N_{-1})(f)$ with the above convention.
For every $k\geq 0$, the local sampling errors are the random signed measures
\begin{equation}\label{eq:def-DNk}
  D^N_k:=\eta^N_k-\phi(\eta^N_{k-1})\implies D^N_0=\eta^N_0-\eta_0 .
\end{equation}

\subsection{Path-space and historical models}\label{sec:genealogy}

\subsubsection{Feynman--Kac path measures}

 We follow the path-space notation of \cite[Chapter~15]{DelMoral2013}. For $n\ge0$ we denote by $E_n:=E^{n+1}$,
the set of paths $\bfx_n=(x_0,\dots,x_n)$. The unnormalised Feynman--Kac
path measure is
\[
  \Gamma_n(d(x_0,\dots,x_n)):=\eta_0(dx_0)\,Q(x_0,dx_1)\cdots Q(x_{n-1},dx_n),
 \]
 and the normalised one is
 \[
  \QQ_n:=\frac{\Gamma_n}{\Gamma_n(1)}\quad\textup{with}\quad \Gamma_n(1)=\eta_0Q^n(1)\in(0,\infty).
  \]
   In other words, if $(X_n)_{n\ge0}$
is a Markov chain with transition $P$ and initial law $\eta_0$, then
\[\Gamma_n(F_n)=\E\big[F_n(X_0,\dots,X_n)\prod_{0\le q<n}G(X_q)\big]\] for
every function $F_n\ge0$ on $E_n$, and $\QQ_n$ is the law of the trajectory
of the chain weighted by its survival up to time $n$. For a function $f$ on
$E$ and $0\le k\le n$, we denote by $f_{[k]}$ the function on $E_n$ defined
by $f_{[k]}(\bfx_n):=f(x_k)$. Then $\QQ_n(f_{[n]})=\eta_n(f)$ and,
conditioning on $X_k$ and using the Markov property,
\begin{equation}\label{eq:path-marginal}
  \QQ_n(f_{[k]})=\frac{\eta_k\big(f\,Q^{n-k}(1)\big)}{\eta_k\big(Q^{n-k}(1)\big)}
  \qquad(0\le k\le n).
\end{equation}
More generally, for $0\le k\le n$ we let $E_{k,n}:=E^{n-k+1}$ be the set of path
segments $(y_k,\dots,y_n)$ between the times $k$ and $n$, so that $E_n=E_{0,n}$,
and we denote by $\mathcal B_{[k,n]}$ the set of functions $F_{k,n}$ on $E_n$
of the form
\[
F_{k,n}(x_0,\dots,x_n)=f_{k,n}(x_k,\dots,x_n),
\]
for some measurable function $f_{k,n}$ on $E_{k,n}$ with
$\norm{f_{k,n}}_\infty\le1$. For instance, if
$\norm{f}_\infty\vee\norm{g}_\infty\le1$, then $f_{[k]}\in\mathcal B_{[k,n]}$
with $f_{k,n}(y_k,\dots,y_n)=f(y_k)$, and $f_{[k]}\,g_{[l]}\in\mathcal B_{[k,n]}$
for $k\le l\le n$, with $f_{k,n}(y_k,\dots,y_n)=f(y_k)\,g(y_l)$.

\subsubsection{Genealogical tree models}

 The historical process of the chain
$X_n$ is the Markov chain \[\Xa_n:=(X_0,\dots,X_n)\] on the path spaces
$E_n$. We denote by $\Ga_n:=G_{[n]}$ the potential function on $E_n$ defined by
\[\Ga_n(x_0,\dots,x_n):=G(x_n).\] For $0\le q\le n$ and
functions $F_n$ on $E_n$ we consider the path-space operators
\[
  \Qa_{q,n}(F_n)(\bfx_q):=\E\Big(F_n(\Xa_n)\prod_{q\le l<n}\Ga_l(\Xa_l)\,\Big|\,\Xa_q=\bfx_q\Big)
\]
as well as the normalised operators
\begin{equation}\label{eq:Pa-qn}
\begin{aligned}
  &\Pa_{q,n}(F_n):=\frac{\Qa_{q,n}(F_n)}{\Qa_{q,n}(1)}
  \quad\textup{with}\quad
  \Ga_{q,n}:=\Qa_{q,n}(1)\\[3pt]
  &\implies \quad\Gamma_n=\Gamma_q\Qa_{q,n}\andd\Qa_{q,n}=\Ga_{q,n}\,\Pa_{q,n}.
\end{aligned}
\end{equation} They are the path-space counterparts of
$Q^{n-q}$, $P_{n-q}$ and $Q^{n-q}(1)$. By the Markov property, the multi-step
potential $\Ga_{q,n}$ only depends on the terminal state:
\begin{equation}\label{eq:Gqn}
  \Ga_{q,n}(\bfx_q)=\E\Big(\prod_{q\le r<n}G(X_r)\,\Big|\,X_q=x_q\Big)=Q^{n-q}(1)(x_q).
\end{equation}
 For one time step we simply write \[
\begin{aligned}
  &\Qa_n:=\Qa_{n-1,n}\quad\textup{and}\quad \Pa_n:=\Pa_{n-1,n}\\[3pt]
  &\Longrightarrow\Qa_n(F_n)=\Ga_{n-1}\,\Pa_n(F_n)\quad\textup{and for $q<n$}\quad\Qa_{q,n}=\Qa_{q+1}\cdots\Qa_n
\end{aligned}\]
Observe that
\[
  \Pa_n(\bfx_{n-1},d\mathbf{y}_n)=\delta_{\bfx_{n-1}}\big(d(y_0,\dots,y_{n-1})\big)\,P(x_{n-1},dy_n)
\]
is the transition of the historical process, which extends a path by an
elementary move of its terminal state.

The Feynman--Kac path measures
are the marginal Feynman--Kac measures of Section~\ref{sec:fk}
associated with the historical process: replacing $X_n$ by $\Xa_n$, the
potential $G$ by $\Ga_n$ and $E$ by $E_n$, the measures $\eta_n$ become
$\QQ_n$. More precisely, let $\Psi_{F}$ denote the Boltzmann--Gibbs
transformation $\psi_{F}$ of Section~\ref{sec:fk} for measures on path
spaces. For every $n\ge1$ and every probability measure $\mu_{n-1}$ on $E_{n-1}$ we set
\[
  \Phi_n(\mu_{n-1}):=\Psi_{\Ga_{n-1}}(\mu_{n-1})\,\Pa_n
  =\frac{\mu_{n-1}\Qa_n}{\mu_{n-1}\Qa_n(1)} ,
  \qquad\textup{so that}\qquad
  \QQ_{n}=\Phi_n(\QQ_{n-1}).
\]
As in \eqref{eq:phil}, the corresponding semigroup is defined for
$0\le q\le n$ and every probability measure $\mu_q$ on $E_q$ by
\begin{equation}\label{ref-Phi-path-sg}
  \Phi_{q,n}(\mu_q):=\frac{\mu_q\Qa_{q,n}}{\mu_q(\Ga_{q,n})}
  =\Psi_{\Ga_{q,n}}(\mu_q)\,\Pa_{q,n},
\end{equation}
with the convention that $\Phi_{n,n}$ is the identity. Observe that for every $q<n$ we have
\[\Phi_{q,n}=\Phi_n\circ\Phi_{n-1}\circ\cdots\circ\Phi_{q+1}\implies \Phi_{n-1,n}=\Phi_n  \quad\textup{and}\quad \QQ_n=\Phi_{q,n}(\QQ_q).
\]

 Any particle interpretation of the
flow $\eta_n$ can thus be run with the historical process in place of the
Markov chain \cite[Chapter~3]{DelMoral2004}, \cite[Chapter~15]{DelMoral2013},
\cite{DelMoralMiclo2001}: the particles are paths
\[
  \zeta^i_n:=\big(\xi^i_{0,n},\xi^i_{1,n},\dots,\xi^i_{n,n}\big)\in E_n,
  \qquad 1\le i\le N,
\]
the selection step selects these paths according to the potential $G$
evaluated at their terminal states, and the mutation step extends each
selected path by an elementary $P$-move of its terminal state, keeping its
past unchanged. Formally, for every $n\ge0$, let $\Sa_{n,\mu_n}$ be Markov
transitions on $E_n$, indexed by the probability measures $\mu_n$ on $E_n$,
such that $\mu_n\Sa_{n,\mu_n}=\Psi_{\Ga_n}(\mu_n)$; for instance, the two
selections of Section~\ref{sec:particles} written with $\Ga_n$ in place of
$G$. For $n\ge 0$ and probability measures $\mu_n$ on $E_{n}$ we set
\[
  \Ka_{n+1,\mu_n}:=\Sa_{n,\mu_n}\,\Pa_{n+1}
  \quad\Longrightarrow\quad
  \mu_n\Ka_{n+1,\mu_n}=\Phi_{n+1}(\mu_n).
\]
The above formula is the path-space counterpart of the transitions $K_\eta=S_\eta P$
and of \eqref{eq:defmu}. The genealogical tree model is the mean field
particle model of Section~\ref{sec:particles} associated with these
transitions: the $\zeta^i_{0}$ are i.i.d.\ with law $\eta_0$ and, given the
paths up to time $n-1$, the $\zeta^i_{n}$ are conditionally independent with
laws $\delta_{\zeta^i_{n-1}}\Ka_{n,\QQ^N_{n-1}}$, where
\[
  \QQ^N_n:=\frac1N\sum_{i=1}^N\delta_{\zeta^i_{n}}
\]
is the occupation measure of the genealogical tree. The paths $\zeta^i_{n}$
are the ancestral lines of their terminal states $\xi^i_n:=\xi^i_{n,n}$, and
the occupation measure at
time $k$ of the ancestors of the individuals alive at time $n$ is given by
\[\QQ^N_n(f_{[k]})=\frac1N\sum_i f(\xi^i_{k,n})\Longrightarrow \QQ^N_n(f_{[n]})=\eta^N_n(f).\]

We let $\La_n:=\sigma\big(\zeta_q,\ q\le n\big)$, where
$\zeta_q:=(\zeta^i_q)_{1\le i\le N}$. Everything works as before, with the
historical paths in place of the particles. Since the potentials $\Ga_n$ only
depend on the terminal states, the terminal states $\xi^i_n$ form a particle
model of the flow $\eta_n$ with the two properties of
Section~\ref{sec:particles}, with respect to the filtration $\La_n$, so
that all the results of this article apply to them. For the two selections
of Section~\ref{sec:particles}, they are exactly the particle model of
Section~\ref{sec:particles} with the same selection.
The local sampling errors of the genealogical tree model
are the random signed measures on $E_n$
\[
  \mathbb D^N_n:=\QQ^N_n-\Phi_n(\QQ^N_{n-1})\andd
  \qquad \mathbb D^N_0:=\QQ^N_0-\eta_0 \quad
\Longrightarrow\quad \mathbb D^N_n(f_{[n]})=D^N_n(f).
\] 
They satisfy the conditional Marcinkiewicz--Zygmund estimates
\eqref{eq:path-MZ} of Appendix~\ref{app:MZ}.

% ==================================================================
\section{Statement of the main results}\label{sec:results}
% ==================================================================

\subsection{Lyapunov conditions and ground state}\label{sec:assumptions}

\begin{definition}\label{def:QLyap}
A function $U\in\mathcal C_\infty(E)$ is called a \emph{$Q$-Lyapunov
function} if:
\begin{enumerate}[label=(\roman*)]
  \item There exist $\epsilon_U\in[0,1)$ and $c_U<\infty$ such that
        $P(U)\le\epsilon_UU+c_U$;
  \item We have $Q(U)/U\le\Theta_U$ for some $\Theta_U\in\mathcal C_0(E)$;
  \item There exists a compact set $\Lambda_U\subset E$ such that, for all
        $x,y\in E$,
        \[
          \big(G(x)-G(y)\big)
          \big(\ind_{E\setminus\Lambda_U}(x)\,U(x)-\ind_{E\setminus\Lambda_U}(y)\,U(y)\big)\le0 .
        \]
\end{enumerate}
\end{definition}

Condition (i) is a drift condition for the free evolution $P$, (ii) is the
Lyapunov condition for the positive operator $Q$, and (iii) is a
monotonicity condition between the potential and $U$ outside a compact set;
they correspond to conditions (1), (4) and (6) of \cite{CDM2024}. When
$G\in\mathcal C_0(E)$, (ii) follows from (i), since
$Q(U)/U\le G\,(\epsilon_U+c_U)$; see also
\cite[Section~4]{ArnaudonDelMoralOuhabaz2023} for general principles to
design Lyapunov functions for positive semigroups. 

Condition (iii) is
preserved by increasing transformations: if $g:[0,\infty)\to[0,\infty)$ is
non-decreasing with $g(0)=0$, then (iii) holds with $U$ replaced by $g\circ U$
and the same compact set $\Lambda_U$. Condition (iii) is only used in
Lemma~\ref{lem:lyap}(i), through
Chebyshev's covariance inequality; the
rest of the analysis only uses the
resulting one-step estimate
\eqref{eq:lstep} with $l=1$. Any
condition yielding this estimate, with
$a_U$ replaced by some finite constant,
can be used instead.

For a $Q$-Lyapunov function $U$, the constants $\epsilon_U,c_U,\Lambda_U$
are not unique; we fix one choice once and for all, and set
\begin{equation}\label{def-au}
  a_U:=\frac{\epsilon_U\sup_{\Lambda_U}U+c_U}{1-\epsilon_U},
\end{equation}
with the convention $\sup_{\emptyset}U:=0$. For a given initial
distribution $\eta_0$ with $\eta_0(U)<\infty$ we also set
\begin{equation}\label{def-upsU}
  \upsilon_U:=\eta_0(U)+a_U .
\end{equation}
Note that $a_U$ only depends on the model and on $U$, while $\upsilon_U$
also depends on $\eta_0$. Our first assumption is the following.

\begin{assumption}[Lyapunov structure]\label{A:lyap}
We have \[P(x,dy)=p(x,y)\,\nu(dy)\] for some non-zero Radon measure $\nu$ on $E$
and some measurable function $p$ such that, for every non-empty compact set
$\Lambda\subset E$,
\[
  0<\inf_{\Lambda\times \Lambda}p\le\sup_{\Lambda\times \Lambda}p<\infty .
\]
In addition, there exists a $Q$-Lyapunov function.
\end{assumption}

The first part of Assumption~\ref{A:lyap} only involves the model
$(p,\nu)$. Throughout the paper, $V$ denotes a fixed $Q$-Lyapunov function,
and Assumptions~\ref{A:ground} and \ref{A:mom} below refer to this function.
Since every compact set is contained in some sub-level set $\{V\le r\}$, and
these sets are compact, the local condition on $p$ is equivalent to
$$0<\inf_{\{V\le r\}^2}p\le\sup_{\{V\le r\}^2}p<\infty$$ for every $r\ge1$
such that $\{V\le r\}\neq\emptyset$. Moreover $\nu(\{V\le r\})<\infty$ since
$\nu$ is a Radon measure, and, since $\nu\neq0$ and $E=\bigcup_{r\ge1}\{V\le r\}$
is an increasing union, we can fix $r_1\ge1$ such that
$\nu(\{V\le r\})>0$ for all $r\ge r_1$.

As shown in the next lemma, under Assumption~\ref{A:lyap} the operator $Q$ has a leading eigen-triple.

\begin{lemma}[Leading eigen-triple]\label{lem:eigen}
Under Assumption~\ref{A:lyap}, there exist $\lambda>0$, $\eta_\infty\in\PV$ and
$h\in\BV$ such that
\[
Q(h)=\lambda h,\qquad \eta_\infty Q=\lambda\,\eta_\infty\qquad\text{and}\qquad
\eta_\infty(h)=1.
\]
In addition, $h>0$ and $\inf_{\{V\le r\}}h>0$ for every $r\ge1$. The measure
$\eta_\infty$ is the unique fixed point of $\phi$ in $\PV$, and we have
\[
\lambda=\eta_\infty(G),\qquad
\eta_\infty=\lim_{n\to\infty}\phi^n(\delta_x)\quad\text{for every }x\in E,
\qquad
h=\lim_{l\to\infty}\lambda^{-l}\,Q^l(1).
\]
In particular, the eigen-triple does not depend on the choice of the
$Q$-Lyapunov function $V$.
\end{lemma}

\begin{proof}
The proof is given in Appendix~\ref{app:proof-eigen}.
\end{proof}

For $l\ge0$, the normalised potentials are the functions
\begin{equation}\label{eq:defH}
  H_l:=\frac{Q^l(1)}{\lambda^l}=\frac{Q^l(1)}{\eta_\infty Q^l(1)} \quad\Longrightarrow\quad
  \eta_\infty(H_l)=1 .
\end{equation}
For every probability measure $\mu$, we also have the formula 
\[\phi^l(\mu)=\psi_{H_l}(\mu)\,P_l.\]
Since $Q^l(h)=\lambda^lh$, formula
\eqref{eq:phil} gives \[\phi^l(\mu)(h)=\lambda^l\mu(h)/\mu Q^l(1).\]
This yields for every probability measure $\mu$ with $\mu(h)<\infty$  the formula
\begin{equation}\label{eq:Hident}
  \mu(H_l)=\frac{\mu(h)}{\phi^l(\mu)(h)}
  \quad\textup{and therefore}\quad
  H_l=\frac{h}{P_l(h)}.
\end{equation}
These equivalent
expressions of $H_l$ in terms of the ground state are the key to our
analysis.

Our second assumption is a lower bound on the ground state in terms of $V$.

\begin{assumption}[Ground state]\label{A:ground}
There exist $\kappa>0$ and $c_h>0$ such that $h\ge c_h\,V^{-\kappa}$ on $E$.
\end{assumption}
\begin{remark}\label{rem:CDM-inverse}
For time-homogeneous models, the inverse moment condition
\cite[eq.~(20)]{CDM2024} can be relaxed into \cite[eq.~(21)]{CDM2024},
which reads $Q(W)\ge\lambda W$ and $W^{-\alpha}\le\bar W$ for some
$W\in\CV$, some $\alpha\in(0,1]$ and some $Q$-Lyapunov function $\bar W$.
This condition implies
\[
h\ \ge\ \frac{W}{\eta_\infty(W)}\ \ge\ \frac{\bar W^{-1/\alpha}}{\eta_\infty(W)},
\]
since $\lambda^{-l}Q^l(W)\ge W$ and $\lambda^{-l}Q^l(W)=H_l\,P_l(W)\to\eta_\infty(W)\,h$
by Lemma~\ref{lem:eigen}. Hence it implies Assumption~\ref{A:ground} as soon
as $\bar W$ is dominated by a power of $V$. Conversely, since $Q(h)=\lambda h$,
Assumption~\ref{A:ground} is this condition with $W=h$,
$\alpha=\min(1,1/\kappa)$ and $\bar W=c\,V^{\kappa\alpha}$, which is a
$Q$-Lyapunov function by Proposition~\ref{prop:A3}(i), except that $h$ is
not required to be continuous.
\end{remark}

The ground state is usually not known explicitly. Based on the observation that the eigen-equation
$h=\lambda^{-1}Q(h)$ transfers Assumption~\ref{A:ground} to a one-step
condition on the model, the next results provide verifiable sufficient conditions for this assumption to hold.

\begin{proposition}\label{prop:A2}
Assume \ref{A:lyap}, and let $r_0\ge r_1$, $\kappa>0$ and $c_{\rm acc}>0$ satisfy
\begin{equation}\label{eq:accessibility}
  G(x)\,\inf_{y\in\{V\le r_0\}}p(x,y)\ \ge\ c_{\rm acc}\,V(x)^{-\kappa}
  \qquad\text{for all }x\in E .
\end{equation}
Then Assumption~\ref{A:ground} holds with the parameter $\kappa$ and the constant
\[
c_h=c_{\rm acc}\,\nu(h\ind_{\{V\le r_0\}})/\lambda>0.
\]
\end{proposition}
\begin{proof}
The proof is given in Appendix~\ref{app:proofs-setting}.
\end{proof}

Condition \eqref{eq:accessibility} says that, starting from any point, the
probability of reaching a fixed compact set in one step, weighted by the
potential, does not decay faster than a negative power of the Lyapunov
function. This condition is easily checked for Gaussian-type transitions
(Section~\ref{sec:examples}).

\begin{proposition}\label{prop:sub}
Assume \ref{A:lyap}, and let $\varphi:E\rightarrow(0,1]$ be a measurable function and $K_0\subset E$ be a compact set such that
\begin{equation}\label{eq:sub}
G~P(\varphi)\ \ge\ \norm{G}_\infty\,\varphi\qquad\mbox{on }E\setminus K_0.
\end{equation}
Then, there exists a constant $c>0$ such that $h\geq c\,\varphi$. In particular, if $\varphi=V^{-\kappa}$ for some $\kappa>0$, then Assumption~\ref{A:ground} holds with the parameter $\kappa$ and the constant
$c_h=\inf_{\{V\le r\}}h>0$, for every $r\ge(1+c_V)/(1-\epsilon_V)$ such that
$K_0\subset\{V\le r\}$.
\end{proposition}
\begin{proof}
The proof is given in Appendix~\ref{app:proofs-setting}.
\end{proof}

If $g:E\rightarrow[0,\infty)$ is a measurable function then, by Jensen's
inequality $P(e^{-g})\ge e^{-P(g)}$, condition \eqref{eq:sub} holds with
$\varphi=e^{-g}$ as soon as
\begin{equation}\label{eq:sub-g}
g-P(g)\ \ge\ \log\big(\norm{G}_\infty/G\big)\qquad\mbox{outside a compact set.}
\end{equation}
Based on this observation, we have the following convenient result for
checking Assumption~\ref{A:ground}.

\begin{corollary}\label{cor:drift}
Assume \ref{A:lyap}, and let $U:E\rightarrow[0,\infty)$ be a measurable
function and $\gamma>0$ be such that
\[
\log\big(\norm{G}_\infty/G\big)\ \le\ \gamma\,\big(U-P(U)\big)\qquad\mbox{outside a compact set.}
\]
Then, $h\ge c\,e^{-\gamma U}$ for some $c>0$. If, in addition,
$U\le a\log V+b$ for some constants $a>0$ and $b\in\R$, then
Assumption~\ref{A:ground} holds with $\kappa=a\gamma$ and $c_h=c\,e^{-\gamma b}$.
\end{corollary}

\begin{proof}
The function $g:=\gamma U\ge0$ satisfies \eqref{eq:sub-g}, and thus
Proposition~\ref{prop:sub} applies to $\varphi=e^{-g}$. If $U\le a\log V+b$,
then $e^{-\gamma U}\ge e^{-\gamma b}\,V^{-a\gamma}$.
\end{proof}

\begin{remark}\label{rem:why-drift}
The criteria of Proposition~\ref{prop:sub} and Corollary~\ref{cor:drift} do
not use any lower bound on the density $p$, and they behave well in the
small time step regime of DMC. Consider a potential $G(x)=e^{-\delta W(x)}$,
with $W$ bounded below, and a mutation $P$ discretising a diffusion with
generator $\mathcal L$ over a time step $\delta$. Then
\[
\log\big(\norm{G}_\infty/G\big)=\delta\,\big(W-\inf W\big)
\andd
U-P(U)\approx-\delta\,\mathcal L U ,
\]
so that the condition of Corollary~\ref{cor:drift} is, at leading order,
the drift condition
\[
W-\inf W\ \le\ \gamma\,(-\mathcal L U)\qquad\textup{outside a compact set}
\]
for the continuous-time dynamics, with a constant $\gamma$ that does not
depend on $\delta$. In contrast, the accessibility condition
\eqref{eq:accessibility} requires the particles to reach a compact set in a
single step, at a cost of order $e^{-c|x|^2/\delta}$ for Gaussian mutations
with covariance $\delta I$, so that it yields an exponent $\kappa$ of order
$1/\delta$. Since $\kappa$ enters the order $\bar\beta$ of the inverse
moments, the decay rate of the local errors on the bad event and the
exponent $\kappa_m$, only the drift criterion yields constants that remain
bounded as $\delta\to0$; see Remark~\ref{rem:gauss-drift}.

This form of the condition also explains the role of the guiding function.
Without a guiding function, $\mathcal L=\frac12\Delta$ and, for
$U(x)=|x|^2$, we have $-\mathcal LU=-d<0$: the mutation provides no
confinement, and the condition fails for every unbounded $W$, in agreement
with Section~\ref{sub:comments_g}. In importance-sampled DMC, the potential
$W$ is replaced by the local energy $E_L$, and $\mathcal L$ is the generator
of the guided diffusion. For the quartic oscillator with the guiding
function of Section~\ref{sec:quartic}, $E_L$ grows quadratically at
infinity, while $-\mathcal LU(x)=2|x|^3-d$ grows cubically, so that the
condition holds for every $\gamma>0$.
\end{remark}

Our last assumption is a moment condition on the initial distribution and on the Markov transition $P$.

\begin{assumption}[Moments]\label{A:mom}
Let $m\ge2$ be a real number and $s\in(0,1]$. We say that Assumption~\ref{A:mom}$_{m,s}$
holds if there exists a $Q$-Lyapunov function $\bar V$ such that
\[V^{2ms}\le\bar V\quad \textup{and we have} \quad\eta_0(V)\vee\eta_0(\bar V)<\infty.
\]
\end{assumption}

In the results below, $m$ is the order of the $\L_m$-norm
$\E\big(|\eta^N_n(f)-\eta_n(f)|^m\big)^{1/m}$ of the error, $V^s$ is the
growth allowed for the test functions $f$, and $\bar V$ always denotes the
function of Assumption~\ref{A:mom}$_{m,s}$. This assumption is easy to
satisfy, as it is mostly a matter of choosing the Lyapunov function $V$.

\begin{proposition}\label{prop:A3}
\begin{enumerate}[label=(\roman*)]
  \item Let $V_0$ be a $Q$-Lyapunov function and $\iota\ge1$. Then $V_0^{1/\iota}$ is a
        $Q$-Lyapunov function. In
        particular, if $\eta_0(V_0)<\infty$, then $V:=V_0^{1/(2m)}$ is a
        $Q$-Lyapunov function and Assumption~\ref{A:mom}$_{m,1}$ holds with
        $\bar V:=V_0$. In addition
        Assumption~\ref{A:ground} for $V$ takes the form $h\ge c_hV_0^{-\kappa/(2m)}$.
  \item Assume $G\in\mathcal C_0(E)$, and let $V\in\mathcal C_\infty(E)$ and
        $\iota>0$ be such that \[P(V^\iota)\le\epsilon\,V^\iota+c\] for some
        $\epsilon\in[0,1)$, $c<\infty$, and such that
        Definition~\ref{def:QLyap}(iii) holds for $V$. Then $V^\iota$ is a
        $Q$-Lyapunov function. In particular, if $V$ is a $Q$-Lyapunov
        function, $\iota=2ms$ and $\eta_0(V)\vee\eta_0(V^\iota)<\infty$,
        Assumption~\ref{A:mom}$_{m,s}$ holds with $\bar V:=V^\iota$. The
        condition $\eta_0(V)<\infty$ follows from $\eta_0(V^\iota)<\infty$
        when $\iota\ge1$.
\end{enumerate}
\end{proposition}
\begin{proof}
The proof is given in Appendix~\ref{app:proofs-setting}.
\end{proof}

\begin{remark}\label{rem:CDM-moments}
The moment condition \cite[eq.~(22)]{CDM2024} asks that $V^{2ms'}$ be
dominated by a $Q$-Lyapunov function $\bar V$ for some $s'>0$ (in our
notation), and the result of \cite{CDM2024} is then stated for
$f\in\mathcal C_{V^{s'/2}}(E)$. Its proof uses the $V$-norm contraction
estimate \eqref{eq:contraction} below, which requires $\norm{f}_V<\infty$.
The class effectively covered is thus $\mathcal C_{V^{\min(1,s'/2)}}(E)$.
Since $V\ge1$, the same condition holds with $s'$ replaced by
$s:=\min(1,s')\in(0,1]$. Consequently, Assumption~\ref{A:mom}$_{m,s}$ is
satisfied under the conditions for which the result of \cite{CDM2024} is
stated.
\end{remark}

\subsection{Uniform-in-time estimates}\label{sec:main-flow}\label{sec:constants}

\paragraph{Convention on constants.} Unless otherwise stated, from now on $c,c',c_1,c_2,\dots$ denote finite positive
constants whose values may change from line to line. They only depend on
the model, that is, on $(P,G,\nu,V,\bar V)$, and on the constants appearing
in Assumptions \ref{A:lyap}--\ref{A:mom}$_{m,s}$. They do not depend on the
time parameters $k,l,n$, on the number $N$ of particles, on the McKean
interpretation, on the test function $f$, nor on the initial distribution
$\eta_0$, whose influence is always written explicitly. For a parameter
$a$, $c_a$ denotes such a constant that also depends on $a$. In particular,
the constants of the $\L_m$ estimates are denoted $c_m$, and those which also depend on the exponent $s$ of
Assumption~\ref{A:mom}$_{m,s}$ are denoted $c_{m,s}$. Numerical indices, as in $c_1,c_2$ or
$c_{1,m},c_{2,m}$, are mere labels, valid only within a given proof or
chain of inequalities: they are used to distinguish constants appearing in
the same line or in neighbouring estimates.

The constants which carry a name, such as $\epsilon_U,c_U,a_U$ of
Definition~\ref{def:QLyap} and \eqref{def-au}, are fixed where they are
introduced and keep their value throughout the article.

\begin{theorem}\label{thm:main}
Let $m\ge2$ and assume \ref{A:lyap}, \ref{A:ground} and
\ref{A:mom}$_{m,1}$. For
every $f\in\mathcal B_{V,1}(E)$ and any number of particles $N\ge1$, we have
\begin{equation}\label{def-refkappam}
  \sup_{n\ge0}\ \E\big(|\eta^N_n(f)-\eta_n(f)|^m\big)^{1/m}
  \le\frac{c_m}{\sqrt N}~\eta_0(\bar V)^{\kappa_m}\quad \text{with}\quad \kappa_m:=2(1+\kappa)+1/m .
\end{equation}
\end{theorem}
\begin{proof}
The proof is given in Section \ref{sec:proof}.
\end{proof}

In this estimate, $\bar V$ is the $Q$-Lyapunov function of
Assumption~\ref{A:mom}$_{m,1}$, which dominates $V^{2m}$. Since the
constant $c_m$ depends neither on $\eta_0$ nor on the McKean interpretation
(Section~\ref{sec:constants}), the bound is uniform over all the McKean
interpretations of Section~\ref{sec:particles}, and over any family of
initial distributions $\eta_0$ along which $\eta_0(\bar V)$ remains bounded.

When $V^{2m}$ is not dominated by a $Q$-Lyapunov function but $V^{2ms}$ is,
for some $s\in(0,1)$, the theorem applies to the smaller power $V^s$ of $V$.

\begin{corollary}\label{cor:power}
Let $m\ge2$ and assume \ref{A:lyap}, \ref{A:ground} and
\ref{A:mom}$_{m,s}$ for some $s\in(0,1]$. For every
$f\in\mathcal B_{V^s,1}(E)$ and any $N\ge1$, we have the uniform estimate
\[
  \sup_{n\ge0}\ \E\big(|\eta^N_n(f)-\eta_n(f)|^m\big)^{1/m}
  \le\frac{c_{m,s}}{\sqrt N}\,\big(\eta_0(V)+\eta_0(\bar V)\big)^{\kappa_{m,s}}
  \qquad\text{with}\qquad \kappa_{m,s}:=2(1+\kappa)/s+1/m.
\]
\end{corollary}
\begin{proof}
The proof is given in Section \ref{sec:proof}.
\end{proof}

Combined with the exponential stability of the Feynman--Kac flow, this gives
the convergence of the particle estimates of the quasi-invariant measure and of
the leading eigenvalue $\lambda=\eta_\infty(G)$.

\begin{corollary}\label{cor:ground}
Under the assumptions of Theorem~\ref{thm:main}, for every
$f\in\mathcal B_{V,1}(E)$, any time $n\ge0$ and any number of particles
$N\ge1$, we have
\[
  \E\big(|\eta^N_n(f)-\eta_\infty(f)|^m\big)^{1/m}
  \le c_m\,\eta_0(\bar V)^{\kappa_m}\Big(\frac1{\sqrt N}+e^{-\rho n}\Big),
\]
where $\rho>0$ is the contraction rate of Lemma~\ref{lem:contraction}. In
addition, we have
\[
  \E\big(|\eta^N_n(G)-\lambda|^m\big)^{1/m}
  \le c_m\,\eta_0(\bar V)^{\kappa_m}~
  \Big(\frac1{\sqrt N}+e^{-\rho n}\Big),
\]
and both errors are of order $N^{-1/2}$ for $n\ge(2\rho)^{-1}\log N$.
\end{corollary}
  \begin{proof}
The proof is given in Section \ref{sec:proof}.
\end{proof}

These time-uniform bounds hold for every McKean interpretation satisfying
\eqref{eq:McKean}, with constants that do not depend on it. In particular
they apply to the acceptance--rejection selections used in DMC and to the
maximal coupling selection of \cite[Section~5.1]{CaffarelDelMoralGerberExcited}.
 Our analysis is restricted to time-homogeneous models $Q=G\,P$, which
excludes particle filters driven by an observation sequence.
Assumption~\ref{A:lyap} requires the mutation kernel to have a density
bounded above and below on compact sets, which excludes degenerate
mutations such as Metropolis--Hastings kernels or discretised hypoelliptic
diffusions. The potential $G$ is continuous and strictly positive; hard
killing $G=\ind_A$ is discussed in Section~\ref{sec:concluding}. The
constants depend on the contraction rate $\rho$ of the limiting flow, which
may be exponentially small in metastable situations
(Section~\ref{sec:double-well}), and the exponent of $\eta_0(\bar V)$ is not
optimised. For time discretisations of Schrödinger operators, the time-step
error is outside the scope of this article.

\subsection{Error bounds for   genealogical tree models}\label{sec:main-genealogy}

Our proof techniques, based on a localisation argument, also apply to
the ancestral lines of the particles. By \eqref{eq:path-marginal} and
\eqref{eq:defH}, for $0\le k\le n$ we have
\begin{equation}\label{eq:target-genealogy}
  \QQ_n(f_{[k]})=\psi_{H_{n-k}}(\eta_k)(f)=\frac{\eta_k(f\,H_{n-k})}{\eta_k(H_{n-k})},
\end{equation}
and this quantity is approximated by $\QQ^N_n(f_{[k]})$, the occupation
measure at time $k$ of the ancestors of the particles alive at time $n$.
More generally, for any function $F_{k,n}\in\mathcal B_{[k,n]}$, the quantity
$\QQ_n(F_{k,n})$ is approximated by the average $\QQ^N_n(F_{k,n})$ of
$F_{k,n}$ over the ancestral lines of the particles alive at time $n$.

\begin{theorem}\label{thm:genealogy}
Let $m\ge2$ and assume \ref{A:lyap}, \ref{A:ground} and \ref{A:mom}$_{m,1}$.
For the genealogical tree model of
Section~\ref{sec:genealogy}, with the exponent $\kappa_m$ of Theorem~\ref{thm:main}, for all $0\le k\le n$, $F_{k,n}\in\mathcal B_{[k,n]}$ and $N\ge1$,
\[
  \E\big(|\QQ^N_n(F_{k,n})-\QQ_n(F_{k,n})|^m\big)^{1/m}
  \le c_m\,\eta_0(\bar V)^{1+\kappa+\kappa_m}\,
  \sqrt{\frac{1+n-k}{N}}.
\]
\end{theorem}
\begin{proof}
The proof is given in Section~\ref{sec:proof-genealogy}.
\end{proof}

 Observe that only the earliest coordinate $k$ on which $F_{k,n}$ depends enters the bound provided in the theorem. For $k=n$, Theorem~\ref{thm:genealogy} is Theorem~\ref{thm:main} for bounded
test functions, up to the exponent of $\eta_0(\bar V)$. The error grows with
the depth $n-k$ of the ancestral lines, and the bound is only informative
for $n-k$ small compared with $N$. This fact reflects the coalescence of the
ancestral lines, which occurs on time scales of order $N$, and it is the
non-compact counterpart of the linear growth of the variance of the
genealogical tree estimators with the time horizon, obtained under a uniform
positivity condition in \cite[Section~5.2]{CaffarelDelMoralGerberExcited}. As
$n-k\to\infty$, we have $H_{n-k}\to h$ and, by the
normalisation $\eta_\infty(h)=1$ of Lemma~\ref{lem:eigen}, we also have
\[
\QQ_n(f_{[k]})=\psi_{H_{n-k}}(\eta_k)(f)\longrightarrow_{n-k\to\infty}\psi_h(\eta_k)(f)\longrightarrow_{k\to\infty}\psi_h(\eta_\infty)(f)=\eta_\infty(h\,f).
\]
This is the principle of the forward walking estimators of quantum Monte Carlo.
The analysis of these estimators, and of the lagged estimators of
\cite{AwadelkarimCaffarelDelMoralJasra2025}, is carried out in the companion
article \cite{DelMoralGerberJasraLagged}.

% ==================================================================
\section{Estimates on the Feynman--Kac flow and moment bounds}\label{sec:prelim}
% ==================================================================

\subsection{Overview of our approach}\label{sec:ideas}

To understand our approach, we give some summary here,  which may illuminate the
the subsequent proofs.
The error of the
particle approximation at time $n$ is a sum, over $k\le n$, of the local
sampling errors made at time $k$ and propagated by the limiting
Feynman--Kac semigroup up to time $n$ (Section~\ref{sec:decomp}). Each term
is a ratio. Its numerator is a centred fluctuation of $N$ conditionally
independent particles: it is of order $N^{-1/2}$, and it decays exponentially
in $n-k$ by the stability of the semigroup. Its denominator is a random
normalising constant, namely the empirical average over the particles at time
$k$ of a positive weight function that measures how much the potential
favours each particle over the remaining $n-k$ steps. This denominator is
small when many particles are far away, and its inverse moments can only be
controlled at a small order: for the harmonic oscillator, the weight
functions have a Gaussian profile, and high inverse moments would require
exponential moments of the particles, which do not exist. The approach
of \cite{CDM2024} therefore interpolates between a crude bound and the
$N^{-1/2}$ bound, which produces the exponent $\beta_m$.

In this work we instead distinguish two events. On a \emph{good event}, a fixed fraction
of the particles lies in a compact set on which the weight functions are
bounded below uniformly in time; the denominator is then bounded below by a
deterministic constant, and the local error is of order $N^{-1/2}$, with
exponential decay in $n-k$. The \emph{bad event}, on which too many particles
have escaped, has a probability that decays as an arbitrarily large power
of $1/N$; this follows from a Lyapunov argument that only requires first
moments of the Lyapunov function. On this event, inverse moments of small
order suffice to retain the exponential decay, and the small probability
of the event compensates for the loss in the rate.

Both the uniform lower bound on the weight functions and the inverse moment
estimates follow from two exact identities expressing them in terms of the
ground state of the Feynman--Kac operator (see \eqref{eq:Hident}). This
makes the present approach independent of the inverse moment estimates of
\cite[Lemma~1]{CDM2024}, and yields an explicit admissible order. The use of
compact sets on which the model satisfies local minorisation conditions is
reminiscent of the level sets of \cite{Whiteley2013} and of the local
Doeblin sets of \cite{DoucMoulinesOlsson2014}, which are used there to
prove the stability of the limiting flow; here they are applied to the
particles themselves, in quantitative, non-asymptotic form.

\subsection{Moment bounds under Lyapunov conditions}

\begin{lemma}[{\cite[Lemmas~8 and~9]{CDM2024}}]\label{lem:lyap}
For every $Q$-Lyapunov function  $U$ we have the following:
\begin{enumerate}[label=(\roman*)]
  \item For every probability measure $\mu$ we have
        \[\psi_G(\mu)(U)\le\mu(U)+\sup_{\Lambda_U}U.
        \]
  \item For every probability measure $\mu$ and every $l\ge0$, we have
  \begin{equation}\label{eq:lstep}
  \phi^l(\mu)(U)\le\epsilon_U^l\,\mu(U)+(1-\epsilon_U^l)\,a_U\le\mu(U)+a_U .
  \end{equation}
  \item When $\eta_0(U)<\infty$, for every $k\geq 0$ and $N\geq 1$ we have
  \[\E[\eta^N_k(U)]\le\eta_0(U)+a_U.
  \]
\end{enumerate}
\end{lemma}

\begin{proof}
(i) Set $\bar U(x):=\ind_{E\setminus\Lambda_U}(x)\,U(x)$. Integrating the inequality
\[(G(x)-G(y))(\bar U(x)-\bar U(y))\le0\] with respect to $\mu(dx)\mu(dy)$
gives \[\mu(G\bar U)\le\mu(G)\mu(\bar U)\quad\Longrightarrow\quad
\psi_G(\mu)(\bar U)\le\mu(\bar U).
\] This yields the estimate
\[\psi_G(\mu)(U)\le\psi_G(\mu)(\bar U)+\sup_{\Lambda_U}U\le\mu(U)+\sup_{\Lambda_U}U.\]

(ii) By Definition~\ref{def:QLyap}(i), part (i) of the lemma and the definition \eqref{def-au} of $a_U$,
\begin{align*}
  \phi(\mu)(U)=\psi_G(\mu)(P(U)) &\le \epsilon_U\,\psi_G(\mu)(U)+c_U\\ &\le \epsilon_U\,\mu(U)+\epsilon_U\sup_{\Lambda_U}U+c_U=\epsilon_U\,\mu(U)+(1-\epsilon_U)a_U ,
\end{align*}
which is \eqref{eq:lstep} for $l=1$. Since this holds for every probability
measure $\mu$, iterating it with $\phi^l=\phi\circ\phi^{l-1}$ gives \eqref{eq:lstep} for every $l\ge0$.

(iii) By \eqref{eq:defmu} with $f=U$ we have
\[\E[\eta^N_k(U)\,|\,\Ta_{k-1}]=\phi(\eta^N_{k-1})(U)\in [1,\infty].\] 

Taking expectations and using \eqref{eq:lstep} with $l=1$ and $\mu=\eta^N_{k-1}$, we conclude that
\[\E[\eta^N_k(U)]=\E[\phi(\eta^N_{k-1})(U)]\le\epsilon_U~\E[\eta^N_{k-1}(U)]+(1-\epsilon_U)a_U\]
Since $\E[\eta^N_0(U)]=\eta_0(U)$, an induction on $k$ gives (iii):
\[
\E[\eta^N_k(U)]\le\epsilon_U^k\,\eta_0(U)+(1-\epsilon_U^k)\,a_U\le\eta_0(U)+a_U .
\]
\end{proof}

\begin{lemma}[Uniform moments]\label{lem:moments}
Assume \ref{A:lyap} and \ref{A:mom}$_{m,s}$ for some $m\ge2$ and
$s\in(0,1]$. For all $l,k\geq 0$ and $N\ge1$,
\begin{equation}\label{phileta}
  \E\big[\phi^{l}(\eta^N_k)(\bar V)\big]\le c\,\eta_0(\bar V).
\end{equation}
The estimate \eqref{phileta} also holds with $V^q$, $0<q\le2ms$, in place of
$\bar V$ on the left hand side only, the right hand side remaining
$c\,\eta_0(\bar V)$; it also holds with $V$ in place of $\bar V$ on both sides.
\end{lemma}

\begin{proof}
By Lemma~\ref{lem:lyap}(iii) we have
 \[\E[\eta^N_k(\bar V)]=\E[\phi(\eta^N_{k-1})(\bar V)]\le\upsilon_{\bar V}=\eta_0(\bar V)+a_{\bar V}
\] with $\upsilon_{\bar V}$ as in \eqref{def-upsU}.
 On the other hand, by Lemma~\ref{lem:lyap}(ii), for every $l\geq 0$ we have
\[
\phi^{l}(\eta^N_{k})(\bar V)\le \eta^N_{k}(\bar V)+a_{\bar V}
\quad\textup{and}\quad
\phi^{l+1}(\eta^N_{k-1})(\bar V)\le \phi(\eta^N_{k-1})(\bar V)+a_{\bar V},
\]
the second estimate covering, for $k=0$, the deterministic terms
$\phi^l(\eta_0)(\bar V)$ (recall the convention $\phi(\eta^N_{-1})=\eta_0$). Taking expectations, and using the estimate
\[
\eta_0(\bar V)+2a_{\bar V}\le(1+2a_{\bar V})\,\eta_0(\bar V),
\]
which holds since $\bar V\ge1$, we obtain \eqref{phileta}. Finally
$V^q\le V^{2ms}\le\bar V$ since $V\ge1$ and $q\le 2ms$; the claim for $V$ follows in the
same way from Lemma~\ref{lem:lyap} with $U=V$, since $\eta_0(V)<\infty$.
\end{proof}

\subsection{Lower bounds on the normalised potentials}

\begin{lemma}\label{lem:H}
Under Assumption~\ref{A:lyap}:
\begin{enumerate}[label=(\roman*)]
  \item We have the uniform estimate
  \begin{equation}\label{def-cH}
  c_H:=\sup_{l\ge0}\norm{H_l}_V<\infty.
  \end{equation}
  \item For all $l\ge0$ and $x\in E$, we have
        \[H_l(x)\ge h(x)\big/\big(\norm{h}_V\,(V(x)+a_V)\big).
        \] In particular,
        for every $r\ge1$ such that $\{V\le r\}\neq\emptyset$, we have
        \begin{equation}\label{def-varsigma-r}
          1\ \ge\ \varsigma(r):=\inf_{l\ge0}\ \inf_{\{V\le r\}}H_l
          \ \ge\ \frac{\inf_{\{V\le r\}}h}{\norm{h}_V\,(r+a_V)}\ >0 ,
      \end{equation}
      where the first inequality follows from $H_0=1$. When
      $\{V\le r\}=\emptyset$, we set $\varsigma(r):=1$.
  \item Assume~\ref{A:ground} holds for some parameters $(\kappa,c_h)$. In this case, for every $r\ge1$ we have
  \[\varsigma(r)\ge c_{h,1}\,r^{-(1+\kappa)}\quad\text{with the constant}\quad
   c_{h,1}:=\min\big(1,c_h/(\norm{h}_V(1+a_V))\big).\]
\end{enumerate}
\end{lemma}

\begin{proof}
(i) This is the second part of the conclusion (3.14) of
\cite[Lemma~3.2]{DelMoralHortonJasra2023}, with the auxiliary function $1$
and the reference measure $\eta_\infty$.
(ii) By \eqref{eq:Hident} and Lemma~\ref{lem:lyap}(ii) applied to $U=V$ and
$\mu=\delta_x$ we have
\[P_l(h)(x)=\phi^l(\delta_x)(h)\le\norm{h}_V\,\phi^l(\delta_x)(V)\le\norm{h}_V(V(x)+a_V),\]
and $H_l=h/P_l(h)$ gives the first estimate. Moreover $\norm{h}_V<\infty$ and
$\inf_{\{V\le r\}}h>0$ by Lemma~\ref{lem:eigen}, and $V+a_V\le r+a_V$ on $\{V\le r\}$,
which gives \eqref{def-varsigma-r}.
(iii) Assume \ref{A:ground} holds for some parameters $(\kappa,c_h)$. If
$\{V\le r\}=\emptyset$, then $\varsigma(r)=1\ge c_{h,1}r^{-(1+\kappa)}$, since
$c_{h,1}\le1\le r$. Otherwise, on $\{V\le r\}$ we have
$h\ge c_hV^{-\kappa}\ge c_hr^{-\kappa}$. By \eqref{def-varsigma-r} and since
$r+a_V\le r\,(1+a_V)$ for $r\ge1$,
\[
\varsigma(r)\ge\frac{c_h\,r^{-\kappa}}{\norm{h}_V\,(r+a_V)}\ge\frac{c_h}{\norm{h}_V(1+a_V)}\,r^{-(1+\kappa)}\ge c_{h,1}\,r^{-(1+\kappa)}.
\]
\end{proof}

\begin{remark}
In the time-inhomogeneous setting, the uniform local lower bound (ii) is
part of the conclusion of \cite[Lemma~3.2]{DelMoralHortonJasra2023}; in the
present setting, \eqref{eq:Hident} gives it with an explicit constant.
\end{remark}

\subsection{Exponential stability of the flow}

\begin{lemma}\label{lem:contraction}
Under Assumption~\ref{A:lyap}, there exist $c<\infty$ and $\rho>0$ such that
for all $l\ge0$ and all $\mu_1,\mu_2\in\PV$,
\[
  \norm{\mu_1P_l-\mu_2P_l}_V\le c\,e^{-\rho l}\norm{\mu_1-\mu_2}_{V/H_l} .
\]
In particular, for every $f\in\mathcal B_{V,1}(E)$ and all $x,y\in E$,
\begin{equation}\label{eq:contraction}
  \big|P_l(f)(x)-P_l(f)(y)\big|
  \le c\,e^{-\rho l}\Big(1+\frac{V(x)}{H_l(x)}\Big)\Big(1+\frac{V(y)}{H_l(y)}\Big).
\end{equation}
\end{lemma}

\begin{proof}
In \cite[Section~3.1]{DelMoralHortonJasra2023}, normalised functions and
triangular arrays of Markov operators are built from a reference measure
and a positive auxiliary function. With the reference measure
$\eta_\infty$ and the auxiliary function $1$, the normalised function
\cite[eq.~(3.1)]{DelMoralHortonJasra2023} between times $n-l$ and $n$ is
$H_l$, its value at the terminal time is $1$, and the triangular array
\cite[eq.~(3.4)]{DelMoralHortonJasra2023} over $[n-l,n]$ is $P_l$. The
first estimate is \cite[eq.~(4.16)]{DelMoralHortonJasra2023} with $u=t$.
The second estimate follows from the first one, applied with
$\mu_1=\delta_x$ and $\mu_2=\delta_y$, since
$\norm{\delta_x-\delta_y}_{V/H_l}\le V(x)/H_l(x)+V(y)/H_l(y)$.
\end{proof}

The next identity expresses the difference of two Feynman--Kac flows as a
linear functional of the difference of their initial conditions. For
probability measures $\mu,\eta\in\PV$, $l\ge0$ and $f\in\mathcal B_{V,1}(E)$ we have the decomposition
\begin{equation}\label{eq:local}
  \phi^l(\mu)(f)-\phi^l(\eta)(f)=\frac{1}{\mu(H_l)}~(\mu-\eta)J^{\eta}_l(f)
\end{equation}
with the signed integral operator
\begin{align}
  J^{\eta}_l(f)(x) &:= H_l(x)\int\psi_{H_l}(\eta)(dy)\,\big[P_l(f)(x)-P_l(f)(y)\big]\label{defJ}\\ &= H_l(x)\,\big[P_l(f)(x)-\phi^l(\eta)(f)\big]
  \Longrightarrow \eta J^{\eta}_l=0.\nonumber
\end{align}
We check this claim recalling that $\phi^l(\mu)=\psi_{H_l}(\mu)P_l$ and using the fact that
 \[\phi^l(\mu)(f)-\phi^l(\eta)(f)=\frac{1}{\mu(H_l)}~\mu\left(H_l\left[P_l(f)-\phi^l(\eta)(f)\right]\right)=\frac{\mu J^{\eta}_l(f)}{\mu(H_l)}.
\]

\begin{lemma}\label{lem:Fbound}
Under Assumption~\ref{A:lyap}, for every $\eta\in\PV$, $l\ge0$, $x\in E$ and every $f\in\mathcal B_{V,1}(E)$,
with the rate $\rho$ of Lemma~\ref{lem:contraction},
\[
  |J^{\eta}_l(f)(x)|\le c\,e^{-\rho l}\big(H_l(x)+V(x)\big)\Big(1+\frac{\eta(V)}{\eta(H_l)}\Big).
\]
In addition, we have
\begin{equation}\label{Feta-v}
\Vert J^{\eta}_l(f)\Vert_V\leq c\,e^{-\rho l}\,\Big(1+\frac{\eta(V)}{\eta(H_l)}\Big)
\end{equation}
\end{lemma}

\begin{proof}
The first estimate is checked integrating \eqref{eq:contraction} and using the formula
\[\psi_{H_l}(\eta)(V/H_l)=\eta(V)/\eta(H_l).\] 
Applying Lemma~\ref{lem:H}(i), that is $H_l\le c_H\,V$, we check that
\[
  |J^{\eta}_l(f)(x)|
  \le c\,e^{-\rho l}\,V(x)\Big(1+\frac{\eta(V)}{\eta(H_l)}\Big)\Longrightarrow \eqref{Feta-v}
\]
\end{proof}

By the definition \eqref{def-varsigma-r} of $\varsigma(r)$  for every $r\ge1$ we have
\begin{equation}\label{eq:mass}
  \mu(H_l)\ \ge\ \varsigma(r)~\mu(V\le r),
\end{equation}
since $H_l\ge\varsigma(r)$ on $\{V\le r\}$. In the spirit of the forgetting estimates of
\cite{DelMoralGerber2026}, where the role of the local sets is played by the
sub-level sets of $V$, this yields the following explicit
stability estimate.

\begin{lemma}\label{lem:stability}
Under Assumption~\ref{A:lyap}, for all $\mu,\eta\in\PV$, $r\ge1$ and $n\ge0$,
we have the Lipschitz estimate, with the rate $\rho$ of
Lemma~\ref{lem:contraction},
\begin{equation}\label{1st-expo}
  \norm{\phi^n(\mu)-\phi^n(\eta)}_V\le
  c\,e^{-\rho n}\,
  \frac{1}{\varsigma(r)\,\mu(V\le r)}
  \Big(1+\frac{\eta(V)}{\varsigma(r)\,\eta(V\le r)}\Big)~\norm{\mu-\eta}_V .
\end{equation}
Under Assumption~\ref{A:ground} we have the exponential decays
\begin{equation}\label{2nd-expo}
  \norm{\phi^n(\mu)-\phi^n(\eta)}_V\le c\,e^{-\rho n}\,
  \big(\mu(V)+\eta(V)\big)^{3+2\kappa}\,\norm{\mu-\eta}_V
\end{equation}
In addition, we have
\begin{equation}\label{3rd-expo}
  \norm{\phi^n(\mu)-\eta_\infty}_V\le c\,e^{-\rho n}\,\mu(V)^{1+\kappa}\,\norm{\mu-\eta_\infty}_V
\end{equation}
\end{lemma}

\begin{proof}
Let $f\in\mathcal B_{V,1}(E)$. By \eqref{eq:local} and the
definition of $\norm{\cdot}_V$,
\[
  \big|\phi^n(\mu)(f)-\phi^n(\eta)(f)\big|
  =\frac{|(\mu-\eta)J^{\eta}_n(f)|}{\mu(H_n)}
  \le\frac{\norm{J^{\eta}_n(f)}_V}{\mu(H_n)}\,\norm{\mu-\eta}_V .
\]
 We end the proof of \eqref{1st-expo} taking the supremum over $f$ and using \eqref{Feta-v} and \eqref{eq:mass}.

To check \eqref{2nd-expo} we set
\[R:=\mu(V)+\eta(V)\ \ge2\quad \textup{and}\quad r:=2R\Longrightarrow (\mu(V)\vee\eta(V))/r\leq 1/2 .
\]
Applying Markov's inequality and Lemma~\ref{lem:H}(iii) we have
\[\mu(V\le r)\ge1/2,\quad \eta(V\le r)\ge1/2\quad \textup{and}\quad \varsigma(r)^{-1}\le c\,R^{1+\kappa}.
\]
Hence the right hand side of \eqref{1st-expo} is bounded by
\[c\,e^{-\rho n}R^{1+\kappa}(1+R^{2+\kappa})\norm{\mu-\eta}_V\le c\,e^{-\rho n}R^{3+2\kappa}\norm{\mu-\eta}_V.
\]

For \eqref{3rd-expo}, since $\eta_\infty(H_n)=1$, \eqref{Feta-v} gives
\[\norm{J^{\eta_\infty}_n(f)}_V\le c\,\big(1+\eta_\infty(V)\big)\,e^{-\rho n},
\]
and the choice $r:=2\mu(V)$ in the proof of \eqref{2nd-expo} gives
\[\mu(H_n)\ge\varsigma(r)/2\ge c\,\mu(V)^{-(1+\kappa)}\quad
\Longrightarrow \quad \eqref{3rd-expo}.
\]
\end{proof}

\subsection{Inverse moments of the normalising constants}

\begin{lemma}\label{lem:inverse}
Assume \ref{A:lyap}, \ref{A:ground} for some $\kappa>0$ and $c_h>0$, and
$\eta_0(V)<\infty$. Set \[\bar\beta:=\min\Big(\frac12,\frac1{1+\kappa}\Big).\] For every
$\beta\in(0,\bar\beta]$, all $k,l\ge0$ and $N\ge1$, we have
\[
\E\big[\phi(\eta^N_{k-1})(H_l)^{-\beta}\big]\leq 
  \E\big[\eta^N_k(H_l)^{-\beta}\big]
  \le c\,\eta_0(V).
\]
\end{lemma}
\begin{proof}
The proof is given in Appendix~\ref{app:proof-inverse}.
\end{proof}

\begin{remark}\label{rem:inverse}
The restriction $\bar\beta\le1/2$ is only used in the proof of
Proposition~\ref{prop:bad}. Higher orders are available under stronger
moment assumptions, but small orders suffice for our purpose.
\end{remark}

% ==================================================================
\section{Stochastic perturbation analysis and localisation}\label{sec:proof}
% ==================================================================

The aim of this section is to prove Theorem~\ref{thm:main} and
Corollaries~\ref{cor:power} and~\ref{cor:ground}. We write the error of
the particles as a sum of local sampling errors propagated by the
Feynman--Kac flow, and we control the random normalising constants that
appear in these terms by localising the particles in a compact set.

More specifically, Section~\ref{sec:decomp} writes the error as a sum
of local sampling errors whose denominators are the random normalising
constants $\eta^N_k(H_{n-k})$. Sections~\ref{sec:loc}
and~\ref{sec:denominators} localise the particles in a compact set, which
bounds these denominators below outside events of probability
$O(N^{-\tau/2})$. Propositions~\ref{prop:good} and~\ref{prop:bad} estimate
the local errors on and outside the localisation event, and
Section~\ref{sec:conclusion} sums these estimates to prove the results announced in Theorem~\ref{thm:main} and in
Corollaries~\ref{cor:power} and~\ref{cor:ground}.

Throughout Sections~\ref{sec:decomp}--\ref{sec:conclusion}, $m\ge2$,
\ref{A:lyap}, \ref{A:ground} and \ref{A:mom}$_{m,1}$ hold, and
$f\in\mathcal B_{V,1}(E)$. The main notation
used in this section is collected in   Appendix~\ref{app:notation}, and below the
local sampling errors are controlled by the conditional
Marcinkiewicz--Zygmund inequality of Lemma~\ref{lem:MZ}, stated and proved
in Appendix~\ref{app:MZ}.

For the developments that follow, it is useful to observe that
\begin{equation}\label{eq:V-barV}
V\ge1\quad  \textup{and} \quad V^{2m}\le\bar V\quad
\Longrightarrow\quad V\le  V^{2m} \le\bar V\quad  \textup{and} \quad 1\leq \eta_0(V)\le\eta_0(\bar V) 
\end{equation} 
and to observe that, by Lemma~\ref{lem:moments} and Lemma~\ref{lem:lyap}(ii), for all $0<q\le2m$ and $k,l\ge0$, we have
\begin{equation}\label{eq:mom-barV}
  \E\big[\phi^l(\eta^N_k)(V^q)\big]\le c\,\eta_0(\bar V)
  \quad\textup{and}\quad
  \phi^l(\eta_0)(V^q)\le c\,\eta_0(\bar V) .
\end{equation}
In addition, by Lemma~\ref{lem:inverse}, for all $\beta\in(0,\bar\beta]$ and $k,l\ge0$, we also have
\begin{equation}\label{eq:inv-barV}
  \E\big[\phi(\eta^N_{k-1})(H_l)^{-\beta}\big]\le\E\big[\eta^N_k(H_l)^{-\beta}\big]\le c\,\eta_0(\bar V) .
\end{equation}

\subsection{A perturbation decomposition of the error}\label{sec:decomp}

For $0\le k\le n$ we introduce the triangular array of random signed
measures
\[
  D^N_{k,n}:=\phi^{n-k}(\eta^N_k)-\phi^{n-k}(\phi(\eta^N_{k-1})).
\]
With our conventions we have
\[
\begin{aligned}
  &D^N_{0,n}=\phi^n(\eta^N_0)-\phi^n(\eta_0)\quad\textup{and}\quad
D^N_{n,n}=D^N_n=\eta^N_n-\phi(\eta^N_{n-1})\quad \textup{for every $n\geq 0$}\\[3pt]
  &\Longrightarrow  \quad D^N_{k,n}=\phi^{n-k}\left(\phi(\eta^N_{k-1})+D^N_k\right)-\phi^{n-k}\left(\phi(\eta^N_{k-1})\right)
\end{aligned}\] 
 Applying \eqref{eq:local} with $l=n-k$, $\mu=\eta^N_k$ and
$\eta=\phi(\eta^N_{k-1})$, we also have
\begin{equation}\label{eq:Dkn}
  D^N_{k,n}(f)=\frac{1}{\eta^N_k(H_{n-k})}~ D^N_k(J^N_{k,n})
\quad\textup{with}\quad J^N_{k,n}:=J^{\phi(\eta^N_{k-1})}_{n-k}(f).
\end{equation}
Since $\phi^{n-k}(\eta^N_k)-\phi^{n-k+1}(\eta^N_{k-1})=D^N_{k,n}$, the
sum over $k$ telescopes and gives the decomposition
\begin{equation}\label{eq:telescope}
  \eta^N_n-\eta_n=\sum_{k=0}^nD^N_{k,n} ,
\end{equation}
which expresses the error at time $n$ as the sum of the local sampling
errors $D^N_k$ propagated by the Feynman--Kac flow over the remaining
time $n-k$. This is a discrete-time version of the stochastic interpolation
formulae of perturbation theory for nonlinear semigroups, see
\cite{DelMoralSingh2022} and the references therein. Decompositions of this
form were used in \cite{DelMoralMiclo2000} and \cite{DelMoralGuionnet2001}
to analyse the stability and the fluctuations of interacting particle
approximations of Feynman--Kac flows; see also \cite{DelMoral2004}.

\subsection{Localisation of the particles in a compact set}\label{sec:loc}

Let $\tau\ge2$ be a real number and set
\begin{equation}\label{def-Utau}
  U:=V^{1/\tau} 
\end{equation}
noting that, by Proposition~\ref{prop:A3}(i) with $\iota=\tau$, the function $U$ is a $Q$-Lyapunov
function. We fix its constants $\epsilon_U,c_U,\Lambda_U$, and thus the constant  $a_U$;
note that these constants depend on the model and on $\tau$.
By \eqref{eq:lstep} with $l=1$ and $\mu=\eta^N_{k-1}$, for every $k\ge1$, we have
\begin{equation}\label{eq:Udrift}
  \phi(\eta^N_{k-1})(U)\le\epsilon_U\,\eta^N_{k-1}(U)+(1-\epsilon_U)a_U .
\end{equation}

By Lemma~\ref{lem:lyap}(iii), we have the uniform estimate
\begin{equation}\label{eq:sup-upsU}
\sup_{k\geq 0}\E[\eta^N_k(U)]\le 
  \upsilon_U=\eta_0(U)+a_U ,
\end{equation}
with $\upsilon_U$ as in \eqref{def-upsU}.

We now consider the collection of events $\Omega_k$ defined for every $k\geq 0$ by
\begin{equation}\label{eq:defOmegak}
  \Omega_k:=\big\{\eta^N_k(U)\le \upsilon_U+1\big\}.
\end{equation}

\begin{proposition}\label{prop:concentration}
Assume \ref{A:lyap} and $\eta_0(V)<\infty$. For all $k\ge0$ and $N\ge1$,
we have
\[\P\left(\Omega_k^c\right)\le c_\tau\,\eta_0(V)/N^{\tau/2}.
\]
\end{proposition}

\begin{proof}
Using  \eqref{eq:Udrift} we check that
\[
\begin{aligned}
  &\eta^N_l(U)\le\epsilon_U\,\eta^N_{l-1}(U)+(1-\epsilon_U)a_U+D^N_l(U)\\[3pt]
  &\Longrightarrow \eta^N_k(U)\le\epsilon_U^k~\eta_0(U)+(1-\epsilon_U^k)~a_U
  +\sum_{l=0}^k\epsilon_U^{k-l}~D^N_l(U)
  \le \upsilon_U+\sum_{l=0}^k\epsilon_U^{k-l}D^N_l(U).
\end{aligned}
\]
By Lemma~\ref{lem:MZ} with $F=U$ and exponent $\tau$ in place of $m$, and
since $U^\tau=V$,
\[
  \E\left(|D^N_l(U)|^\tau\right)\le\frac{c_\tau}{N^{\tau/2}}~\E\big[\phi(\eta^N_{l-1})(V)\big].
\]
By Lemma~\ref{lem:lyap}(iii) with $U=V$, and since $\eta_0(V)\ge1$, we have
\[\E[\phi(\eta^N_{l-1})(V)]=\E[\eta^N_l(V)]\le\eta_0(V)+a_V\le(1+a_V)\,\eta_0(V),\]
so that $\E\left(|D^N_l(U)|^\tau\right)\le c_\tau\,\eta_0(V)\,N^{-\tau/2}$.
By Minkowski's inequality, we have
\[\Big\|\sum_{l=0}^k\epsilon_U^{k-l}D^N_l(U)\Big\|_{\L_\tau}\le c_\tau\,\eta_0(V)^{1/\tau}/((1-\epsilon_U)\sqrt N).\]
Finally,  Markov's inequality gives
\[\P\big(\eta^N_k(U)>\upsilon_U+1\big)
  \le\P\Big(\Big|\sum_{l=0}^k\epsilon_U^{k-l}D^N_l(U)\Big|>1\Big)
  \le\Big\|\sum_{l=0}^k\epsilon_U^{k-l}D^N_l(U)\Big\|_{\L_\tau}^{\tau}
  \le c_\tau\,\eta_0(V)/N^{\tau/2}.
\]
\end{proof}

\begin{remark}
Only first moments of $V$ enter
Proposition~\ref{prop:concentration}. This is due to the choice $U=V^{1/\tau}$: since $U^\tau=V$, the
$\tau$-th moment of $D^N_l(U)$ only involves first moments of $V$,
whatever the value of $\tau$. With $U=V$, the same argument would require
$\eta_0(V^\tau)<\infty$.
\end{remark}

\subsection{Lower bounds on the random normalising constants}\label{sec:denominators}

Consider the parameters
\begin{equation}\label{eq:def-upsUprime}
  \upsilon'_U:=\max\big(\upsilon_U,\ \epsilon_U(\upsilon_U+1)+(1-\epsilon_U)a_U\big),\qquad
  r_*:=\big(2(\upsilon_U+1)\big)^\tau,\qquad
  r'_*:=(2\upsilon'_U)^\tau.
\end{equation}
In this notation, we have \[  U:=V^{1/\tau}\Longrightarrow\{U\le2(\upsilon_U+1)\}=\{V\le r_*\}\quad\textup{and}\quad \{U\le2\upsilon'_U\}=\{V\le r'_*\}.
\] The
maximum in $\upsilon'_U$ takes care of the case $k=0$ (see
\eqref{eq:Omega-prime-0} below). By Jensen's inequality,
\[\eta_0(U)\le\eta_0(V)^{1/\tau}.
\] 
Since $\eta_0(V)\ge1$ and
$a_U\le \upsilon_U$, we have 
\[
\begin{aligned}
  &\upsilon_U=\eta_0(U)+a_U\le(1+a_U)\,\eta_0(V)^{1/\tau}\quad\textup{and}\quad
\upsilon'_U\le \upsilon_U+1\le(2+a_U)\,\eta_0(V)^{1/\tau}\\[3pt]
  &\Longrightarrow\quad r_*\vee r'_*\le c_\tau\,\eta_0(V)
\end{aligned}\] 
 Combining the right hand side estimate with Lemma~\ref{lem:H}(iii) we check that
\begin{equation}\label{eq:varsigma-M}
  \frac{1}{\varsigma(r_*)}+\frac{1}{\varsigma(r'_*)}\le c_\tau\,\eta_0(V)^{1+\kappa}.
\end{equation}

Consider the collection of $\Ta_{k-1}$-measurable events
\begin{equation}\label{eq:defOmegaprime}
  \Omega'_k:=\big\{\phi(\eta^N_{k-1})(U)\le \upsilon'_U\big\},\qquad k\ge0 .
\end{equation}
Observe that
\begin{equation}\label{eq:Omega-prime-0}
\phi(\eta^N_{-1})(U)=\eta_0(U)\le \upsilon_U\le \upsilon'_U\quad\Longrightarrow\quad  \Omega'_0=\Omega .
\end{equation}
For $k\ge1$, the estimate \eqref{eq:Udrift} implies that 
\[\textup{on $\Omega_{k-1}$ we have}\quad
\phi(\eta^N_{k-1})(U)\le\epsilon_U(\upsilon_U+1)+(1-\epsilon_U)a_U\le \upsilon'_U\Longrightarrow
\Omega_{k-1}\subset\Omega'_k.
\] By Proposition~\ref{prop:concentration}, for
all $k\ge0$ and $N\ge1$ we therefore have
\begin{equation}\label{eq:concentration-prime}
  \P\left((\Omega'_k)^c\right)\le c_\tau\,\eta_0(V)\,N^{-\tau/2}.
\end{equation}

\begin{lemma}\label{lem:denominators}
Assume \ref{A:lyap}, \ref{A:ground} and $\eta_0(V)<\infty$. For all $k\ge0$ and all $l\ge0$:
\begin{enumerate}[label=(\roman*)]
  \item On the event $\Omega_k$ we have \[\eta^N_k(V\le r_*)\ge1/2\quad\text{and thus}\quad \eta^N_k(H_l)\ge\varsigma(r_*)/2
  \]
  \item On the event $\Omega'_k$ we have \[\phi(\eta^N_{k-1})(V\le r'_*)\ge1/2\quad\text{and thus}\quad\phi(\eta^N_{k-1})(H_l)\ge\varsigma(r'_*)/2.
  \]
\end{enumerate}
\end{lemma}

\begin{proof}
(i) On $\Omega_k$ using  Markov's inequality we have
\[\eta^N_k(V>r_*)=\eta^N_k(U>2(\upsilon_U+1))\le\frac{1}{2}~\frac{\eta^N_k(U)}{\upsilon_U+1}\le \frac{1}{2}\] and we
conclude with the lower bound \eqref{eq:mass}.

(ii) On $\Omega'_k$, by  Markov's inequality we have
 \[\{V>r'_*\}=\{U>2\upsilon'_U\}
 \Longrightarrow
\phi(\eta^N_{k-1})(V>r'_*)\le \frac{1}{2}~\frac{\phi(\eta^N_{k-1})(U)}{\upsilon'_U}\le\frac{1}{2},\]
Arguing as above, applying \eqref{eq:mass} with $r=r'_*\ge1$ yields the estimate
\[\phi(\eta^N_{k-1})(H_l)\ge\varsigma(r'_*)\,\phi(\eta^N_{k-1})(V\le r'_*)\ge\varsigma(r'_*)/2.\]
\end{proof}

Summing the estimates of Proposition~\ref{prop:concentration} and
\eqref{eq:concentration-prime} over a time window, we obtain the following
localisation estimate, in which the time-uniformity is preserved.

\begin{corollary}\label{cor:window}
Assume \ref{A:lyap}, \ref{A:ground} and $\eta_0(V)<\infty$. For all
$0\le k\le k'$ and $N\ge1$, we have
\[\Omega_{k,k'}:=\bigcap_{k\le l\le k'}\big(\Omega_l\cap\Omega'_l\big)\Longrightarrow
\P\big(\Omega_{k,k'}^c\big)\le c_\tau\,(1+k'-k)\,\eta_0(V)/N^{\tau/2}.
\]
On the event $\Omega_{k,k'}$, for all $k\le q\le k'$ and $l\ge0$, we have
\[
\eta^N_q(H_l)\wedge\phi(\eta^N_{q-1})(H_l)\ \ge\ \frac12~\varsigma(r_*\vee r'_*)\ \ge\ c_\tau\,\eta_0(V)^{-(1+\kappa)}.
\]
\end{corollary}

\begin{proof}
The first assertion follows from the union bound. For the second, we use
Lemma~\ref{lem:denominators}, the fact that $r\mapsto\varsigma(r)$ is
non-increasing, and \eqref{eq:varsigma-M}.
\end{proof}

\subsection{Local errors analysis}\label{sec:good}

We estimate the local errors $D^N_{k,n}(f)$ separately on the localisation
event $\Omega'_k\cap\Omega_k$ and outside it.

\subsubsection{On the localisation event}

\begin{proposition}\label{prop:good}
For every $f\in\mathcal B_{V,1}(E)$, and for all $0\le k\le n$
and $N\ge1$, we have the estimate
\[
  \E\big[\ind_{\Omega'_k\cap\,\Omega_k}|D^N_{k,n}(f)|^m\big]^{1/m}
  \le c_{m,\tau}\,\eta_0(\bar V)^{2(1+\kappa)+1/m}\,\frac{e^{-\rho(n-k)}}{\sqrt{N}}.
\]
\end{proposition}

\begin{proof}
By \eqref{eq:Dkn} and Lemma~\ref{lem:denominators}(i), we have
\begin{equation}\label{inter-prop5-4}
\ind_{\Omega'_k\cap\,\Omega_k}~|D^N_{k,n}(f)|
=\ind_{\Omega'_k\cap\,\Omega_k}~\frac{1}{\eta^N_k(H_{n-k})}~ |D^N_k(J^N_{k,n})|
\le\frac{2}{\varsigma(r_*)}~\ind_{\Omega'_k}~|D^N_k(J^N_{k,n})|,
\end{equation}
with $J^N_{k,n}$ as in \eqref{eq:Dkn}. 
By \eqref{def-varsigma-r} and since $V\ge1$, we have
\[
\varsigma(r'_*)\le1\le\phi(\eta^N_{k-1})(V).
\]
Thus, on $\Omega'_k$, combining
Lemma~\ref{lem:Fbound} with Lemma~\ref{lem:H}(i) and
Lemma~\ref{lem:denominators}(ii) we check that
\begin{align*}
|J^N_{k,n}(x)| &\leq c_1\,e^{-\rho (n-k)}\big(H_{n-k}(x)+V(x)\big)\Big(1+\frac{\phi(\eta^N_{k-1})(V)}{\phi(\eta^N_{k-1})(H_{n-k})}\Big)\\ &\leq c_2\,\varsigma(r'_*)^{-1}e^{-\rho(n-k)}\,V(x)\,\phi(\eta^N_{k-1})(V).
\end{align*}
Since the function $\ind_{\Omega'_k}J^N_{k,n}$ is $\Ta_{k-1}$-measurable, Lemma~\ref{lem:MZ}
implies that
\[
  \E\big[\ind_{\Omega'_k}|D^N_k(J^N_{k,n})|^m\big]
  \le\frac{c_m}{N^{m/2}}\,\varsigma(r'_*)^{-m}\,e^{-m\rho(n-k)}\,
  \E\Big[\phi(\eta^N_{k-1})(V^m)\,\phi(\eta^N_{k-1})(V)^m\Big].
\]
On the other hand, by Jensen's inequality, we have
\[
\phi(\eta^N_{k-1})(V)^m\le\phi(\eta^N_{k-1})(V^m)\le\phi(\eta^N_{k-1})(V^{2m})^{1/2},
\]
from which we find that
\begin{align*}
  \E\big[\ind_{\Omega'_k}|D^N_k(J^N_{k,n})|^m\big] &\le \frac{c_{2,m}}{N^{m/2}}\,\varsigma(r'_*)^{-m}\,e^{-m\rho(n-k)}\,
  \E[\phi(\eta^N_{k-1})(V^{2m})]\\ &\leq \frac{c_{3,m}\,\eta_0(\bar V)}{N^{m/2}}\,\varsigma(r'_*)^{-m}\,e^{-m\rho(n-k)}
\end{align*}
We conclude with \eqref{eq:varsigma-M} and \eqref{inter-prop5-4}.
\end{proof}

\subsubsection{Outside the localisation event}

 On the complement of $\Omega'_k\cap\Omega_k$, the random normalising
constants are no longer bounded below, but this event has probability
$O(N^{-\tau/2})$ by Proposition~\ref{prop:concentration} and
\eqref{eq:concentration-prime}. We combine two bounds on $D^N_{k,n}(f)$:
a crude one, with moments of order $2m$ but no decay in $n-k$, and a
decaying one, involving inverse powers of the normalising constants, whose
moments are only controlled up to the order $\bar\beta$ of
Lemma~\ref{lem:inverse}. First, since $|f|\le V$,
\begin{equation}\label{eq:crude}
\begin{aligned}
  &|D^N_{k,n}(f)|\le\Da_{k,n}
  :=\phi^{n-k}(\eta^N_k)(V)+\phi^{n-k+1}(\eta^N_{k-1})(V)\\[3pt]
  &\Longrightarrow  \quad
  \Da_k:=\Da_{k,k}=\eta^N_k(V)+\phi(\eta^N_{k-1})(V)\ge1 .
\end{aligned}  
\end{equation}
Second, by \eqref{eq:Dkn} and the first inequality of
Lemma~\ref{lem:Fbound}, we have
\[
|D^N_{k,n}(f)|\le c\,e^{-\rho(n-k)}\mathcal R_{k,n},
\]
where the random variable $\mathcal R_{k,n}$ is given by
\begin{align}
  \mathcal R_{k,n} &:= \frac{1}{\eta^N_k(H_{n-k})}~(\eta^N_k+\phi(\eta^N_{k-1}))(H_{n-k}+V)~
  \Big(1+\frac{\phi(\eta^N_{k-1})(V)}{\phi(\eta^N_{k-1})(H_{n-k})}\Big)\label{eq:defR}\\ &\le \frac{1+c_H}{\eta^N_k(H_{n-k})}~\,\Da_k\,\left(1+\frac{\Da_k}{\phi(\eta^N_{k-1})(H_{n-k})}\right)\nonumber
\end{align}
with $c_H$ as in \eqref{def-cH} and $\Da_k$ as in \eqref{eq:crude}.
Interpolating between these two bounds, for every $\theta\in(0,1)$ we have
\begin{equation}\label{eq:interp}
  |D^N_{k,n}(f)|\le \Da_{k,n}^{\,1-\theta}~\big(c\,e^{-\rho(n-k)}\mathcal R_{k,n}\big)^\theta .
\end{equation}
The exponent $\theta$ must be small, so that the inverse moments of the
normalising constants created by $\mathcal R_{k,n}^\theta$ remain of order
at most $\bar\beta$. We fix the Hölder exponents
\[
  u'=v=\sqrt2,\qquad u=\frac{u'}{u'-1}=2+\sqrt2=\frac{v}{v-1}=v' ,
\]
and, given the parameter $\bar\beta\le1/2$ defined in
Lemma~\ref{lem:inverse}, we set
\begin{equation}\label{eq:theta}
  \varpi:=\frac{\bar\beta}{3}
  \quad\textup{and}\quad
  \theta:=\frac{\varpi}{m\,u'\,v'}=\frac{\bar\beta}{3(2+2\sqrt2)\,m} .
\end{equation}
Since $\bar\beta\le1/2$ and $m\ge2$, we have $\theta\in(0,1)$,
$3\varpi=\bar\beta$ and $6\varpi=2\bar\beta\le1$; these are the only
properties of $\theta$ and $\varpi$ used in the proof below. The
proposition below holds as well for every smaller $\theta>0$, with
$\varpi:=m\,u'v'\theta$, but the value \eqref{eq:theta}, the largest one
allowed by the argument, gives the best decay rate $\theta\rho$. Note that
$\varpi$, and thus $m\theta=\varpi/(2+2\sqrt2)$, does not depend on $m$, so
that the decay rate $e^{-m\theta\rho(n-k)}$ of the $m$-th moments in the
proof below does not depend on $m$ either.

\begin{proposition}\label{prop:bad}
Let $\theta$ be as in \eqref{eq:theta}. For every $f\in\mathcal B_{V,1}(E)$
and all $0\le k\le n$ and $N\ge1$ we have the estimate
\[
  \E\big[\ind_{(\Omega'_k\cap\,\Omega_k)^c}|D^N_{k,n}(f)|^m\big]^{1/m}
  \le c_{m,\tau}\,\eta_0(\bar V)^{1/m}~\frac{1}{N^{\tau/(2(2+\sqrt2)m)}}~e^{-\theta\rho(n-k)}.
\]
Here $\rho$ is the contraction rate of Lemma~\ref{lem:contraction} and
$\tau\ge2$ is the parameter of \eqref{def-Utau}.
\end{proposition}

\begin{proof}
By Hölder's inequality with exponents $(u,u')$,
Proposition~\ref{prop:concentration} and \eqref{eq:concentration-prime},
\begin{align*}
  \E\big[\ind_{(\Omega'_k\cap\Omega_k)^c}|D^N_{k,n}(f)|^m\big] &\le \big(\P((\Omega'_k)^c)+\P(\Omega_k^c)\big)^{1/u}~\E\big[|D^N_{k,n}(f)|^{m\,u'}\big]^{1/u'}\\ &\le \frac{c_\tau\,\eta_0(\bar V)^{1/u}}{N^{\tau/(2u)}}~\E\big[|D^N_{k,n}(f)|^{m\,u'}\big]^{1/u'} .
\end{align*}
By \eqref{eq:interp} and Hölder's inequality with exponents $(v,v')$, we have
\[
\begin{aligned}
  &m\,u'v=2m\quad\textup{and}\quad m\,u'v'\theta=\varpi\\[3pt]
  &\Longrightarrow\quad  \E\left(|D^N_{k,n}(f)|^{m\,u'}\right)\le c_m\,e^{-m\,u'\theta\rho(n-k)}\,
  \E\big[\Da_{k,n}^{\,2m(1-\theta)}\big]^{1/v}~\E\big[\mathcal R_{k,n}^{\,\varpi}\big]^{1/v'},
\end{aligned}
\]

To take the final step, observe that
$
\Da_{k,n}^{\,2m(1-\theta)}\le1+\Da_{k,n}^{\,2m}$. By
Jensen's inequality, we have
\[
\Da_{k,n}^{\,2m}\le2^{2m-1}\big(\phi^{n-k}(\eta^N_k)(V^{2m})+\phi^{n-k+1}(\eta^N_{k-1})(V^{2m})\big),
\]
Applying \eqref{eq:mom-barV} with $q=2m$ we check that
\[
\E\left(\Da_{k,n}^{\,2m(1-\theta)}\right)\le c_m\,\eta_0(\bar V)
\]
On the other hand,  using $(1+z)^\varpi\le2^\varpi(1+z^\varpi)$ and $\Da_k\ge1$, we check that
\[\mathcal R_{k,n}^{\,\varpi}\le c\,\Da_k^{\,2\varpi}\,\eta^N_k(H_{n-k})^{-\varpi}~\left(1+\phi(\eta^N_{k-1})(H_{n-k})^{-\varpi}\right).
\]
By Hölder's inequality we have
\begin{equation}\label{interf}
  \E\big[\mathcal R_{k,n}^{\,\varpi}\big]\le c\,\E\big[\Da_k^{\,6\varpi}\big]^{1/3}~
  \E\big[\eta^N_k(H_{n-k})^{-3\varpi}\big]^{1/3}~
  \E\big[(1+\phi(\eta^N_{k-1})(H_{n-k})^{-\varpi})^3\big]^{1/3}.
\end{equation}
Since $6\varpi\le1$, applying \eqref{eq:mom-barV} with $q=1$ we check that 
\[\Da_k^{\,6\varpi}\le\Da_k\quad \textup{and therefore}\quad \E\left(\Da_k^{\,6\varpi}\right)\leq c\,\eta_0(\bar V)
\]
Since $3\varpi\le\bar\beta$
and $(1+z)^3\le4(1+z^3)$, the last two factors in the right hand side of \eqref{interf}  are bounded by
$c\,\eta_0(\bar V)^{1/3}$ by \eqref{eq:inv-barV}. This yields the estimate
\[\E[\mathcal R_{k,n}^{\,\varpi}]\le c\,\eta_0(\bar V).
\]
Collecting the bounds, we conclude that
\[
\E\left(|D^N_{k,n}(f)|^{m\,u'}\right)\le c_m\,\eta_0(\bar V)\,e^{-m\,u'\theta\rho(n-k)}
\] as well as
\[
  \E\left(\ind_{(\Omega'_k\cap\,\Omega_k)^c}|D^N_{k,n}(f)|^m\right)
  \le c_{m,\tau}\,\eta_0(\bar V)^{1/u+1/u'}\,\frac{1}{N^{\tau/(2u)}}\,e^{-m\theta\rho(n-k)}
  =c_{m,\tau}\,\eta_0(\bar V)\,\frac{1}{N^{\tau/(2u)}}e^{-m\theta\rho(n-k)} .
\]
Taking the $m$-th root, and recalling that $u=2+\sqrt2$, we obtain the claim.
\end{proof}

\subsection{Proofs of the main results}\label{sec:conclusion}

\paragraph{Proof of Theorem~\ref{thm:main}.}

Let $\theta$ be as in \eqref{eq:theta}, and choose the localisation exponent
\[
  \tau:=(2+\sqrt2)\,m\Longrightarrow
  N^{-\tau/(2(2+\sqrt2)m)}=N^{-1/2}
\]
 By
\eqref{eq:telescope}, Minkowski's inequality and Propositions
\ref{prop:good} and \ref{prop:bad} we have the uniform estimate
\begin{align*}
  \E\big(|\eta^N_n(f)-\eta_n(f)|^m\big)^{1/m} &\le c'_m\,\eta_0(\bar V)^{2(1+\kappa)+1/m}N^{-1/2}\sum_{k=0}^n\Big(e^{-\rho(n-k)}+e^{-\theta\rho(n-k)}\Big)\\ &\le \frac{2c'_m}{1-e^{-\theta\rho}}~\eta_0(\bar V)^{\kappa_m}~N^{-1/2}.
\end{align*}
 \hfill$\qed$

\paragraph{Proof of Corollary~\ref{cor:power}.}

In the case $s=1$ we have $\kappa_{m,1}=\kappa_m$ and the
corollary is a weaker form of Theorem~\ref{thm:main}.
Assume now that $s<1$, and set $\tilde V:=V^s$.
By Proposition~\ref{prop:A3}(i) with $\iota=1/s$, $\tilde V$ is a $Q$-Lyapunov
function, and \[\tilde V^{2m}=V^{2ms}\le\bar V.
\] Since $\tilde V\ge1$, \eqref{eq:V-barV} holds with $\tilde V$ in place
of $V$; in particular $\eta_0(\tilde V)\le\eta_0(\bar V)$. In the proof of
Theorem~\ref{thm:main}, the function $V$ plays two different roles: it is
the Lyapunov function of the moment, contraction and localisation estimates,
and it is the function of Assumption~\ref{A:ground}, which provides the
lower bounds on the potentials $H_l$ and the inverse moments. We use
$\tilde V$ in the first role and keep the original function $V$ in the
second one. The estimates of the second kind depend on $\eta_0$ through
$\eta_0(V)$. In the proof of Theorem~\ref{thm:main}, this quantity is
bounded by $\eta_0(\bar V)$, using \eqref{eq:V-barV}. Here this bound may
fail, since we only know that $V^{2ms}\le\bar V$, possibly with $2ms<1$. For
this reason, in the proof of Theorem~\ref{thm:main} we replace every
occurrence of $\eta_0(\bar V)$ by $\eta_0(V)+\eta_0(\bar V)$, which
dominates both $\eta_0(V)$ and $\eta_0(\bar V)$. The three points below
check that, with these two substitutions, every step of the proof of
Theorem~\ref{thm:main} remains valid.
\begin{itemize}[leftmargin=*]
  \item The eigen-triple $(\lambda,\eta_\infty,h)$ and the potentials $H_l$ do
        not depend on the Lyapunov function, and
        $\eta_\infty\in\PV\subset\mathscr P_{\tilde V}(E)$. Lemmas
        \ref{lem:H}(i) and \ref{lem:contraction} hold with $\tilde V$ in
        place of $V$, by the same references used with the reference measure
        $\eta_\infty$ (see the proof of Lemma~\ref{lem:eigen}); note that the constants $c_H$,
        $c$ and the rate $\rho$ of these lemmas depend on the choice of the
        Lyapunov function, and are those associated with $\tilde V$ here.
  \item Lemma~\ref{lem:H}(ii)--(iii) and Lemma~\ref{lem:inverse} are used
        with the original function $V$.  The lower bound
        \eqref{eq:varsigma-M} becomes
        \[
        \{\tilde V\le r\}=\{V\le r^{1/s}\}\implies \inf_{l}\inf_{\{\tilde V\le r\}}H_l\ge c\,r^{-(1+\kappa)/s},\] which
        replaces the exponent $1+\kappa$ by $(1+\kappa)/s$. The inverse
        moments are bounded by \[c\,\eta_0(V)\le c\,(\eta_0(V)+\eta_0(\bar V)).\]
  \item Lemma~\ref{lem:moments} holds with $\tilde V^{2m}\le\bar V$, and the
        localisation level satisfies \[\eta_0(\tilde V^{1/\tau})\le\eta_0(\tilde V)^{1/\tau}\le\big(\eta_0(V)+\eta_0(\bar V)\big)^{1/\tau}.\]
\end{itemize}
The proof then applies verbatim with $\tilde V$ in place of $V$, for test
functions $f\in\mathcal B_{\tilde V,1}(E)$, and yields the exponent
$\kappa_{m,s}=2(1+\kappa)/s+1/m$. \hfill$\qed$

\paragraph{Proof of Corollary~\ref{cor:ground}.}

By Minkowski's inequality, we have
\[\E(|\eta^N_n(f)-\eta_\infty(f)|^m)^{1/m}\le\E(|\eta^N_n(f)-\eta_n(f)|^m)^{1/m}+|\eta_n(f)-\eta_\infty(f)|.\]
The first term is bounded by Theorem~\ref{thm:main}, and the second one by
\[c\,\eta_0(V)^{2+\kappa}e^{-\rho n}\le c\,\eta_0(\bar V)^{\kappa_m}e^{-\rho n}.\]
Indeed, since $\eta_0(V)\ge1$ and $\eta_\infty\in\PV$, we have
\[
\norm{\eta_0-\eta_\infty}_V\le\eta_0(V)+\eta_\infty(V)\le c\,\eta_0(V).
\]
Applying \eqref{3rd-expo} with $\mu=\eta_0$, we obtain
\[
|\eta_n(f)-\eta_\infty(f)|\le c\,e^{-\rho n}\,\eta_0(V)^{1+\kappa}\,\norm{\eta_0-\eta_\infty}_V
\le c\,e^{-\rho n}\,\eta_0(V)^{2+\kappa},
\]
and we conclude with $2+\kappa\le\kappa_m$ and $\eta_0(V)\le\eta_0(\bar V)$.
For the second claim, recall that $\lambda=\eta_\infty(G)$ and that
$G\in\mathcal C_b(E)$. Since $V\ge1$, we have
$\norm{G}_V\le\norm{G}_\infty$, so that the first claim applied to
$f=G/\norm{G}_\infty$ yields
\[
\E\big(|\eta^N_n(G)-\lambda|^m\big)^{1/m}
  \le c_m\,\norm{G}_\infty\,\eta_0(\bar V)^{\kappa_m}
  \Big(\frac1{\sqrt N}+e^{-\rho n}\Big).
\]
The factor $\norm{G}_\infty$ only depends on the model, and it is absorbed
into the constant $c_m$ (Section~\ref{sec:constants}). Finally,
$e^{-\rho n}\le N^{-1/2}$ for $n\ge(2\rho)^{-1}\log N$. \hfill$\qed$

% ==================================================================
\section{Genealogical trees: a second order perturbation analysis}\label{sec:proof-genealogy}
% ==================================================================

The aim of this section is to prove Theorem~\ref{thm:genealogy}. The local
errors of the ancestral lines do not decay with the depth of the tree, and
we expand their random normalising constants to second order, where the first
order terms are locally centred, and where the second order terms are of
size $1/N$.

Throughout this section, the assumptions of Theorem~\ref{thm:genealogy}
hold and $0\le k\le n$. We recall that $1\le\eta_0(V)\le\eta_0(\bar V)$ by
\eqref{eq:V-barV}. We use the localisation of
Sections~\ref{sec:loc} and~\ref{sec:denominators} with
$\tau:=m$.

\subsection{The Feynman--Kac semigroup on path space}\label{sec:path-sg}

By \eqref{eq:Gqn}
and \eqref{eq:defH}, the normalised multi-step potentials on path space are
the functions
\[
\Ha_{q,n}(\bfx_q):=\frac{\Ga_{q,n}(\bfx_q)}{\lambda^{n-q}}=\frac{Q^{n-q}(1)(x_q)}{\lambda^{n-q}}=H_{n-q}(x_q).
\]
Since the Boltzmann--Gibbs transformation is unchanged when the potential is
multiplied by a positive constant, \eqref{ref-Phi-path-sg} also reads
$\Phi_{q,n}(\mu_q)=\Psi_{\Ha_{q,n}}(\mu_q)\,\Pa_{q,n}$. This yields the following
path-space counterpart of \eqref{eq:local}.

\begin{lemma}\label{lem:path-semigroup}
For every $0\le q\le n$, every bounded measurable function $F$ on $E_n$ and
all probability measures $\mu_q$ and $\nu_q$ on $E_q$, we have the
path-space counterpart of \eqref{eq:local}
\begin{equation}\label{eq:path-local}
  \Phi_{q,n}(\mu_q)(F)-\Phi_{q,n}(\nu_q)(F)=\frac{1}{\mu_q(\Ha_{q,n})}~(\mu_q-\nu_q)\Ja^{\nu_q}_{q,n}(F),
\end{equation}
with the signed integral operator
\[
\Ja^{\nu_q}_{q,n}(F):=\Ha_{q,n}\,\big[\Pa_{q,n}(F)-\Phi_{q,n}(\nu_q)(F)\big]
\implies\nu_q\Ja^{\nu_q}_{q,n}=0.
\]
\end{lemma}

\begin{proof}
Since $\Phi_{q,n}(\mu_q)=\Psi_{\Ha_{q,n}}(\mu_q)\,\Pa_{q,n}$, we have
\[
\Phi_{q,n}(\mu_q)(F)-\Phi_{q,n}(\nu_q)(F)
=\frac{\mu_q\big(\Ha_{q,n}\big[\Pa_{q,n}(F)-\Phi_{q,n}(\nu_q)(F)\big]\big)}{\mu_q(\Ha_{q,n})}
=\frac{\mu_q\Ja^{\nu_q}_{q,n}(F)}{\mu_q(\Ha_{q,n})},
\]
and $\nu_q\Ja^{\nu_q}_{q,n}(F)=0$ by the same formula with $\mu_q=\nu_q$.
\end{proof}

We now let $F_{k,n}\in\mathcal B_{[k,n]}$, and note that since the $\Pa_{q,n}$ are Markov
transitions we have $\norm{\Pa_{q,n}(F_{k,n})}_\infty\le\norm{F_{k,n}}_\infty\le1$
for every $q\le n$. For $F_{k,n}=f_{[k]}$ we have $\Pa_{q,n}(F_{k,n})=f_{[k]}$
for every $k\le q\le n$, since the transitions $\Pa_{q+1},\dots,\Pa_n$ do not
change the first $q+1$ coordinates. For $F_{k,n}=f_{[k]}\,g_{[l]}$ with
$k\le l\le n$, $\Pa_{q,n}(F_{k,n})=F_{k,n}$ for $q\ge l$, while for $k\le q<l$
the function $\Pa_{q,n}(F_{k,n})(\bfx_q)=f(x_k)\,\Pa_{q,n}(g_{[l]})(\bfx_q)$ only
depends on $(x_k,x_q)$.

 With every $F_{k,n}\in\mathcal B_{[k,n]}$, written
$F_{k,n}(\bfx_n)=f_{k,n}(x_k,\dots,x_n)$, we associate the function
$F^\flat_{k,n}$ on $E$ defined by
\begin{equation}\label{eq:Fflat}
  F^\flat_{k,n}(x_k):=\frac{\E\big(f_{k,n}(X_k,\dots,X_n)\prod_{k\le r<n}G(X_r)\,\big|\,X_k=x_k\big)}{Q^{n-k}(1)(x_k)} .
\end{equation}
Since $F_{k,n}(\Xa_n)=f_{k,n}(X_k,\dots,X_n)$, and since by the Markov
property the conditional law of $(X_k,\dots,X_n)$ given $\Xa_k=\bfx_k$ only
depends on $x_k$, the definition of $\Qa_{k,n}$ and \eqref{eq:Gqn} give
\begin{equation}\label{eq:Fkn-Fflat}
  \Qa_{k,n}(F_{k,n})(\bfx_k)=Q^{n-k}(1)(x_k)\,F^\flat_{k,n}(x_k)
  \andd
  \Pa_{k,n}(F_{k,n})=(F^\flat_{k,n})_{[k]} .
\end{equation}
For $F_{k,n}=f_{[k]}$ we have $F^\flat_{k,n}=f$. Let $\mu_k$ be a probability
measure on $E_k$ and let $\mu$ be its marginal on the terminal coordinate,
that is $\mu_k(g_{[k]})=\mu(g)$ for every function $g$ on $E$. By
\eqref{ref-Phi-path-sg}, \eqref{eq:Gqn} and \eqref{eq:Fkn-Fflat}, we have
\[
\Phi_{k,n}(\mu_k)(F_{k,n})=\frac{\mu_k\big(\Ga_{k,n}\,\Pa_{k,n}(F_{k,n})\big)}{\mu_k(\Ga_{k,n})}
=\frac{\mu\big(Q^{n-k}(1)\,F^\flat_{k,n}\big)}{\mu\big(Q^{n-k}(1)\big)}
=\psi_{H_{n-k}}(\mu)(F^\flat_{k,n}).
\]
Applied to $\mu_k=\QQ_k$ and $\mu_k=\QQ^N_k$, whose terminal marginals are
$\eta_k$ and $\eta^N_k$, and recalling that $\QQ_n=\Phi_{k,n}(\QQ_k)$, this
extends the identity \eqref{eq:target-genealogy} of Section~\ref{sec:main-genealogy} to
\begin{equation}\label{eq:QQnF-kn}
\QQ_n(F_{k,n})=\psi_{H_{n-k}}(\eta_k)(F^\flat_{k,n})
\andd
\Phi_{k,n}(\QQ^N_k)(F_{k,n})=\psi_{H_{n-k}}(\eta^N_k)(F^\flat_{k,n}).
\end{equation}

\subsection{A decomposition along the ancestral lines}\label{sec:path-decomp}

As in
\eqref{eq:telescope}, we introduce for $k<q\le n$ the random signed measures
\[
  \mathbb D^N_{q,n}:=\Phi_{q,n}(\QQ^N_q)-\Phi_{q,n}\big(\Phi_q(\QQ^N_{q-1})\big)
  \implies\QQ^N_n-\Phi_{k,n}(\QQ^N_k)=\sum_{k<q\le n}\mathbb D^N_{q,n}.
\]
By \eqref{eq:QQnF-kn}, for every $F_{k,n}\in\mathcal B_{[k,n]}$ we have
\[
  \QQ^N_n(F_{k,n})-\QQ_n(F_{k,n})=\mathcal I^N_{k,n}+\mathcal Z^N_{k,n},
\]
where the two random variables on the right hand side are given by
\begin{align*}
  \mathcal I^N_{k,n} &:= \sum_{k<q\le n}\mathbb D^N_{q,n}(F_{k,n}),\\
  \mathcal Z^N_{k,n} &:= \psi_{H_{n-k}}(\eta^N_k)(F^\flat_{k,n})-\psi_{H_{n-k}}(\eta_k)(F^\flat_{k,n})
  \implies |\mathcal I^N_{k,n}|\vee|\mathcal Z^N_{k,n}|\le2 .
\end{align*}
The first term collects the local sampling errors of the ancestral lines
between the times $k$ and $n$, and the second one is the error of the particles
at time $k$. They are estimated in Propositions~\ref{prop:I}
and~\ref{prop:Z} below, from which Theorem~\ref{thm:genealogy} follows
immediately.

We now express the terms $\mathbb D^N_{q,n}(F_{k,n})$ with local quantities. Fix $k<q\le n$. For every
function $g$ on $E$ we have
$\Phi_q(\QQ^N_{q-1})(g_{[q]})=\phi(\eta^N_{q-1})(g)$, since the terminal
marginal of $\QQ^N_{q-1}$ is $\eta^N_{q-1}$. Applied to $g=H_{n-q}$, and
recalling that $\mathbb D^N_q(g_{[q]})=D^N_q(g)$, this gives the formulae
\begin{eqnarray}
  \QQ^N_q(\Ha_{q,n})&=&\eta^N_q(H_{n-q})\nonumber\\
  \Phi_q(\QQ^N_{q-1})(\Ha_{q,n})&=&\phi(\eta^N_{q-1})(H_{n-q})
  \andd
  \mathbb D^N_q(\Ha_{q,n})=D^N_q(H_{n-q}).\label{eq:path-denominators}
\end{eqnarray}
By Lemma~\ref{lem:denominators}, \eqref{eq:varsigma-M} and $V\le\bar V$, we
have
\begin{equation}\label{eq:path-lower}
\left\{
\begin{array}{rcll}
\Phi_q(\QQ^N_{q-1})(\Ha_{q,n})&\ge& c_m\,\eta_0(\bar V)^{-(1+\kappa)}\ &\textup{ on the event}~~\Omega'_q,\\
&&&\\
  \QQ^N_q(\Ha_{q,n})&\ge& c_m\,\eta_0(\bar V)^{-(1+\kappa)}\ &\textup{ on the event}~~\Omega_q .
  \end{array}\right.
\end{equation}
Applying \eqref{eq:path-local} with $\mu_q=\QQ^N_q$ and
$\nu_q=\Phi_q(\QQ^N_{q-1})$, as in \eqref{eq:Dkn}, we obtain
\begin{equation}\label{eq:path-Dqn}
  \mathbb D^N_{q,n}(F_{k,n})=\frac{1}{\QQ^N_q(\Ha_{q,n})}~\mathbb D^N_q\big(\JJ^N_{q,n}(F_{k,n})\big)
  \quad\textup{with}\quad
  \JJ^N_{q,n}(F_{k,n}):=\Ja^{\Phi_q(\QQ^N_{q-1})}_{q,n}(F_{k,n}),
\end{equation}
the path-space counterpart of the function $J^N_{k,n}$ of \eqref{eq:Dkn}.
The random function $\JJ^N_{q,n}(F_{k,n})$ on $E_q$ is
$\La_{q-1}$-measurable, and Lemma~\ref{lem:H}(i) and
$\norm{\Pa_{q,n}(F_{k,n})}_\infty\le1$ give the estimate
$$|\JJ^N_{q,n}(F_{k,n})|\le2c_H\,V_{[q]}.$$ Since
$\Phi_q(\QQ^N_{q-1})(V^{2m}_{[q]})=\phi(\eta^N_{q-1})(V^{2m})$,
\eqref{eq:path-MZ} combined with \eqref{eq:mom-barV} yields
\begin{equation}\label{eq:path-MZ-J}
  \norm{\mathbb D^N_q\big(\JJ^N_{q,n}(F_{k,n})\big)}_{\L_{2m}}\vee\norm{\mathbb D^N_q(\Ha_{q,n})}_{\L_{2m}}
  \le c_m\,\eta_0(\bar V)^{1/(2m)}\,\frac{1}{\sqrt N}.
\end{equation}
Since $\norm{\cdot}_{\L_m}\le\norm{\cdot}_{\L_{2m}}$ and $\eta_0(\bar V)\ge1$,
the $\L_{2m}$ bound also covers the $\L_m$ norms:
\eqref{eq:path-MZ-J} implies the same bound in $\L_m$ with $\eta_0(\bar V)^{1/m}$
in place of $\eta_0(\bar V)^{1/(2m)}$.

\subsection{A second order expansion of the local errors}\label{sec:path-expansion}
Using the identity
\[
\frac1a=\frac1b-\frac{a-b}{ab}
\quad \textup{with the parameters $a=\QQ^N_q(\Ha_{q,n})$ and $b=\Phi_q(\QQ^N_{q-1})(\Ha_{q,n})$,}
\]
and $a-b=\mathbb D^N_q(\Ha_{q,n})$, the formula \eqref{eq:path-Dqn} takes the form
\[
\mathbb D^N_{q,n}(F_{k,n})=\mathbb D^{(N,1)}_{q,n}(F_{k,n})+\mathbb D^{(N,2)}_{q,n}(F_{k,n}),
\]
with the first order term
\[
\mathbb D^{(N,1)}_{q,n}(F_{k,n}):=\frac{1}{\Phi_q(\QQ^N_{q-1})(\Ha_{q,n})}~\mathbb D^N_q\big(\JJ^N_{q,n}(F_{k,n})\big)
\]
and the second order term
\[
\mathbb D^{(N,2)}_{q,n}(F_{k,n})
:=-\frac{1}{\Phi_q(\QQ^N_{q-1})(\Ha_{q,n})\,\QQ^N_q(\Ha_{q,n})}~\mathbb D^N_q\big(\JJ^N_{q,n}(F_{k,n})\big)\,\mathbb D^N_q(\Ha_{q,n}).
\]
The first order terms are locally centred, and their sum is of order
$\sqrt{(n-k)/N}$; the $n-k$ second order terms are of order $1/N$.

\begin{proposition}\label{prop:I}
For all $0\le k\le n$, $F_{k,n}\in\mathcal B_{[k,n]}$ and $N\ge1$,
\[
  \norm{\mathcal I^N_{k,n}}_{\L_m}\le c_m~\eta_0(\bar V)^{\kappa_m}
  \left(\sqrt{\frac{1+n-k}{N}}+\frac{n-k}{N}\right)
\quad
\text{with $\kappa_m$ as in \eqref{def-refkappam}.}
\]
\end{proposition}

\begin{proof}
\emph{First order part.} For $k<q\le n$, the random variable
$\ind_{\Omega'_q}\,\mathbb D^{(N,1)}_{q,n}(F_{k,n})$ is $\La_q$-measurable.
Since $\Omega'_q\in\Ta_{q-1}\subset\La_{q-1}$ and since
$\Phi_q(\QQ^N_{q-1})(\Ha_{q,n})$ and $\JJ^N_{q,n}(F_{k,n})$ are
$\La_{q-1}$-measurable, \eqref{eq:path-MZ} shows that it is locally centred,
and \eqref{eq:path-lower} combined with \eqref{eq:path-MZ-J} (in $\L_m$) gives its size:
\[
\E\big(\ind_{\Omega'_q}\,\mathbb D^{(N,1)}_{q,n}(F_{k,n})\,\big|\,\La_{q-1}\big)=0
\andd
\norm{\ind_{\Omega'_q}\,\mathbb D^{(N,1)}_{q,n}(F_{k,n})}_{\L_m}\le c_m\,\eta_0(\bar V)^{1+\kappa+1/m}\,\frac{1}{\sqrt N}.
\]
For locally centred random variables, the $\L_m$ norm of the sum is
controlled by the $\L_m$ norms of the terms, as for independent ones
\cite[Theorem~2.1]{Rio2009}: for every $m\ge2$,
\begin{align*}
  \Big\|\sum_{k<q\le n}\ind_{\Omega'_q}\,\mathbb D^{(N,1)}_{q,n}(F_{k,n})\Big\|_{\L_m}^2 &\le (m-1)\sum_{k<q\le n}\norm{\ind_{\Omega'_q}\,\mathbb D^{(N,1)}_{q,n}(F_{k,n})}_{\L_m}^2\\ &\le c_m\,\eta_0(\bar V)^{2(1+\kappa+1/m)}\,\frac{n-k}{N}.
\end{align*}
For $m=2$ the first inequality is an equality, since the terms are
orthogonal in $\L_2$; for $m>2$ it also follows, with a larger constant,
from Burkholder's and Minkowski's inequalities.

\emph{Second order part.} By \eqref{eq:path-lower}, the Cauchy--Schwarz
inequality and \eqref{eq:path-MZ-J},
\begin{align*}
  \norm{\ind_{\Omega_q\cap\Omega'_q}~\mathbb D^{(N,2)}_{q,n}(F_{k,n})}_{\L_m} &\le c_{1,m}\,\eta_0(\bar V)^{2(1+\kappa)}
  \norm{\mathbb D^N_q\big(\JJ^N_{q,n}(F_{k,n})\big)}_{\L_{2m}}~\norm{\mathbb D^N_q(\Ha_{q,n})}_{\L_{2m}}\\ &\le c_{2,m}\,\eta_0(\bar V)^{\kappa_m}/N .
\end{align*}

\emph{Localisation.} On the event $\Omega_{k,n}$ of
Corollary~\ref{cor:window}, the indicators $\ind_{\Omega'_q}$ and
$\ind_{\Omega_q\cap\Omega'_q}$ are equal to one for all $k<q\le n$, so that
\[
  \mathcal I^N_{k,n}
  =\Big(\sum_{k<q\le n}\ind_{\Omega'_q}\,\mathbb D^{(N,1)}_{q,n}(F_{k,n})+\sum_{k<q\le n}\ind_{\Omega_q\cap\Omega'_q}\,\mathbb D^{(N,2)}_{q,n}(F_{k,n})\Big)~\ind_{\Omega_{k,n}}
  +\mathcal I^N_{k,n}~\ind_{\Omega_{k,n}^c} .
\]
By Corollary~\ref{cor:window} with $\tau=m$,
\[
\P(\Omega_{k,n}^c)\le c_m\,(1+n-k)\,\eta_0(\bar V)\,N^{-m/2},
\]
and $|\mathcal I^N_{k,n}|\le2$. Combining these estimates with the two
previous ones, we obtain
\[
  \norm{\mathcal I^N_{k,n}}_{\L_m}
  \le c_m\,\eta_0(\bar V)^{1+\kappa+1/m}\sqrt{\frac{n-k}{N}}
  +c_m\,\eta_0(\bar V)^{\kappa_m}\,\frac{n-k}{N}
  +c_m\,\eta_0(\bar V)^{1/m}\,\frac{(1+n-k)^{1/m}}{\sqrt N}.
\]
We end the proof using the estimates
\[(1+n-k)^{1/m}\le\sqrt{1+n-k}\andd
1+\kappa+1/m\le\kappa_m.
\]
\end{proof}

\subsection{Proof of the non-asymptotic error bound}\label{sec:path-end}

Before proving Theorem~\ref{thm:genealogy}, we need  the following proposition to control the error of the particles at time $k$.
\begin{proposition}\label{prop:Z}
For all $0\le k\le n$, $F_{k,n}\in\mathcal B_{[k,n]}$ and $N\ge1$,
\[
  \norm{\mathcal Z^N_{k,n}}_{\L_m}\le c_m\,\eta_0(\bar V)^{1+\kappa+\kappa_m}/{\sqrt N}.
\]
\end{proposition}

\begin{proof}
Consider the function
\[
g_{k,n}:=H_{n-k}\,\big(F^\flat_{k,n}-\psi_{H_{n-k}}(\eta_k)(F^\flat_{k,n})\big)
\implies \norm{g_{k,n}}_V\le2c_H\andd \eta_k(g_{k,n})=0 .
\]
Observe that
\[
  \mathcal Z^N_{k,n}=\frac{1}{\eta^N_k(H_{n-k})}~(\eta^N_k-\eta_k)(g_{k,n}).
\]
By Lemma~\ref{lem:denominators}(i) and \eqref{eq:varsigma-M}, we have
$\eta^N_k(H_{n-k})\ge c_m\,\eta_0(\bar V)^{-(1+\kappa)}$ on the event
$\Omega_k$. On its complement, we use $|\mathcal Z^N_{k,n}|\le2$. Applying
Theorem~\ref{thm:main} to the function $g_{k,n}/(2c_H)$, and
Proposition~\ref{prop:concentration} to the event $\Omega_k^c$, we obtain
\[
  \norm{\mathcal Z^N_{k,n}}_{\L_m}
  \le c_{1,m}~\eta_0(\bar V)^{1+\kappa}\,\norm{(\eta^N_k-\eta_k)(g_{k,n})}_{\L_m}+2\,\P(\Omega_k^c)^{1/m}
  \le c_{2,m}~\eta_0(\bar V)^{1+\kappa+\kappa_m}/\sqrt N.
\]
\end{proof}

We are now in a position to prove Theorem~\ref{thm:genealogy}.
\begin{proof}[Proof of Theorem~\ref{thm:genealogy}]
 Since
$\QQ^N_n(F_{k,n})-\QQ_n(F_{k,n})=\mathcal I^N_{k,n}+\mathcal Z^N_{k,n}$,
Propositions~\ref{prop:I} and~\ref{prop:Z}, $\kappa_m\le1+\kappa+\kappa_m$
and $\eta_0(\bar V)\ge1$ give
\[
  \E\big(|\QQ^N_n(F_{k,n})-\QQ_n(F_{k,n})|^m\big)^{1/m}
  \le c_m\,\eta_0(\bar V)^{1+\kappa+\kappa_m}
  \left(\sqrt{\frac{1+n-k}{N}}+\frac{n-k}{N}\right).
\]
If $n-k\le N$, then $(n-k)/N\le\sqrt{(n-k)/N}$. If $n-k>N$, the left hand
side is bounded by $2\le2\sqrt{(1+n-k)/N}$, since
$\norm{F_{k,n}}_\infty\le1$. Since $\eta_0(\bar V)\ge1$, in both cases the
term $(n-k)/N$ can be absorbed into the first one, up to the value of
$c_m$. 
\end{proof}

% ==================================================================
\section{Applications to Diffusion Monte Carlo}\label{sec:examples}
% ==================================================================

\subsection{Gaussian free evolutions}\label{sec:gauss-model}

Let $E=\R^d$, with $\nu$ the Lebesgue measure. Throughout this section,
$T:\R^d\to\R^d$ is a continuous map, $S$ and $\Sigma$ are positive definite
matrices, and we set
\[|x|_S^2:=x'Sx\andd
P(x,\cdot):=\mathcal N\big(T(x),\Sigma\big),
\]
where $x'$ is the transpose of $x$,  $|x|:=|x|_I$ is the Euclidean norm and $\norm{A}$ denotes the spectral norm of a
matrix $A$ (for a symmetric positive definite matrix, its largest eigenvalue),
and $\mathcal N(\mu,\Sigma)$ denotes the
Gaussian distribution on $\R^d$ with mean $\mu\in\R^d$ and covariance
matrix $\Sigma$.
Consider the following conditions:
\begin{enumerate}[label=(G\arabic*)]
  \item\label{G:contr} There exist $a\in[0,1)$ and $b\ge0$ such that for all $x$ we have
  \[|T(x)|_S\le a\,|x|_S+b.\]  
  \item\label{G:lower} $G$ is bounded continuous, and there exist $c_G>0$ and
        $\omega\ge0$ such that for every $x$ we have
        \[G(x)\ge c_G\,\exp{\left(-\omega\,|x|_S^2\right)}.\]
  \item\label{G:mono} There exists $R_0\ge0$ such that \[
  |x|_S\vee R_0\le|y|_S \Longrightarrow
  G(y)\leq G(x).\]
\end{enumerate}
Condition~\ref{G:contr} says that the mutation pulls the particles back
towards the origin, \ref{G:lower} that the potential decays at most like a
Gaussian, and \ref{G:mono} that it is radial and non-increasing, in the norm
$|\cdot|_S$, outside a compact set.

\subsection{Comments on the assumptions}\label{sub:comments_g}
 
Condition~\ref{G:contr} cannot be replaced by an expansion at infinity.
Assume that $|T(x)|_S\ge \bar a\,|x|_S$ for $|x|_S\ge R$, for some $\bar a>1$ and
$R>0$, and that $\eta_0(\{|x|_S>r\})>0$ for every $r$. Write the mutation
as $\xi^i_n=T(\widehat\xi^i_{n-1})+\Sigma^{1/2}Z^i_n$, where the
$\widehat\xi^i_{n-1}$ are the selected particles and the $Z^i_n$ are
independent standard Gaussian vectors, independent of $\xi_0$ and of the
selections. Since the selection only resamples existing positions, the
quantity $\mathsf m_n:=\min_i|\xi^i_n|_S$ satisfies
\[
\mathsf m_n\ge \bar a\,\mathsf m_{n-1}-M_n\quad\textup{on }\{\mathsf m_{n-1}\ge R\},
\qquad M_n:=\max_{1\le i\le N}|\Sigma^{1/2}Z^i_n|_S .
\]
The random variable $\mathcal S:=\sum_{k\ge1}\bar a^{-k}M_k$ is a.s.\ finite and
independent of $\xi_0$. By induction, on the event
$\{\mathsf m_0>R+\mathcal S\}$ we have
$\mathsf m_n\ge \bar a^n(\mathsf m_0-\mathcal S)\ge \bar a^nR$ for all $n\ge0$, and this
event has positive probability. Hence, for every $N\ge1$, the whole
population escapes to infinity at a geometric rate with positive
probability, and $$\sup_n\E|\eta^N_n(f)-\eta_n(f)|=\infty$$ for
$f(x)=|x|_S^2$ whenever $\sup_n\eta_n(f)<\infty$. This is the mechanism of
\cite[Proposition~1]{CDM2024} for the one-dimensional harmonic oscillator
with $A^2>1$; see also
\cite[Section~7.3]{BishopDelMoral2023}
for the failure of the bootstrap
particle filter with unstable
linear-Gaussian signals.  It also applies to the explicit Euler scheme of the guided
quartic oscillator of Section~\ref{sec:quartic}, for which $|T(x)|=|x|\,|1-\delta|x||\ge2|x|$ for
$|x|\ge3/\delta$: the drift being superlinear, the explicit scheme expands
at infinity. The probability of escape appears to be exponentially small in $N$: in the
experiments of Section~\ref{sec:numerics} (Figure~\ref{fig:escape}), the
median escape time grows exponentially with $N$. This divergence is
therefore invisible for moderate values of $N$, but it rules out
time-uniform estimates with constants independent of $N$.

Condition~\ref{G:lower} may seem counterintuitive, since a potential that
decays faster confines the particles more strongly. It is not needed for
the stability of the Feynman--Kac flow; it is needed to check
Assumption~\ref{A:ground}, through the accessibility
condition~\eqref{eq:accessibility} or the drift condition of
Corollary~\ref{cor:drift} (see Remark~\ref{rem:gauss-drift}). Assumption~\ref{A:ground} provides the
lower bounds on the normalised potentials $H_l$ of Lemma~\ref{lem:H}(iii)
and the inverse moments of Lemma~\ref{lem:inverse}, which control the random
normalising constants $\eta^N_k(H_{n-k})$ outside the localisation event, in
Proposition~\ref{prop:bad}. When all the particles are far from the origin,
these normalising constants are of the order of $G$ at the particle
positions, so the decay of $G$ must be compatible with the tails of the
mutation.  

To illustrate the previous discussion, let $P(x,\cdot)=\mathcal N(T(x),\Sigma)$ with $T$ continuous, and let $G$ be
continuous with $0<G(x)\le C_W\,e^{-c_W|x|^4}$ for some $c_W,C_W>0$, as for the
standard DMC discretisation $G=e^{-\delta W}$ of the quartic oscillator. In this context, Assumption~\ref{A:ground} fails for every $Q$-Lyapunov function
        $V$. Indeed, we have
        $$h=\lambda^{-1}G\,P(h)\le\lambda^{-1}\norm{h}_V\,G\,P(V)\le C'\,G\,V$$
        by condition (i) of Definition~\ref{def:QLyap}. If
        $h\ge c_hV^{-\kappa}$, then $V^{1+\kappa}\ge c'/G\ge c''e^{c_W|x|^4}$,
        so that $P(V)=\infty$, a contradiction.

  In addition, for this model, the inverse moments of Lemma~\ref{lem:inverse} are infinite: for all
        $k,l\ge1$, $N\ge1$ and $\beta>0$,
        $\E\big[\eta^N_k(H_l)^{-\beta}\big]=\infty$. Indeed, we have
        $$H_l=\lambda^{-l}G\,P(Q^{l-1}(1))\le\lambda^{-l}\norm{G}_\infty^{l-1}G.$$
        Conditionally on $\Ta_{k-1}$, the particles $\xi^i_k$ are independent,
        and each law is a mixture of Gaussian laws $\mathcal N(\mu,\Sigma)$.
        Choosing a unit vector $e$ with $e'\mu\ge0$ gives the estimate
        $$\mathcal N(\mu,\Sigma)(|y|\ge R)\ge p_R:=\P(\sigma Z\ge R),
        $$
        with $Z$ standard normal and $\sigma^2$ the smallest eigenvalue of
        $\Sigma$. Hence, with $C_l:=\lambda^{-l}\norm{G}_\infty^{l-1}C_W$ and
        $t_R:=C_l\,e^{-c_WR^4}$, we have the estimate
        \[
        \E\big[\eta^N_k(H_l)^{-\beta}\big]\ge t_R^{-\beta}\,
        \P\big(|\xi^i_k|\ge R\ \textup{for all } i\big)\ge t_R^{-\beta}\,p_R^N ,
        \]
        which tends to infinity as $R\to\infty$, since
        $p_R\ge c\,e^{-R^2/\sigma^2}$ for $R\ge\sigma$.

Thus, for Gaussian mutations, superquadratic potentials are excluded by the
proof of Proposition~\ref{prop:bad} itself, which requires inverse moments of
some positive order, and not only by the form of Assumption~\ref{A:ground}.
The guiding functions of Sections~\ref{sec:quartic} and~\ref{sec:double-well}
transfer the confinement from the potential to the mutation, which is what
the method requires.

Numerically, the unguided model behaves well as soon as $N\ge2$. For the
model~(d) of Section~\ref{sec:num-rate}, the error decays like $N^{-1/2}$,
uniformly in $n\le1000$ (Figure~\ref{fig:convergence}(d)). In additional runs
with $N=2,3,5$, the empirical second moment $\eta^N_n(f)$, with $f(x)=x^2$,
remained stable up to $n=2\cdot10^4$, whereas for $N=1$ the single particle
$\xi^1_n$ is a Gaussian random walk, so that $\E\big[(\xi^1_n)^2\big]$ grows
linearly in $n$. This suggests that the rate $N^{-1/2}$ holds uniformly in
time for $N\ge2$; proving it requires an argument on the bad event of
Proposition~\ref{prop:bad} that does not rely on inverse moments, and is an
open question.

\subsection{A Lyapunov criterion}\label{sec:gauss-criterion}

For $\alpha>0$ we set
\[
V_\alpha(x):=\exp{\left(\alpha|x|_S^2\right)}.
\]

\begin{proposition}\label{prop:gaussian}
Assume \ref{G:contr}--\ref{G:mono}. There exists $\alpha_0>0$, depending
only on $a$, $b$, $\Sigma$ and $S$, such that $V_\alpha$ is a $Q$-Lyapunov
function for every $\alpha\in(0,\alpha_0]$.  Consequently, for every $m\ge2$
and every $\alpha\in(0,\alpha_0]$ such that $\eta_0(V_\alpha)<\infty$,
Assumptions~\ref{A:lyap}, \ref{A:ground} and \ref{A:mom}$_{m,1}$ hold with
\[
V:=V_{\alpha/(2m)}\quad\text{and}\quad\bar V:=V_\alpha .
\]
In addition, Theorems~\ref{thm:main} and~\ref{thm:genealogy} and
Corollary~\ref{cor:ground} hold for functions
$|f|\le e^{\alpha|x|_S^2/(2m)}$.
\end{proposition}

\begin{proof}
Set $\Sigma_S:=S^{1/2}\Sigma S^{1/2}$. For $\mu\in\R^d$ and
$0<\alpha<1/(2\norm{\Sigma_S})$, we have
\begin{eqnarray}
  \int \exp{\left(\alpha|y|_S^2\right)}\,\mathcal N(\mu,\Sigma)(dy)
 & =&\frac{\exp\big(\alpha\,(S^{1/2}\mu)'(I-2\alpha \Sigma_S)^{-1}(S^{1/2}\mu)\big)}{\det(I-2\alpha \Sigma_S)^{1/2}}\nonumber\\
  &\le&\frac{\exp\big(\alpha|\mu|_S^2/(1-2\alpha\norm{\Sigma_S})\big)}{\det(I-2\alpha \Sigma_S)^{1/2}}\label{eq:gauss-mgf} ,
\end{eqnarray}
where the inequality follows from $(I-2\alpha \Sigma_S)^{-1}\le(1-2\alpha\norm{\Sigma_S})^{-1}I$.
Fix $a_1\in(a,1)$ and $b_1\ge0$ such that $(at+b)^2\le a_1^2t^2+b_1$ for
all $t\ge0$, and choose $\alpha_0>0$ such that $$2\alpha_0\norm{\Sigma_S}<1\andd\vartheta:=a_1^2/(1-2\alpha_0\norm{\Sigma_S})<1.$$ Let $\alpha\in(0,\alpha_0]$ and $x\in\R^d$. By \ref{G:contr}
and the choice of $a_1,b_1$ we have
\[
|T(x)|_S^2\le\big(a|x|_S+b\big)^2\le a_1^2|x|_S^2+b_1 .
\]
Applying \eqref{eq:gauss-mgf} with $\mu=T(x)$, and using
$1-2\alpha\norm{\Sigma_S}\ge1-2\alpha_0\norm{\Sigma_S}>0$, we obtain
\[
P(V_\alpha)(x)\le\frac{\exp\big(\alpha(a_1^2|x|_S^2+b_1)/(1-2\alpha_0\norm{\Sigma_S})\big)}{\det(I-2\alpha \Sigma_S)^{1/2}}
=C_\alpha\,\exp\big(\alpha\vartheta |x|_S^2\big)=C_\alpha\,V_\alpha(x)^{\vartheta},
\]
with the parameter 
$$
C_\alpha:=\det(I-2\alpha \Sigma_S)^{-1/2}\exp\big(\alpha b_1/(1-2\alpha_0\norm{\Sigma_S})\big).
$$
Let $\epsilon\in(0,1)$ and set $\ell_{\epsilon}:=(C_\alpha/\epsilon)^{1/(1-\vartheta)}$.
If $V_\alpha(x)\ge\ell_{\epsilon} $, then we have
$$
\epsilon V_\alpha(x)=
\left(\epsilon V_\alpha^{\vartheta}(x)\right)~ V_\alpha^{1-\vartheta}(x)\geq \ell_{\epsilon}^{1-\vartheta}~\left(\epsilon~V_\alpha^{\vartheta}(x)\right)=\frac{C_\alpha}{\epsilon}
~\epsilon~V_\alpha^{\vartheta}(x)=C_\alpha~V_\alpha^{\vartheta}(x)
$$
Otherwise we have $V_\alpha(x)<\ell_{\epsilon} $ and in this case
$$C_\alpha V_\alpha^\vartheta\le C_\alpha(C_\alpha/\epsilon)^{\vartheta/(1-\vartheta)}.
$$
This yields the one-step drift condition 
$$
P(V_\alpha)\le\epsilon V_\alpha+c_\epsilon
\andd
Q(V_\alpha)/V_\alpha\le\norm{G}_\infty C_\alpha V_\alpha^{\vartheta-1}=:\Theta\in\mathcal C_0(E).$$

Consider the compact set $\Lambda:=\{|x|_S\le R_0\}$ and set $\bar V_\alpha:=\ind_{E\setminus\Lambda}\,V_\alpha$. In this notation, for every $x,y\in\R^d$ we have
\begin{equation}\label{Gcase-mono}
\big(G(x)-G(y)\big)\big(\bar V_\alpha(x)-\bar V_\alpha(y)\big)\le0.
\end{equation}
To check this claim, first note that
the left hand side is symmetric in $(x,y)$, so we may assume
$|x|_S\le|y|_S$. When  $x,y\in\Lambda$ the result is obvious. 
 By \ref{G:mono}, we also have
\begin{eqnarray*}
(x,y)\in(\Lambda,\Lambda^c)&\Longrightarrow&
|x|_S\vee R_0=R_0<|y|_S\\
&\Longrightarrow&
G(x)\ge G(y)\andd \bar V_\alpha(x)-\bar V_\alpha(y)=-V_\alpha(y)<0 \Longrightarrow \eqref{Gcase-mono}
\end{eqnarray*}
Finally,  by \ref{G:mono} we also have
\begin{eqnarray*}
(x,y)\in(\Lambda^c,\Lambda^c)&\Longrightarrow&R_0<|x|_S\le|y|_S\\
&\Longrightarrow&G(x)\ge G(y)\andd
V_\alpha(x)-V_\alpha(y)\le0 \Longrightarrow \eqref{Gcase-mono}
\end{eqnarray*}
The case $x\notin\Lambda$, $y\in\Lambda$ is excluded by $|x|_S\le|y|_S$. In
all cases the product is non-positive.

Finally, $V_\alpha$ is continuous, $V_\alpha\ge1$, and its sub-level sets
$\{V_\alpha\le r\}=\{|x|_S^2\le\alpha^{-1}\log r\}$ are compact, so that
$V_\alpha\in\mathcal C_\infty(\R^d)$. We conclude that $V_\alpha$ is a $Q$-Lyapunov function. This ends the proof of the first assertion of the proposition.

 The Gaussian density
$p(x,y)$ is continuous and positive, hence bounded above and below on every
compact set $\Lambda\times\Lambda$. By the above, $V_\beta$ is a $Q$-Lyapunov function for every
$\beta\in(0,\alpha_0]$. Since $m\ge2$, we have $\alpha/(2m)\in(0,\alpha_0]$,
so that $V=V_{\alpha/(2m)}$ and $\bar V=V_\alpha$ are $Q$-Lyapunov
functions. Moreover $V^{2m}=V_\alpha=\bar V$ and, since $V\ge1$,
$\eta_0(V)\le\eta_0(\bar V)=\eta_0(V_\alpha)<\infty$. We conclude that Assumptions~\ref{A:lyap} and \ref{A:mom}$_{m,1}$ are satisfied.

\emph{Assumption~\ref{A:ground}.} We check \eqref{eq:accessibility} and
apply Proposition~\ref{prop:A2}. Fix $r_0\ge r_1$ and set
\[
R:=\big(2m\log r_0/\alpha\big)^{1/2}
\quad\textup{so that}\quad V=V_{\alpha/(2m)}\implies
\{V\le r_0\}=\{|y|_S\le R\},
\]
 Let $s_S>0$ be the smallest eigenvalue of $S$. We have
 $$|z|^2\le|z|_S^2/s_S\quad\mbox{\rm and set}\quad \omega_1:=\norm{\Sigma^{-1}}/s_S.
 $$ For
all $x\in\R^d$ and all $y$ with $|y|_S\le R$, the triangle inequality,
\ref{G:contr} and $a<1$ give
\[
(y-T(x))'\Sigma^{-1}(y-T(x))
\le\omega_1\,\big(R+a|x|_S+b\big)^2
\le2\omega_1\big(|x|_S^2+(R+b)^2\big).
\]
Combining this with \ref{G:lower} we check that
\[
G(x)\,\inf_{y\in\{V\le r_0\}}p(x,y)
\ge c\,\exp\big(-(\omega+\omega_1)|x|_S^2\big)=c\,V(x)^{-\kappa}
\quad\textup{with}\quad
\kappa:=\frac{2m(\omega+\omega_1)}{\alpha},
\]
where $c>0$ depends on $R$, hence on $r_0$. This is
\eqref{eq:accessibility}, and Proposition~\ref{prop:A2} shows that
Assumption~\ref{A:ground} holds with this $\kappa$.
\end{proof}

Since the Lyapunov function $V=V_{\alpha/(2m)}$ depends on $m$, the exponent
$\kappa=2m(\omega+\omega_1)/\alpha$ of Assumption~\ref{A:ground} grows
linearly with $m$, and so does the exponent $\kappa_m$ of $\eta_0(\bar V)$ in
Theorem~\ref{thm:main}.

\begin{remark}\label{rem:gauss-drift}
Assumption~\ref{A:ground} can also be checked with Corollary~\ref{cor:drift},
which does not use the lower bound on the density $p$. Let $U(x):=|x|_S^2$,
and let $a_1,b_1$ be as in the proof of Proposition~\ref{prop:gaussian}. Since
$P(U)(x)=|T(x)|_S^2+\mathrm{tr}(\Sigma_S)$, condition~\ref{G:contr} gives
\[
U-P(U)\ \ge\ (1-a_1^2)\,|x|_S^2-b_1-\mathrm{tr}(\Sigma_S),
\]
while \ref{G:lower} gives
$$\log(\norm{G}_\infty/G)\le\log(\norm{G}_\infty/c_G)+\omega|x|_S^2.
$$ Hence the
condition of Corollary~\ref{cor:drift} holds outside a compact set for every
$\gamma>\omega/(1-a_1^2)$. Since $U=(2m/\alpha)\log V$ for
$V=V_{\alpha/(2m)}$, Corollary~\ref{cor:drift} applies with $a=2m/\alpha$ and
$b=0$, and Assumption~\ref{A:ground} holds with $\kappa=2m\gamma/\alpha$. This
exponent can be compared with the exponent $\kappa=2m(\omega+\omega_1)/\alpha$
given by \eqref{eq:accessibility}.
\end{remark}

\subsection{Coupled harmonic oscillators}\label{sec:harmonic}

We discuss the time-homogeneous coupled harmonic oscillator of
\cite{CDM2024,DelMoralHorton2023}. In this context we have $$
T(x):=Ax\andd
G(x):=\exp{\left(-x'Sx/2\right)}\quad \mbox{\rm with}\quad A'SA<S.
$$  

\begin{corollary}\label{cor:oscillator}
Assume $A'SA<S$. Then \ref{G:contr}--\ref{G:mono} hold, and for every
Gaussian initial distribution $\eta_0$ the conclusions of
Proposition~\ref{prop:gaussian} hold for some $\alpha>0$.
\end{corollary}

\begin{proof}
We have
\[
|Ax|_S^2=x'A'SAx\le a^2|x|_S^2 ,
\]
where $a^2<1$ is the largest eigenvalue of $S^{-1/2}A'SAS^{-1/2}$. Conditions~\ref{G:lower} and
\ref{G:mono} hold with $\omega=1/2$ and $R_0=0$. For a Gaussian $\eta_0$, we have
$\eta_0(V_\alpha)<\infty$ for $\alpha\in(0,\alpha_0]$ small enough.
\end{proof}

In this example the ground state is an explicit Gaussian function
\cite{CDM2024,DelMoralHorton2023}. In this case, Assumption~\ref{A:ground} can 
be checked directly. The flow $\eta_n$ is also Gaussian and given by explicit
Riccati-type recursions \cite[Section~5]{CDM2024}, which makes it a natural
benchmark for numerical experiments.

\subsection{Quartic oscillators with a guiding function}\label{sec:quartic}

Consider the potential energy function
$$x\in \R^d\mapsto W(x):=|x|^4/2+w|x|^2/2\quad \mbox{\rm with} \quad w\ge0.$$ The associated
Schrödinger operator is defined by $-\frac12\Delta+W$, where $\nabla$, $\nabla^2$ and $\Delta$
denote the gradient, the Hessian and the Laplacian on $\R^d$. In importance-sampled
DMC \cite{FoulkesMitasNeedsRajagopal2001,ReynoldsCeperleyAlderLester1982}, the particles (walkers) are driven by a guiding (trial) function
$\psi_T$, following the physics notation, not to
be confused with the Boltzmann--Gibbs
transformation $\psi_G$, and the potential energy $W$ is replaced by the local energy
$$
E_L:=-\frac12\Delta\psi_T/\psi_T+W.
$$ Indeed, for any smooth function $f$ we have
$$
\psi_T^{-1}\Big(\frac12\Delta-W\Big)(\psi_T\, f)=\frac12\Delta f+\nabla\log\psi_T\cdot\nabla f-E_L\, f ,
$$
so that, up to the conjugation by $\psi_T$, the semigroup $e^{t(\frac12\Delta-W)}$ is the
Feynman--Kac semigroup of the diffusion $$dY_t=\nabla\log\psi_T(Y_t)\,dt+dB_t,$$ where $B_t$ is a
$d$-dimensional Brownian motion, with killing rate $E_L$. We take the guiding function
$\psi_T(x):=\exp{(-|x|^3/3)}$, which solves the eikonal equation
$|\nabla\log\psi_T|^2=2W$ at leading order and we have
$$\nabla\log\psi_T(x)=-|x|\,x\andd\Delta\log\psi_T(x)=-(d+1)|x|\implies
E_L(x)=\frac{d+1}{2}\,|x|+\frac w2\,|x|^2 .
$$
The drift $-|x|\,x$ is superlinear, so that its explicit Euler scheme is
unstable (see Section~\ref{sub:comments_g}). We use the split-step backward Euler scheme
\cite{HighamMaoStuart2002} with time step $\delta>0$: the drift step is implicit, and the
Gaussian increment is added afterwards, that is,
\[
X_{n+1}=T_\delta(X_n)+\sqrt\delta\,Z_{n+1}\qquad\mbox{\rm with}\qquad
T_\delta(x)+\delta\,|T_\delta(x)|\,T_\delta(x)=x,
\]
where the $Z_n$ are independent standard Gaussian vectors of $\R^d$. Solving
the implicit equation, we find
\[
T_\delta(x)=\frac{2x}{1+\sqrt{1+4\delta|x|}} .
\]
In contrast with the fully implicit
scheme, the resulting transition is Gaussian. Together with the weight $e^{-\delta E_L}$
over the same time step, this gives the model
\[
G(x):=e^{-\delta E_L(x)}\andd
P(x,\cdot):=\mathcal N\big(T_\delta(x),\delta I\big).
\]

\begin{corollary}\label{cor:quartic}
For the model above, \ref{G:contr}--\ref{G:mono} hold with $S=I$. In
particular, for every $m\ge2$ and every initial distribution $\eta_0$ with
$\eta_0(V_\alpha)<\infty$ for some $\alpha\in(0,\alpha_0]$, for
instance compactly supported, Theorems~\ref{thm:main}
and~\ref{thm:genealogy} and Corollary~\ref{cor:ground} apply, for test
functions $|f|\le e^{\alpha|x|^2/(2m)}$.
\end{corollary}

\begin{proof}
The map $T_\delta$ is continuous. Taking norms in its defining equation gives
$$|T_\delta(x)|+\delta|T_\delta(x)|^2=|x|\implies
|T_\delta(x)|\le\sqrt{|x|/\delta}\le |x|/2+1/(2\delta),
$$
which yields \ref{G:contr}
with $a=1/2$ and $b=1/(2\delta)$. The local energy is non-negative, radial
and non-decreasing in $|x|$, so that $G\le1$ and \ref{G:mono} holds with
$R_0=0$. Finally,
$$
(d+1)|x|/2\le|x|^2/2+(d+1)^2/8
$$
gives \ref{G:lower} with
$\omega=\delta(1+w)/2$.
\end{proof}

The results concern the discrete-time model $Q=G\,P$; the particles
approximate the corresponding Feynman--Kac flow, and
$-\delta^{-1}\log\lambda$ approximates the ground state energy up to a
time-step error, which is outside the scope of this article. For quartic
potentials whose leading part is not radial, the same argument applies
with a guiding function that solves the eikonal equation
$|\nabla\log\psi_T|^2=2W$ at leading order; otherwise the local energy
grows quartically in some directions, or is not bounded below, and
\ref{G:lower} fails, or $G$ is unbounded.

\subsection{Double wells with a guiding function}\label{sec:double-well}

Consider the potential energy function
$$x\in \R^d\mapsto W(x):=\gamma\,(|x|^2-1)^2\quad \mbox{\rm with} \quad \gamma>0.
$$ We take the guiding function
$\psi_T:=e^{-\varphi}$ with
$\varphi(x):=\sqrt{2\gamma}\,g(|x|)$,
where
$$
g(r):=r^3/3-r\quad\mbox{\rm for}\quad r\ge1
\andd
g(r):=r^4/4-r^2/2-5/12\quad\mbox{\rm for}\quad r<1,
$$
so that $x\mapsto g(|x|)$ is of class
$\mathcal C^2$ on $\R^d$, and
$|\nabla\varphi|^2=2W$ on $\{|x|\ge1\}$.
The local energy
$$
E_L=W-\frac12|\nabla\varphi|^2+\frac12\Delta\varphi
$$ is continuous. In addition, we have
\[
E_L(x)=\sqrt{\frac\gamma2}\,\Big(2|x|+(d-1)\,\frac{|x|^2-1}{|x|}\Big)
\qquad\textup{for }|x|\ge1 .
\]
On $\{|x|\ge1\}$, the eigenvalues of $\nabla^2\varphi$ are
$$
2\sqrt{2\gamma}\,|x|\andd\sqrt{2\gamma}\,(|x|^2-1)/|x|,
$$
which are non-negative. On
$\{|x|<1\}$, they are
$$
\sqrt{2\gamma}\,(3|x|^2-1)\andd
\sqrt{2\gamma}\,(|x|^2-1),
$$
which are bounded below by $-\sqrt{2\gamma}$.
We conclude that $\nabla^2\varphi\ge-\sqrt{2\gamma}\,I$. For $0<\delta<1/\sqrt{2\gamma}$, we consider the model
\[
G(x):=e^{-\delta E_L(x)},\qquad
P(x,\cdot):=\mathcal N\big(T_\delta(x),\delta I\big),\qquad
T_\delta(x)+\delta\,\nabla\varphi\big(T_\delta(x)\big)=x ,
\]
given by the split-step backward Euler
scheme of the drift
$\nabla\log\psi_T=-\nabla\varphi$.

\begin{corollary}\label{cor:double-well}
For the model above, $T_\delta$ is well defined and continuous, and
\ref{G:contr}--\ref{G:mono} hold with $S=I$. The conclusions of
Corollary~\ref{cor:quartic} hold.
\end{corollary}

\begin{proof}
Set $F(y):=y+\delta\nabla\varphi(y)$. Since $\nabla^2\varphi\ge-\sqrt{2\gamma}\,I$, we have
$$(F(y)-F(z))\cdot(y-z)\ge(1-\delta\sqrt{2\gamma})\,|y-z|^2,
$$ so that the continuous map $F$
is strongly monotone. By the Browder--Minty theorem, $F$ is a bijection of
$\R^d$, and its inverse $T_\delta$ is Lipschitz with constant
$1/(1-\delta\sqrt{2\gamma})$. Let $x=F(y)$. If $|y|\ge1$, then we have
$$\nabla\varphi(y)\cdot y=\sqrt{2\gamma}\,(|y|^2-1)\,|y|\ge0.
$$ We also have
\[
|x|\,|y|\ge x\cdot y=|y|^2+\delta\sqrt{2\gamma}\,(|y|^2-1)\,|y|
\quad\Longrightarrow\quad |x|\ge|y|+\delta\sqrt{2\gamma}\,(|y|^2-1).
\]
Hence there exists $R_\delta\ge1$ such that
\[
  |y|\ge R_\delta\implies|x|\ge2|y|,
  \qquad\text{so that}\qquad
  |T_\delta(x)|\le\frac{|x|}{2}+R_\delta\quad\text{for all }x\in\R^d ,
\]
which is \ref{G:contr} with $a=1/2$ and $b=R_\delta$. The local energy
$E_L$ is continuous and positive on $\{|x|\ge1\}$, hence bounded below, and
$E_L(x)\le c\,(1+|x|)$. Thus, for every $\omega>0$ and some $c_G>0$,
\[
  \sup G<\infty
  \andd
  G(x)\ge e^{-\delta c\,(1+|x|)}\ge c_G\,e^{-\omega|x|^2},
\]
which is \ref{G:lower}. Finally, $G$ is radial, non-increasing in $|x|$ on
$\{|x|\ge1\}$, and tends to $0$ at infinity. We choose $R_0\ge1$ such that
$G(y)\le\min_{\{|z|\le1\}}G$ for $|y|\ge R_0$. For $|x|\le|y|$ with
$|y|\ge R_0$, we have
\[
  |x|\ge1\implies G(x)\ge G(y)
  \andd
  |x|<1\implies G(x)\ge\min_{\{|z|\le1\}}G\ge G(y),
\]
where the first implication follows from the monotonicity of $G$ on
$\{|x|\ge1\}$. This is \ref{G:mono}.
\end{proof}

The guiding function only needs to be accurate at infinity: the conditions
\ref{G:contr}--\ref{G:mono} only involve the behaviour of the model outside
a compact set. The quality of $\psi_T$ near the wells and the barrier affects
the constants, not the validity of the estimates. For deep wells,
that is for large values of $\gamma$, the
contraction rate $\rho$ of Lemma~\ref{lem:contraction} and the other
constants are expected to degrade exponentially with the height of the
barrier. The estimates remain uniform in time, but they are then only
informative for very large $N$.

% ==================================================================
\section{Numerical experiments}\label{sec:numerics}
% ==================================================================

\subsection{Convergence rate}\label{sec:num-rate}

All the experiments are one-dimensional, with the multinomial selection and
$\eta_0=\mathcal N(0,1)$; the $\L_2$ errors are estimated with $200$
independent runs. We first consider the test function $f(x)=x^2$ and four
models.
\begin{enumerate}[label=(\alph*)]
  \item[(a)] The harmonic oscillator $T(x)=Ax$, $\Sigma=1$,
        $G(x)=e^{-x^2/2}$, with $A=0.9$, which satisfies
        Corollary~\ref{cor:oscillator}. The
        flow is Gaussian, $\eta_n=\mathcal N(0,v_n)$ with
        $v_{n+1}=A^2v_n/(1+v_n)+1$, so that $\eta_n(f)=v_n$ is exact.
       \item[(b)] Same as (a) but with $A=1.5$, for which the condition $A'SA<S$
        of Corollary~\ref{cor:oscillator} fails.
   
  \item[(c)] The guided quartic oscillator of Corollary~\ref{cor:quartic},
        with $d=1$, $w=0$ and $\delta=0.25$, so that $G(x)=e^{-\delta|x|}$.
  \item[(d)] The unguided quartic oscillator $G(x)=e^{-\delta x^4/2}$,
        $T(x)=x$, $\Sigma=\delta=0.25$, which is outside our assumptions.
\end{enumerate}
For (c) and (d), $\eta_n(f)$ is computed by quadrature on a grid of
$[-8,8]$ with step $0.004$; doubling the step changes $\eta_{1000}(f)$ by less
than $10^{-5}$.

\begin{figure}[!h]
\centering
\includegraphics[width=\textwidth]{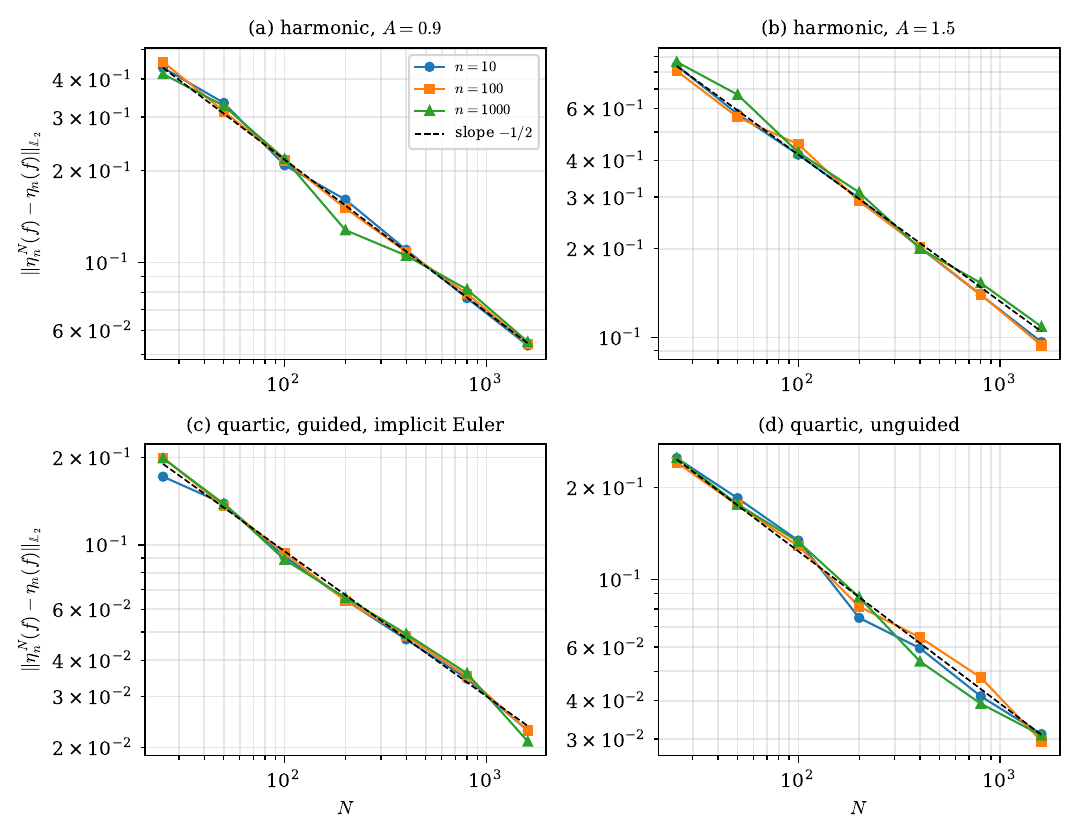}
\caption{$\L_2$ error $\E(|\eta^N_n(f)-\eta_n(f)|^2)^{1/2}$ with $f(x)=x^2$, as a
function of $N$, at the times $n=10,100,1000$, for the models (a)--(d). The
dashed line has slope $-1/2$.}
\label{fig:convergence}
\end{figure}

\begin{figure}[!h]
\centering
\includegraphics[width=\textwidth]{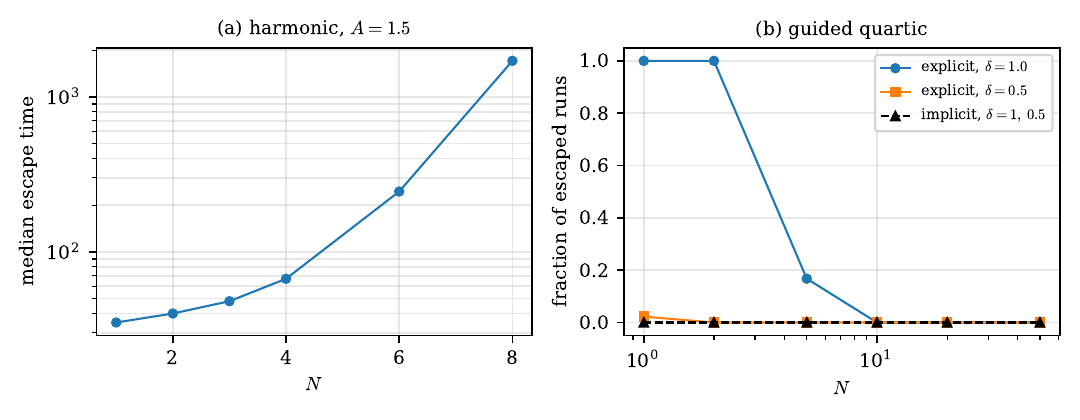}
\caption{Escape of the whole population. (a) Harmonic oscillator with
$A=1.5$: median escape time as a function of $N$. (b) Guided quartic
oscillator: fraction of the $400$ runs that escaped before $n=2\cdot10^4$,
for the explicit and the split-step backward Euler schemes.}
\label{fig:escape}
\end{figure}

In the four cases, the error decays like $N^{-1/2}$ for $N$ between $25$ and
$1600$, and the curves for $n=10$, $100$ and $1000$ are indistinguishable
(Figure~\ref{fig:convergence}), in agreement with Theorem~\ref{thm:main}
for (a) and (c). For (b), time-uniform estimates fail as explained in Section \ref{sub:comments_g}, but the escape of the population occurs on time
scales which grow exponentially with $N$ and are not visible here.

\subsection{Escape of the population}\label{sec:num-escape}

Figure~\ref{fig:escape} shows the time scales of the escape. A population is declared
escaped when $\min_i|\xi^i_n|>10^6$, and we use $400$ runs of $2\cdot10^4$
steps. For the harmonic oscillator with $A=1.5$, the median escape time is
$35$, $40$, $48$, $67$, $245$ and $1706$ for $N=1,2,3,4,6,8$; with $A=0.9$,
no run escapes. For the guided quartic oscillator with $\delta=1$, all the
runs of the explicit Euler scheme escape for $N=1,2$, $17\%$ of them for
$N=5$, and none for $N\ge10$; with the implicit scheme, no run escapes.

\subsection{Top of the spectrum}\label{sec:num-spectrum}

We now estimate the leading eigenvalue
$\lambda$, the quasi-invariant measure $\eta_\infty$ and the ground state $h$
of three models: the harmonic oscillator~(a); the guided quartic
oscillator~(c); and the guided double well of
Corollary~\ref{cor:double-well} with $d=1$, $\gamma=4$ and $\delta=0.1<1/\sqrt{2\gamma}$.
In the last case, the implicit drift step
can be solved in closed form: $T_\delta$ is odd, $|T_\delta(x)|\ge1$ if and only if
$|x|\ge1$, and $|T_\delta(x)|$ is the positive root of a quadratic equation
for $|x|\ge1$, and the real root of a cubic equation for $|x|<1$. The
reference values are the leading eigenvalue and the right and left
eigenvectors of the operator $Q$ discretised on a grid of $[-\ell,\ell]$ with
step $0.005$, with $\ell=10,6,5$, normalised by $\eta_\infty(h)=1$; doubling the
step changes $\lambda$ by less than $3\cdot10^{-6}$.

\begin{figure}[!h]
\centering
\includegraphics[width=\textwidth]{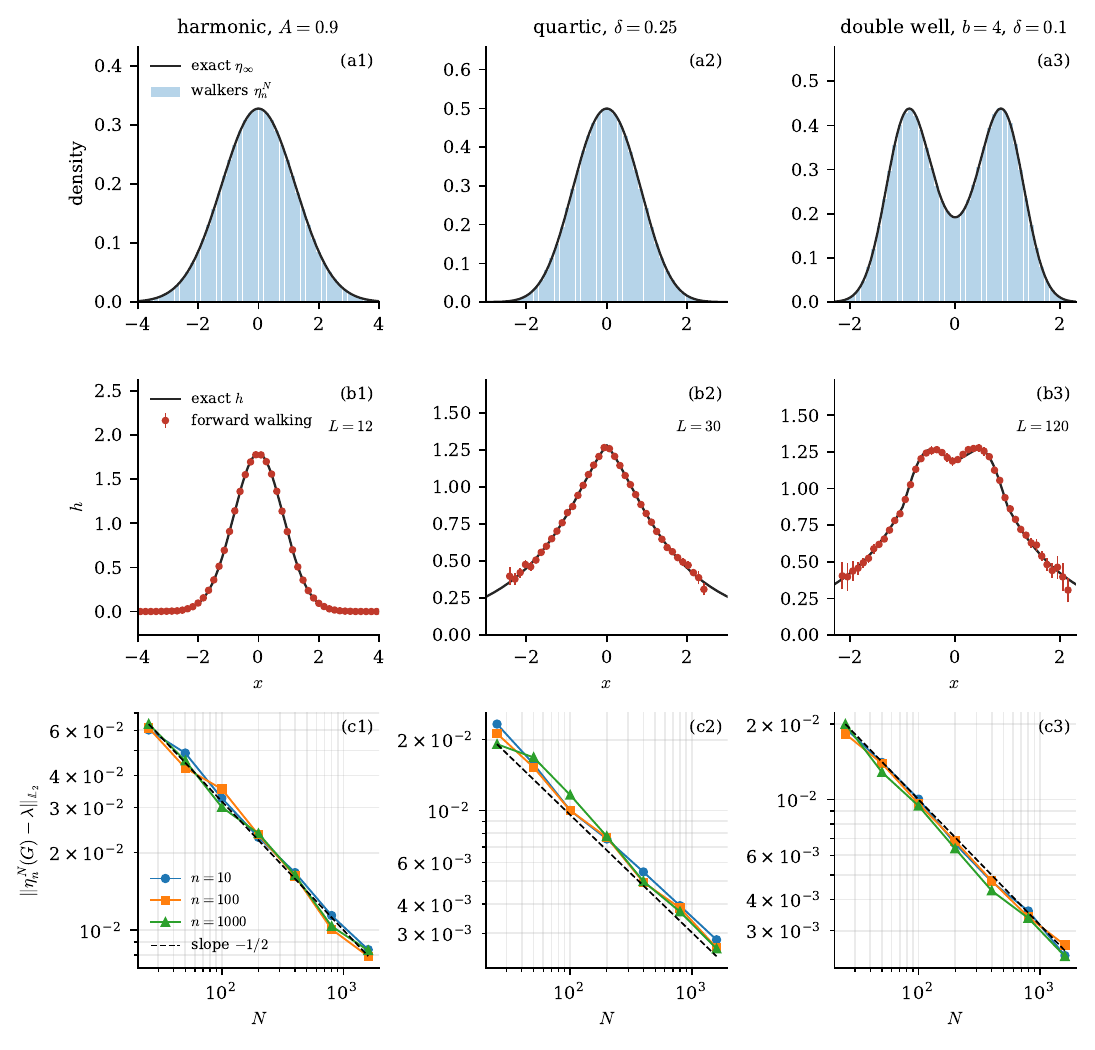}
\caption{Top of the spectrum. (a) Quasi-invariant measure $\eta_\infty$
(line) and histogram of the particles, averaged over time and over $20$ runs
with $N=1000$. (b) Ground state $h$, normalised by $\eta_\infty(h)=1$ (line),
and its forward walking estimate with lag $L=n-k$ (dots, with two standard
errors over the $20$ runs). (c) $\L_2$ error of the eigenvalue estimate
$\eta^N_n(G)$ as a function of $N$, at the times $n=10,100,1000$, with $200$
runs; the dashed line has slope $-1/2$.}
\label{fig:spectrum}
\end{figure}

The eigenvalue is estimated by $\eta^N_n(G)$, as in
Corollary~\ref{cor:ground}. The ground state is estimated with the ancestral
lines, by forward walking. By \eqref{eq:target-genealogy}, for a small
interval $B$, the ratio
\[
\frac{\QQ^N_n\big((\ind_B)_{[k]}\big)}{\eta^N_k(\ind_B)}
\quad\textup{estimates}\quad
\frac{\eta_k(H_{n-k}\,\ind_B)}{\eta_k(H_{n-k})\,\eta_k(\ind_B)},
\]
that is, approximately, the mean value of $H_{n-k}$ on $B$. Since $H_{n-k}\to h$ at the geometric rate
$\lambda_1/\lambda$, where $\lambda_1$ is the second largest eigenvalue of
$Q$ in modulus, which is real in our three examples, this gives
an estimate of $h$ on $B$. In terms of the particles,
\[
N\,\QQ^N_n\big((\ind_B)_{[k]}\big)=\sum_{1\le i\le N}d^i_{k,n}\,\ind_B(\xi^i_k),
\]
where $d^i_{k,n}$ is the number of descendants at time $n$ of the particle
$\xi^i_k$. We use the lag
$n-k=12,30,120$, for which $(\lambda_1/\lambda)^{n-k}<4\cdot10^{-3}$ for the
three models, average over $k$ along runs of $4000$, $4000$ and $6000$
steps after a burn-in of $50$, $100$ and $300$ steps, and use $20$
independent runs with $N=1000$. The lags are small compared with $N$, as
required for Theorem~\ref{thm:genealogy} to be informative.

Figure~\ref{fig:spectrum} shows the results. The histograms of the particles
match $\eta_\infty$, the forward walking estimates match $h$, including the
two bumps of the double well, and the error on $\lambda$ decays like
$N^{-1/2}$, uniformly in $n$, as predicted by Corollary~\ref{cor:ground}.
The time averages of $\eta^N_n(G)$ over the same runs are given in
Table~\ref{tab:lambda}.

\begin{figure}[!h]
\centering
\includegraphics[width=\textwidth]{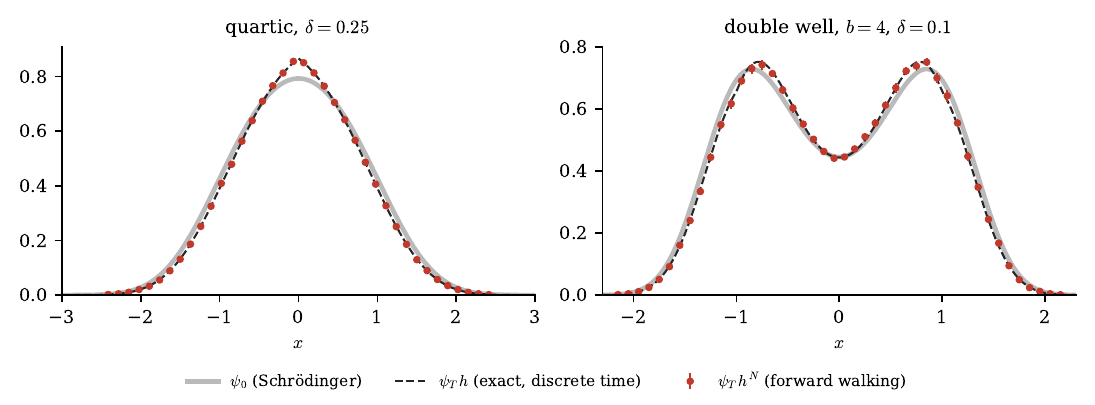}
\caption{Guided models: ground state $\psi_0$ of $-\frac12\Delta+W$ (grey),
$\psi_T\,h$ for the discrete-time operator $Q$ (dashed), and its forward
walking estimate $\psi_T\,h^N$ (dots), all normalised in $\L_2(dx)$.}
\label{fig:ground-states}
\end{figure}

For the guided models, let $H_{\rm S}:=-\frac12\Delta+W$ be the Schrödinger
operator, with ground state energy $e_0$ and ground state $\psi_0$. For
every smooth function $u$, we have
\[
\psi_T^{-1}H_{\rm S}(\psi_T\,u)=E_L\,u-\frac12\Delta u-\nabla\log\psi_T\cdot\nabla u ,
\]
so that $Q=e^{-\delta E_L}P$ is a time discretisation of the operator
$e^{-\delta\,\psi_T^{-1}H_{\rm S}\psi_T}$. Hence $-\delta^{-1}\log\lambda$ approximates $e_0$,
$h$ approximates $\psi_0/\psi_T$ and $\eta_\infty$ approximates the mixed
distribution $\psi_T\psi_0$, up to normalisation and up to a time-step error
of order $\delta$. Figure~\ref{fig:ground-states} shows the corresponding
estimates of $\psi_0$; the difference between $\psi_0$ and $\psi_T\,h$ is the
time-step error, which is not reduced by increasing $N$.

\begin{table}[ht]
\centering
\small
\begin{tabular}{lccccc}
\hline
model & $\lambda$ (grid) & particle estimate & $\lambda_1/\lambda$ & $-\delta^{-1}\log\lambda$ & $e_0$\\
\hline
harmonic, $A=0.9$ & $0.63450$ & $0.63449\pm0.00004$ & $0.362$ & -- & --\\
quartic, $\delta=0.25$ & $0.86135$ & $0.86132\pm0.00002$ & $0.715$ & $0.597$ & $0.530$\\
double well, $\gamma=4$, $\delta=0.1$ & $0.78917$ & $0.78916\pm0.00002$ & $0.954$ & $2.368$ & $2.290$\\
\hline
\end{tabular}
\caption{Leading eigenvalue $\lambda$ of $Q$: reference value computed on a
grid, and time average of $\eta^N_n(G)$ over $20$ runs with $N=1000$ ($\pm$
one standard error). The ratio $\lambda_1/\lambda$, where $\lambda_1$ is the
second largest eigenvalue of $Q$ in modulus (computed on the same grid), is the geometric
rate of convergence of $H_{n-k}$ to $h$: it governs the bias of the forward
walking estimate of $h$ and determines the lags $n-k$ used in
Section~\ref{sec:num-spectrum}. For the guided models, $-\delta^{-1}\log\lambda$ is
compared with the ground state energy $e_0$ of the Schrödinger operator
$-\frac12\Delta+W$ of Sections~\ref{sec:quartic} and~\ref{sec:double-well},
computed by finite differences; the difference is the time-step error
(Section~\ref{sec:num-spectrum}).}
\label{tab:lambda}
\end{table}

% ==================================================================
\section{Concluding remarks}\label{sec:concluding}
% ==================================================================

We have shown that Feynman--Kac particle models on non-compact state spaces
converge at the rate $N^{-1/2}$, uniformly in time, under Lyapunov
conditions and a lower bound on the ground state, and that the same
localisation argument controls the ancestral lines of the particles. The two
key ingredients are the exact identities \eqref{eq:Hident}, which express the
normalised potentials in terms of the ground state, and the localisation of a
fixed fraction of the particles in a compact set, outside an event of
arbitrarily small polynomial probability. Several questions remain open.
\begin{itemize}[leftmargin=*]
  \item \emph{Superquadratic potentials without guiding function.} As shown in Section \ref{sub:comments_g}, the inverse moments used on the bad event
        are infinite, while the numerical experiments suggest that the rate
        $N^{-1/2}$ still holds uniformly in time for $N\ge2$. This requires
        an argument on the bad event that does not rely on inverse moments.
  \item \emph{Bias.} The decomposition of Section~\ref{sec:decomp} suggests
        a time-uniform bias of order $1/N$ for $\eta^N_n(f)$, and of order
        $(1+n-k)/N$ for the genealogical tree, as under uniform mixing
        conditions.
  \item \emph{Time-inhomogeneous and continuous time models.} For particle
        filters driven by observations there is no ground state, and the
        identities \eqref{eq:Hident} have to be replaced by their
        counterparts for the limits of the normalised potentials. In
        continuous time, the deterministic estimates of
        Section~\ref{sec:prelim} carry over, but the particle part requires
        martingale inequalities for the jump interactions of Moran-type
        systems \cite{ArnaudonDelMoral2020,DelMoralMiclo2000Moran,DelMoralMiclo2003,Rousset2006}.
        Under uniform stability conditions, time-uniform $\L_p$ and
        exponential concentration estimates for these continuous time
        particle systems are obtained in \cite{JournelRousset2024}.
  \item \emph{Estimators of the ground state.} Theorem~\ref{thm:genealogy}
        controls the fluctuations of the ancestral occupation measures. The
        time-averaged forward walking estimators and the lagged estimators of
        \cite{AwadelkarimCaffarelDelMoralJasra2025} are analysed in the
        companion article \cite{DelMoralGerberJasraLagged}.
\end{itemize}

\paragraph{Hard killing.} Our assumptions require a strictly positive
potential. With hard killing, that is $G=\ind_A$ for some set $A$, all the
particles may exit $A$ at the same step. On a fixed time horizon, the
probability of this extinction is exponentially small in $N$
\cite[Section~7.4.1]{DelMoral2004}, but with a fixed number of particles it
occurs almost surely in the long run as soon as $P(x,E\setminus A)$ is
bounded below by a positive constant, so that no time-uniform estimate can
hold for this particle model. In discrete time, there is a simple remedy:
the normalised flow $\psi_{\ind_A}(\eta_n)$ is the Feynman--Kac flow
associated with the potential $\widehat G:=P(\ind_A)$ and the Markov kernel
\[
\widehat P(x,dy):=P(x,dy)\,\ind_A(y)/P(\ind_A)(x)
\]
of the mutation conditioned to stay in $A$ \cite{DelMoralDoucet2004},
\cite[Section~12.4.4]{DelMoral2004}. The corresponding particle model, in
which the particles never leave $A$, is defined for all times, and our
results apply to it as soon as the assumptions hold for
$\widehat Q:=\widehat G\,\widehat P$ on $\bar A$; for a relatively compact
set $A$, the state space $\bar A$ is compact and time-uniform estimates are
classical. In continuous time, killing at the boundary of a domain leads to
the Fleming--Viot particle systems of \cite{BurdzyHolystMarch2000}, whose
non-extinction is a delicate question. The proof of the general
non-extinction result of \cite{BurdzyHolystMarch2000} contains an error, and
non-extinction is only established for some Lipschitz domains and a large
enough number of particles \cite{BieniekBurdzyFinch2012}, while all the
particles may reach the boundary in finite time in the presence of a strong
drift \cite{BieniekBurdzyPal2012}.

Finally, the polynomial dependence on $\eta_0(\bar V)$ and the dependence of
the constants on the contraction rate $\rho$, which may be exponentially
small in metastable situations, are not optimised.

\appendix
% The table of contents only lists the entry "Appendix"
\phantomsection
\addcontentsline{toc}{section}{Appendix}
\addtocontents{toc}{\protect\setcounter{tocdepth}{-1}}
% ==================================================================
\section{Proof of Lemma~\ref{lem:eigen}}\label{app:proof-eigen}
% ==================================================================

\begin{proof}[Proof of Lemma~\ref{lem:eigen}]
Under Assumption~\ref{A:lyap}, the hypotheses of
\cite[Theorem~1.3]{DelMoralHortonJasra2023} are satisfied, and $Q$ is a stable $V$-positive semigroup in
the sense of \cite{DelMoralHortonJasra2023}. Indeed, these hypotheses are
condition $(A)_V$ and condition (1.18) of that paper. Condition (1.18)
requires $Q(V)/V\le\Theta$ for some $\Theta\in\mathcal B_0(E)$, and
$Q(f)\in\mathcal B_{0,V}(E)$, that is $Q(f)/V\in\mathcal B_0(E)$, for
positive $f\in\BV$; here $\mathcal B_0(E)$ is the set of bounded functions
that vanish at infinity and are locally lower bounded, i.e.\ bounded below
by a positive constant on each compact set. The first requirement is
Definition~\ref{def:QLyap}(ii), since the continuous and strictly positive
function $\Theta_V\in\mathcal C_0(E)$ is bounded below by a positive
constant on each compact set. For the second, let $f>0$ with
$\norm{f}_V<\infty$. On the one hand
\[Q(f)/V\le\norm{f}_V\,Q(V)/V\le\norm{f}_V\,\Theta_V\]
vanishes at infinity. On the other hand, for $r\ge r_1$ and
$x\in\{V\le r\}$, we have
\begin{align*}
  \frac{Q(f)(x)}{V(x)}\ &\ge \ \frac1r\,G(x)\int_{\{V\le r\}}p(x,y)f(y)\,\nu(dy)\\
  &\ge \frac1r\,\inf_{\{V\le r\}}G\ \inf_{\{V\le r\}^2}p\ \nu\big(f\ind_{\{V\le r\}}\big)>0.
\end{align*}
Thus the function $Q(f)/V$ is locally lower bounded, since every compact set
is contained in some sub-level set $\{V\le r\}$.

 The existence of the
eigen-triple, the product formula showing $h>0$, and $\eta_\infty(h)=1$ are
established in \cite[Section~4.3.1]{DelMoralHortonJasra2023}, see also
\cite[eqs.~(60)--(61)]{ArnaudonDelMoralOuhabaz2023}. The local lower bound
on $h$ follows from the absolutely continuous minorisation, as in
\cite[Section~4.3.2]{DelMoralHortonJasra2023}: for $x\in\{V\le r\}$ and
$r\ge r_1$, we have
\[\lambda h(x)=G(x)\int p(x,y)h(y)\nu(dy)\ge \left(\inf_{\{V\le r\}}G\right)~\left(\inf_{\{V\le r\}^2}p\right)~\nu(h\ind_{\{V\le r\}})>0,\]
and the case $1\le r<r_1$ follows since $r\mapsto\inf_{\{V\le r\}}h$ is
non-increasing. The identity $\lambda=\eta_\infty(G)$ follows from
$\eta_\infty Q(1)=\lambda\,\eta_\infty(1)$, and the limit formula for $h$ is
established in \cite[Section~4.3.1]{DelMoralHortonJasra2023}. Let
$\mu\in\PV$. Since $\phi^n(\eta_\infty)=\eta_\infty$, the estimate \eqref{1st-expo} of
Lemma~\ref{lem:stability}, which only uses Assumption~\ref{A:lyap}, applied
with $\eta=\eta_\infty$ and $r$ large enough so that
$\mu(V\le r)\wedge\eta_\infty(V\le r)>0$, yields the estimate
\[
  \norm{\phi^n(\mu)-\eta_\infty}_V\le c_{\mu,r}\,e^{-\rho n}\,\norm{\mu-\eta_\infty}_V
  \longrightarrow_{n\to\infty}0,
\]
for some finite constant $c_{\mu,r}$. Applied to $\mu=\delta_x$ and to a
fixed point $\mu=\phi(\mu)$ of $\phi$ in $\PV$, this gives
\[
  \eta_\infty=\lim_{n\to\infty}\phi^n(\delta_x)
  \andd
  \mu=\lim_{n\to\infty}\phi^n(\mu)=\eta_\infty .
\]
Since $\delta_x\in\mathscr P_U(E)$ for every $U\in\mathcal C_\infty(E)$,
these limits do not depend on the choice of $V$.

Finally, the results of \cite{DelMoralHortonJasra2023} used in this article
hold for every reference measure in $\PV$; we always use $\eta_\infty$, for
which the normalised functions of \cite[eq.~(3.1)]{DelMoralHortonJasra2023},
built with the auxiliary function $1$, are the potentials $H_l$ defined in
\eqref{eq:defH}.
\end{proof}

% ==================================================================
\section{Checking the assumptions: proofs of Propositions~\ref{prop:A2}, \ref{prop:sub} and~\ref{prop:A3}}\label{app:proofs-setting}
% ==================================================================

\begin{proof}[Proof of Proposition~\ref{prop:A2}]
Set $B:=\{V\le r_0\}$. For every $x\in E$ we have
\[
  h(x)=\frac{1}{\lambda}\,G(x)\int p(x,y)h(y)\,\nu(dy)
  \ge\frac{1}{\lambda}\,G(x)\inf_{y\in B}p(x,y)\;\nu(h\ind_B)
  \ge\frac{c_{\rm acc}\,\nu(h\ind_B)}{\lambda}\,V(x)^{-\kappa}.
\]
Also note that $\nu(h\ind_B)\ge\nu(B)\inf_Bh>0$ , by Assumption~\ref{A:lyap} and
Lemma~\ref{lem:eigen}.
\end{proof}

\begin{proof}[Proof of Proposition~\ref{prop:sub}]
We normalise the potential and the eigenvalue by setting
\[
\bar G:=\frac{G}{\norm{G}_\infty}\le1
\andd
\bar\lambda:=\frac{\lambda}{\norm{G}_\infty}.
\]
By Lemma~\ref{lem:eigen}, $\bar\lambda=\eta_\infty(\bar G)\le1$. In this
notation, the eigen-equation $Q(h)=\lambda h$ and the condition
\eqref{eq:sub} read
\begin{equation}\label{eq:sub-normalised}
\bar G\,P(h)=\bar\lambda\,h\quad\textup{on }E
\andd
\bar G\,P(\varphi)\ge\varphi\quad\textup{on }E\setminus K_0 .
\end{equation}

\emph{Hitting time of a compact set.} Let $(X_n)_{n\ge0}$ be a Markov chain
with transition $P$; we write $\P_x$ and $\E_x$ for its law and the
corresponding expectation when $X_0=x$. Fix $r\ge(1+c_V)/(1-\epsilon_V)$
large enough so that the compact set $K_0$ is contained in the sub-level set
$K:=\{V\le r\}$. By Definition~\ref{def:QLyap}(i), we have
\[
P(V)-V\le-(1-\epsilon_V)\,V+c_V\le-1\qquad\textup{on }E\setminus K .
\]
Consider the hitting time $T_K:=\inf\{n\ge0:\ X_n\in K\}$. The above drift
inequality shows that $V(X_{T_K\wedge n})+T_K\wedge n$ is a non-negative
supermartingale under $\P_x$. Hence $\E_x(T_K\wedge n)\le V(x)$ and, by
monotone convergence,
\[
\E_x(T_K)\le V(x)<\infty
\quad\Longrightarrow\quad
\lim_{n\to\infty}\P_x(T_K>n)=0\qquad\textup{for every }x\in E .
\]

\emph{Lower bound in terms of the ground state.} By the first identity in
\eqref{eq:sub-normalised} and the Markov property, the process
\[
M_n:=\bar\lambda^{-n}\,h(X_n)\prod_{0\le k<n}\bar G(X_k)
\]
is a non-negative martingale under $\P_x$. We apply the optional stopping
theorem at the bounded time $T_K\wedge n$. Since $\bar\lambda\le1$ and
$X_{T_K}\in K$ on the event $\{T_K\le n\}$, we obtain
\begin{equation}\label{eq:hh}
h(x)=\E_x\big(M_{T_K\wedge n}\big)\ge\Big(\inf_Kh\Big)\,\E_x\Big(\prod_{0\le k<T_K}\bar G(X_k)\,;\,T_K\le n\Big).
\end{equation}
\emph{Comparison with $\varphi$.} Consider the stopped process
\[
Y_n:=\varphi(X_{T_K\wedge n})\prod_{0\le k<T_K\wedge n}\bar G(X_k),
\]
which takes values in $[0,1]$ since $\bar G\le1$ and $\varphi\le1$. On the
event $\{T_K\le n\}$ we have $Y_{n+1}=Y_n$. The event $\{T_K>n\}$ only
depends on $(X_0,\dots,X_n)$, and on this event $X_n\notin K\supset K_0$.
By the second inequality in \eqref{eq:sub-normalised}, we have
\[
\E_x\big(Y_{n+1}\,|\,X_0,\dots,X_n\big)
=\bar G(X_n)\,P(\varphi)(X_n)\prod_{0\le k<n}\bar G(X_k)\ \ge\ Y_n
\qquad\textup{on }\{T_K>n\}.
\]
Hence $(Y_n)$ is a submartingale under $\P_x$. Since $\varphi\le1$, this
yields
\[
\varphi(x)=Y_0\le\E_x(Y_n)
\le\E_x\Big(\prod_{0\le k<T_K}\bar G(X_k)\,;\,T_K\le n\Big)+\P_x(T_K>n)
\le\frac{h(x)}{\inf_Kh}+\P_x(T_K>n),
\]
where the last inequality follows from \eqref{eq:hh}, and $\inf_Kh>0$ by
Lemma~\ref{lem:eigen}. Letting $n\to\infty$, we obtain
$h(x)\ge(\inf_Kh)\,\varphi(x)$ for every $x\in E$. This is the first claim,
with $c:=\inf_{\{V\le r\}}h$. When $\varphi=V^{-\kappa}$, this is
Assumption~\ref{A:ground} with $c_h=\inf_{\{V\le r\}}h$, for any
$r\ge(1+c_V)/(1-\epsilon_V)$ such that $K_0\subset\{V\le r\}$.
\end{proof}

\begin{proof}[Proof of Proposition~\ref{prop:A3}]
(i) Set $U:=V_0^{1/\iota}$. The function $U$ is continuous, $U\ge1$, and its
sub-level sets $\{U\le r\}=\{V_0\le r^\iota\}$ are compact, so that
$U\in\mathcal C_\infty(E)$. By Jensen's inequality and the subadditivity of
$t\mapsto t^{1/\iota}$, we have
\[P(U)\le P(V_0)^{1/\iota}\le(\epsilon_{V_0}V_0+c_{V_0})^{1/\iota}\le\epsilon_{V_0}^{1/\iota}U+c_{V_0}^{1/\iota}.\]
In the same vein we have
\[Q(U)/U\le G^{1-1/\iota}\big(Q(V_0)/V_0\big)^{1/\iota}\le\norm{G}_\infty^{1-1/\iota}\Theta_{V_0}^{1/\iota}\in\mathcal C_0(E).
\]
Finally, the monotonicity condition (iii) holds for $U$ with the compact set
$\Lambda_{V_0}$, by the remark following Definition~\ref{def:QLyap} applied
with $g(t)=t^{1/\iota}$. For the second claim, take $\iota=2m$; then
$V^{2m}=V_0=\bar V$, and $\eta_0(V)\le\eta_0(V_0)$ since $1\le V\le V_0$.
(ii) Condition (i) of Definition~\ref{def:QLyap} holds by assumption.
Condition (ii) follows from $V^\iota\ge1$, which gives
\[Q(V^\iota)/V^\iota\le G\,(\epsilon+c)\quad\textup{with}\quad G\in\mathcal C_0(E).
\] Condition (iii) is preserved by $t\mapsto t^\iota$, by the remark following
Definition~\ref{def:QLyap}.
The last claim follows from the definition of Assumption~\ref{A:mom}, since
$V^{2ms}=V^\iota=\bar V$.
\end{proof}

% ==================================================================
\section{Proof of Lemma~\ref{lem:inverse}}\label{app:proof-inverse}
% ==================================================================

\begin{proof}[Proof of Lemma~\ref{lem:inverse}]
 By \eqref{eq:defmu} with $f=H_l$, we have
\[\phi(\eta^N_{k-1})(H_l)=\E\big[\eta^N_k(H_l)\,|\,\Ta_{k-1}\big].\]
Since $u\mapsto u^{-\beta}$ is convex on $(0,\infty)$, the conditional
Jensen inequality yields
\[
\begin{aligned}
  &\phi(\eta^N_{k-1})(H_l)^{-\beta}= \E\big[\eta^N_k(H_l)~|~\Ta_{k-1}\big]^{-\beta}\leq  \E\big[\eta^N_k(H_l)^{-\beta}~|~\Ta_{k-1}\big]\\[3pt]
  &\Longrightarrow\quad
\E\big[\phi(\eta^N_{k-1})(H_l)^{-\beta}\big]\leq 
  \E\big[\eta^N_k(H_l)^{-\beta}\big] .
\end{aligned}
\]
It remains to bound the right hand side. We start with a deterministic
estimate. Let $\mu$ be a probability measure with $\mu(V)<\infty$, and set
$r:=2\mu(V)\ge2$. Markov's inequality gives $\mu(V>r)\le\mu(V)/r=1/2$.
By \eqref{eq:mass} and Lemma~\ref{lem:H}(iii), for every $l\ge0$ we obtain
\begin{equation}\label{eq:inv-det}
  \frac{1}{\mu(H_l)}\le\frac{2}{\varsigma(r)}
  \le\frac{2}{c_{h,1}}\,\big(2\mu(V)\big)^{1+\kappa}
  =c_{h,2}~\mu(V)^{1+\kappa}\quad \textup{with}\quad
   c_{h,2}:=\frac{2^{2+\kappa}}{c_{h,1}}.
\end{equation}
We apply \eqref{eq:inv-det} to $\mu=\eta^N_k$. Since
$\beta(1+\kappa)\le1$, the function $t\mapsto t^{\beta(1+\kappa)}$ is
concave on $[0,\infty)$, and Jensen's inequality combined with
Lemma~\ref{lem:lyap}(iii) gives
\[
  \E\big[\eta^N_k(H_l)^{-\beta}\big]\le c_{h,2}^{\beta}\,
  \E\big[\eta^N_k(V)\big]^{\beta(1+\kappa)}
  \le c_{h,2}^{\beta}\,\big((1+a_V)\,\eta_0(V)\big)^{\beta(1+\kappa)}
  \le c\,\eta_0(V),
\]
where we used $\eta_0(V)\ge1$ and $\beta(1+\kappa)\le1$ in the last step.
\end{proof}

% ==================================================================
\section{A conditional Marcinkiewicz--Zygmund inequality}\label{app:MZ}
% ==================================================================

\begin{lemma}\label{lem:MZ}
For every $m\ge2$ there exists $c_m<\infty$ such that, for every $k\ge0$
and every $\Ta_{k-1}$-measurable random function $F$ (that is,
$F$ is $\Ta_{k-1}\otimes\mathcal B(E)$-measurable),
\[
  \E\big[|D^N_k(F)|^m\,\big|\,\Ta_{k-1}\big]
  \le\frac{c_m}{N^{m/2}}\,\phi(\eta^N_{k-1})\big(|F|^m\big)\qquad\text{a.s.}
\]
\end{lemma}

\begin{proof}
We use the centred sample mean decompositions 
\[
D^N_k(F)=\frac1N\sum_{i=1}^NZ_i\quad\textup{with}\quad
Z_i:=F(\xi^i_k)-K_{\eta^N_{k-1}}(F)(\xi^i_{k-1}).
\] Conditionally on
$\Ta_{k-1}$, the $Z_i$ are independent and centred. By the
Marcinkiewicz--Zygmund inequality (see e.g.\ \cite{ChowTeicher1997}) and
Hölder's inequality,
\[
  \E\Big[\Big|\sum_{i=1}^NZ_i\Big|^m\,\Big|\,\Ta_{k-1}\Big]
  \le B_m\,\E\Big[\Big(\sum_{i=1}^NZ_i^2\Big)^{m/2}\Big|\Ta_{k-1}\Big]
  \le B_mN^{m/2-1}\sum_{i=1}^N\E\big[|Z_i|^m\,\big|\,\Ta_{k-1}\big],
\]
where $B_m$ is the constant of the Marcinkiewicz--Zygmund inequality. By
convexity and Jensen's inequality we have
$$\E[|Z_i|^m|\Ta_{k-1}]\le2^m\,\delta_{\xi^i_{k-1}}K_{\eta^N_{k-1}}(|F|^m).
$$
Summing over $i$, using \eqref{eq:defmu}, and dividing by $N^m$ gives the
result with $c_m=2^mB_m$. For $k=0$, $\Ta_{-1}$ is trivial and
$\phi(\eta^N_{-1})=\eta_0$.
\end{proof}

\paragraph{Path space.} The proof of Lemma~\ref{lem:MZ} only uses the
conditional independence of the particles and \eqref{eq:defmu}. For the
genealogical tree model of Section~\ref{sec:genealogy}, the ancestral lines
$\zeta^i_n$ are conditionally independent given $\La_{n-1}$, and
$\QQ^N_{n-1}\Ka_{n,\QQ^N_{n-1}}=\Phi_n(\QQ^N_{n-1})$ plays the role of
\eqref{eq:defmu}. Hence we have
$$
\E[\QQ^N_n(F_n)\,|\,\La_{n-1}]=\Phi_n(\QQ^N_{n-1})(F_n),
$$
and the proof of Lemma~\ref{lem:MZ} applies verbatim on path space: for every
$n\ge0$, every $\La_{n-1}$-measurable random function $F_n$ on $E_n$ and every
$m\ge2$, the local sampling errors $\mathbb D^N_n$ of Section~\ref{sec:genealogy} satisfy
\begin{equation}\label{eq:path-MZ}
  \E\big[\mathbb D^N_n(F_n)\,\big|\,\La_{n-1}\big]=0
  \quad\textup{and}\quad
  \E\big[|\mathbb D^N_n(F_n)|^m\,\big|\,\La_{n-1}\big]
  \le\frac{c_m}{N^{m/2}}\,\Phi_n(\QQ^N_{n-1})\big(|F_n|^m\big),
\end{equation}
whenever the right hand side is finite, with the same constant $c_m$ as in
Lemma~\ref{lem:MZ}.

% ==================================================================
\section{Main notation}\label{app:notation}
% ==================================================================

The table lists the main notation used in several sections, with the place
where it is defined. Notation used only within a proof is not listed. Most random objects carry the superscript $N$; the exceptions
are the particles, their ancestral lines, the localisation events and the
filtrations.

{\small
\begin{longtable}{@{}>{\raggedright\arraybackslash}p{3.4cm}>{\raggedright\arraybackslash}p{9.0cm}>{\raggedright\arraybackslash}p{2.2cm}@{}}
\toprule
\textbf{Notation} & \textbf{Meaning} & \textbf{Defined in}\\
\midrule
\endfirsthead
\toprule
\textbf{Notation} & \textbf{Meaning} & \textbf{Defined in}\\
\midrule
\endhead
\midrule
\multicolumn{3}{r@{}}{\footnotesize\emph{continued on next page}}\\
\endfoot
\bottomrule
\endlastfoot
\multicolumn{3}{@{}l}{\textbf{Functions and measures}}\\[2pt]
$\norm{f}_V$, $\norm{\mu}_V$ & $V$-norms of functions and signed measures & Sec.~\ref{sec:notation}\\
$\BV$, $\mathcal B_{V,1}(E)$, $\PV$ & functions with $\norm{f}_V<\infty$; their unit ball; probability measures with $\mu(V)<\infty$ & Sec.~\ref{sec:notation}\\[4pt]
\multicolumn{3}{@{}l}{\textbf{Feynman--Kac model}}\\[2pt]
$G$, $P$, $Q=G\,P$ & potential, Markov kernel, Feynman--Kac operator & Sec.~\ref{sec:setting}\\
$\psi_g$ & Boltzmann--Gibbs transformation & Sec.~\ref{sec:fk}\\
$\phi$, $\phi^l$, $\eta_n$ & Feynman--Kac map, its iterates, flow $\eta_n=\phi^n(\eta_0)$ & \eqref{eq:phil}\\
$P_l$ & normalised operators $Q^l(\cdot)/Q^l(1)$ & Sec.~\ref{sec:fk}\\
$V$; $\epsilon_U$, $c_U$, $\Lambda_U$, $a_U$ & Lyapunov function; constants of a $Q$-Lyapunov function $U$ & \ref{A:lyap}, Def.~\ref{def:QLyap}\\
$\lambda$, $\eta_\infty$, $h$ & leading eigenvalue, quasi-invariant measure, ground state & Lemma~\ref{lem:eigen}\\
$H_l$ & normalised potentials $Q^l(1)/\lambda^l$ & \eqref{eq:defH}\\
$\kappa$, $c_h$ & exponent and constant of the lower bound on $h$ & \ref{A:ground}\\
$\bar V$; $\kappa_m$ & Lyapunov function of the moment assumption; exponent $2(1+\kappa)+1/m$ & \ref{A:mom}, \eqref{def-refkappam}\\
$c_H$, $\varsigma(r)$ & upper bound $\sup_l\norm{H_l}_V$; lower bound $\inf_{l}\inf_{\{V\le r\}}H_l$ & \eqref{def-cH}, \eqref{def-varsigma-r}\\
$\rho$, $\bar\beta$ & exponential stability rate; order of the inverse moments & Lemmas~\ref{lem:contraction}, \ref{lem:inverse}\\
$J^\eta_l$ & operator $H_l[P_l(f)-\phi^l(\eta)(f)]$, with $\eta J^\eta_l=0$ & \eqref{eq:local}\\[4pt]
\multicolumn{3}{@{}l}{\textbf{Particle models and localisation}}\\[2pt]
$\xi_n$, $\eta^N_n$, $\Ta_n$ & particles, their occupation measure, their filtration & Sec.~\ref{sec:particles}\\
$S_\eta$, $K_\eta=S_\eta P$ & selection and McKean transitions, $\eta K_\eta=\phi(\eta)$ & \eqref{eq:McKean}\\
$D^N_k$ & local sampling errors $\eta^N_k-\phi(\eta^N_{k-1})$, with $\phi(\eta^N_{-1}):=\eta_0$ & \eqref{eq:def-DNk}\\
$D^N_{k,n}$, $J^N_{k,n}$ & propagated errors $\phi^{n-k}(\eta^N_k)-\phi^{n-k+1}(\eta^N_{k-1})$; function $J^{\phi(\eta^N_{k-1})}_{n-k}(f)$ & \eqref{eq:Dkn}\\
$U$, $\tau$ & localisation function $V^{1/\tau}$ and its parameter & \eqref{def-Utau}\\
$\upsilon_U$, $\upsilon'_U$, $r_*$, $r'_*$ & localisation levels, $r_*\vee r'_*\le c_\tau\,\eta_0(V)$ & \eqref{def-upsU}, \eqref{eq:def-upsUprime}\\
$\Omega_k$, $\Omega'_k$ & localisation events $\{\eta^N_k(U)\le\upsilon_U+1\}$ and $\{\phi(\eta^N_{k-1})(U)\le\upsilon'_U\}$ & \eqref{eq:defOmegak}, \eqref{eq:defOmegaprime}\\
$\Omega_{k,k'}$ & intersection $\bigcap_{k\le l\le k'}(\Omega_l\cap\Omega'_l)$ & Cor.~\ref{cor:window}\\[4pt]
\multicolumn{3}{@{}l}{\textbf{Path measures and genealogical trees}}\\[2pt]
$E_n$, $\bfx_n$, $\Xa_n$ & path space $E^{n+1}$; path $(x_0,\ldots,x_n)$; historical process & Sec.~\ref{sec:genealogy}\\
$f_{[k]}$, $\mathcal B_{[k,n]}$ & $f_{[k]}(\bfx_n)=f(x_k)$; functions $f_{k,n}(x_k,\ldots,x_n)$ with $\norm{f_{k,n}}_\infty\le1$ & Sec.~\ref{sec:genealogy}\\
$\Gamma_n$, $\QQ_n$; $\Phi_n$, $\Phi_{q,n}$ & Feynman--Kac path measures; their evolution maps & Sec.~\ref{sec:genealogy}\\
$\Qa_{q,n}$, $\Pa_{q,n}$, $\Ga_{q,n}$, $\Ha_{q,n}$ & path-space versions of $Q^{n-q}$, $P_{n-q}$, $Q^{n-q}(1)$, $H_{n-q}$ & \eqref{eq:Pa-qn}, Sec.~\ref{sec:path-sg}\\
$F^\flat_{k,n}$ & function on $E$ such that $\Pa_{k,n}(F_{k,n})=(F^\flat_{k,n})_{[k]}$ & \eqref{eq:Fflat}\\
$\Sa_{n,\mu_n}$, $\Ka_{n+1,\mu_n}$ & selection and McKean transitions, $\mu_n\Ka_{n+1,\mu_n}=\Phi_{n+1}(\mu_n)$ & Sec.~\ref{sec:genealogy}\\
$\zeta^i_n$, $\xi^i_{k,n}$ & ancestral lines; position at time $k$ of the ancestor of $\xi^i_n$ & Sec.~\ref{sec:genealogy}\\
$\QQ^N_n$, $\La_n$ & genealogical tree: occupation measure and filtration & Sec.~\ref{sec:genealogy}\\
$\mathbb D^N_n$, $\mathbb D^N_{q,n}$ & local sampling errors on path space; their propagation & Secs.~\ref{sec:genealogy}, \ref{sec:path-decomp}\\
$\Ja^{\nu_q}_{q,n}$ & operator $\Ha_{q,n}[\Pa_{q,n}(F)-\Phi_{q,n}(\nu_q)(F)]$, with $\nu_q\Ja^{\nu_q}_{q,n}=0$ & \eqref{eq:path-local}\\
$\JJ^N_{q,n}(F)$ & function $\Ja^{\Phi_q(\QQ^N_{q-1})}_{q,n}(F)$, path-space counterpart of $J^N_{k,n}$ & \eqref{eq:path-Dqn}\\
\end{longtable}
}

\bibliographystyle{abbrv}
\bibliography{refs}

\end{document}